\documentclass[11pt]{article}
\usepackage[a4paper,margin=1in]{geometry}
\usepackage{amsmath,amssymb,amsthm,microtype,indentfirst}
\usepackage[colorlinks=true,linkcolor=blue,citecolor=blue,urlcolor=blue]{hyperref}
\hypersetup{pdftitle={Mean dimension of projective subshifts defined by linear sections},pdfauthor={Ercai Chen, Yunping Wang, Xiaoyu Zhang, Xiaoyao Zhou}}
\newtheorem{main}{Theorem}

\newtheorem{theorem}{Theorem}[section]
\newtheorem{lemma}[theorem]{Lemma}
\newtheorem{corollary}[theorem]{Corollary}
\newtheorem{proposition}[theorem]{Proposition}
\theoremstyle{remark}
\newtheorem{example}[theorem]{Example}
\newtheorem{remark}[theorem]{Remark}
\newcommand{\C}{\mathbb C}
\newcommand{\Z}{\mathbb Z}
\newcommand{\R}{\mathbb R}
\newcommand{\PP}{\mathbb P}
\newcommand{\G}{\Gamma}
\newcommand{\La}{\Lambda}

\newcommand{\eps}{\varepsilon}
\newcommand{\cL}{\mathcal L}
\newcommand{\cI}{\mathcal I}
\newcommand{\cO}{\mathcal O}
\newcommand{\dc}{\dim_{\C}}
\newcommand{\md}{\operatorname{mdim}}
\newcommand{\wid}{\operatorname{Widim}}
\newcommand{\rk}{\operatorname{rank}}
\newcommand{\codim}{\operatorname{codim}}
\newcommand{\Gr}{\operatorname{Gr}}
\newcommand{\diam}{\operatorname{diam}}
\newcommand{\ev}{\operatorname{ev}}
\newcommand{\cA}{\mathcal A}
\newcommand{\ldim}{\operatorname{legdim}_{\C}}
\newcommand{\res}{\mathbb Z/q\mathbb Z}
\newcommand{\bo}{\boxtimes}
\newcommand{\size}[1]{\lvert #1\rvert}

\allowdisplaybreaks[2]
\title{Mean dimension of projective subshifts defined by linear sections}
\author{Ercai Chen\textsuperscript{1,2},
  Yunping Wang\textsuperscript{3},
  Xiaoyu Zhang\textsuperscript{1,2}\thanks{Corresponding author.},
  and Xiaoyao Zhou\textsuperscript{1}}
\date{}
\begin{document}
\pagestyle{plain}
\maketitle
\begingroup
\renewcommand{\thefootnote}{}
\begin{NoHyper}
\footnotetext{\emph{Key words and phrases.} Mean dimension, projective subshifts, linear systems, Segre varieties, amenable groups.\par
\emph{2020 Mathematics Subject Classification.} Primary 37B10, 37C45. Secondary 14N05, 14C20, 14M99.}
\end{NoHyper}
\endgroup
\begin{abstract}
Gromov asked whether the mean dimension of a projective subshift
defined by a general linear section is determined by the number
of defining equations. We give a negative answer on $\mathbb Z$.
For nine consecutive sites, we construct two embeddings of
$(\mathbb P^1)^9$ into $\mathbb P^{19}$ with the same Segre
polarization. For the first embedding, every hyperplane gives
mean dimension at least $2/9$. For the second, a very general
hyperplane gives mean dimension zero. More generally, for every
smooth irreducible projective variety of dimension $n\geq 1$
and all sufficiently large $q$, we construct an embedding for
which every linear section of codimension $n$ gives mean
dimension at least $2n/(2n+1)-O_n(q^{-1/2})$. On the other
hand, for any three distinct sites in $\mathbb Z^d$, we prove
Gromov's expected formula for every embedding and a very general
hyperplane. We also construct counterexamples on every countably
infinite amenable group with a fixed elliptic curve as the
alphabet and study the possible mean dimensions for finite
subgroup windows. A basic tool is a formula relating mean
dimension to the asymptotic complex dimension of finite legal
blocks.
\end{abstract}

\section{Introduction}\label{intro}
A local equation on a sequence gives one equation at each translate of its window. The equations can share variables even when their centers are far apart. For example, let $s$ be a multilinear form on nine copies of $\C^2$ and impose
\[
 s(x_i,x_{i+1},\ldots,x_{i+8})=0\qquad(i\in\Z),\qquad x_i\in\PP^1 .
\]
A word of length $N\ge9$ has $N$ complex parameters and $N-8$ equations. If these equations have the expected codimension, the space of words has dimension eight for all $N$. We construct a linear system defining a closed embedding of $(\PP^1)^9$ for which every nonzero $s$ leaves at least $\lceil N/9\rceil$ independent parameters. The difference between bounded and linear growth can be measured by mean dimension.

Gromov \cite{G} introduced mean dimension to measure the average number of real parameters per site. Lindenstrauss and Weiss \cite{LW} developed the theory for amenable group actions. Lindenstrauss \cite{Lin} studied its relation to embeddings, and Lindenstrauss and Tsukamoto \cite{LT18,LT19} proved variational principles using rate distortion theory. For the translation action on spaces of Brody curves, Tsukamoto \cite{T08,T18} and Matsuo and Tsukamoto \cite{MT} related mean dimension to energy density.

For the full shift on a smooth complex projective $n$-fold $X$, we have $\md(X^\Z,\sigma)=2n$ by Tsukamoto \cite{T19}. Coornaert and Krieger \cite{CK} studied the values attained by subshifts over a polyhedron. For algebraic actions, Li and Liang \cite{LL} expressed mean dimension in terms of mean rank. Here we ask how much the mean dimension drops when we impose the same projective equations at every translate of a finite window. Gromov \cite{G} gave the expected count for the Segre embedding by using products of linear forms.

Let $X$ be a smooth irreducible complex projective variety of complex dimension $n\ge1$. We use $X$ as the alphabet of the full shift $X^\G$, where $\G$ is a countably infinite amenable group. The shift action is given by $(gx)(h)=x(g^{-1}h)$. Fix a nonempty finite window $D\subset\G$. For $g\in\G$ write $x_{g,D}=(x(gd))_{d\in D}$. A closed algebraic set $L\subset X^D$ gives the same local rule at every translate of $D$. Its solution space is the projective subshift
\[
 Y(L)=\{x\in X^\G:\ \forall g\in\G,\ x_{g,D}\in L\}.
\]
A finite block may satisfy all the tests inside its domain and still have no extension to a point of $Y(L)$. To distinguish these two conditions, fix a finite set $F\subset\G$ and put $I(F,D)=\{g\in\G:gD\subset F\}$. The space of \emph{legal blocks} is
\[
 Q_F=\{x\in X^F:\ \forall g\in I(F,D),\ x_{g,D}\in L\}.
\]
The space of \emph{extendable blocks} is
\[
 P_F=\{x|_F:x\in Y(L)\}\subset Q_F .
\]
We use the classical topology for the shift action. We give algebraic sets their reduced structure unless we consider intersection multiplicities.

Fix a closed embedding $\iota:X^D\hookrightarrow\PP^M$. Its polarization and the induced system are
\[
 \cL=\iota^*\cO(1),\qquad
 V=\operatorname{im}\big(H^0(\PP^M,\cO(1))\xrightarrow{\iota^*}H^0(X^D,\cL)\big).
\]
An \emph{embedding system} is a base point free linear system defining a closed embedding. We use projective spaces of lines and may replace the ambient space by the linear span $\PP(V^*)$. A general tuple of equations restricts to a general tuple on that span. For $1\le r\le n$ let
\[
 R\in\Gr(r,V),\qquad L=L_R=\bigcap_{s\in R}\{p\in X^D:s(p)=0\}.
\]
We first fix the embedding and then vary $R$ in $\Gr(r,V)$. A \emph{general} choice lies in a nonempty Zariski open set. A \emph{very general} choice lies outside a countable union of proper Zariski closed sets \cite{G}.

The constant diagonal in $X^D$ has dimension $n\ge r$. By the projective dimension theorem \cite{Hart}, it meets $L_R$. Thus $Y(L_R)$ contains a fixed point of the shift for every $R$. By Bertini's theorem \cite{Stacks}, a general $L_R$ is smooth of codimension $r$. Each translate $gD\subset F$ gives $r$ equations on $X^F$. Counting these equations gives
\[
 \dc Q_F\ge n|F|-r|I(F,D)|.
\]
For every right F\o lner sequence $(F_i)$, the ratio $|I(F_i,D)|/|F_i|$ tends to one. The expected complex dimension per site is therefore $n-r$. We measure topological mean dimension in real units and write $\dc$ for complex dimension. Put
\[
 \ldim(Y(L);L)=\liminf_{i\to\infty}\frac{\dc Q_{F_i}}{|F_i|}.
\]
The count above gives $\ldim(Y(L);L)\ge n-r$. Gromov's question asks whether this count also gives the mean dimension of the shift.

\medskip
\noindent\textbf{Question} (Gromov \cite{G}).
\emph{For every fixed projective embedding of $X^D$ and a very general linear section of codimension $r$, do we have}
\begin{equation}\label{prediction}
 \frac12\md(Y(L),\G)=\ldim(Y(L);L)=n-r\,?
\end{equation}

The first equality in \eqref{prediction} asks whether passing from legal blocks to global orbits changes the number of parameters per site. We prove that it does not, for every nonempty projective subshift. The second equality asks whether the translated equations give the expected codimension per site. We show that even the upper bound $\ldim(Y(L);L)\le n-r$ can fail when $L$ is smooth. The choice of the linear system matters here. Moving the factors of $X^D$ independently, as in the perturbation argument of \cite{G}, may take the equations outside the fixed system $V$.

We first take $\G=\Z$, $D=I_q=\{0,\ldots,q-1\}$, and write $\sigma$ for the shift. For a very ample line bundle $\cA$ on $X$, the K\"unneth formula \cite{Stacks} gives
\[
 H^0(X^q,\cA^{\bo q})=H^0(X,\cA)^{\otimes q}.
\]
We choose two subspaces of this tensor product. They give embeddings with the same target and the same polarization. For one embedding a positive density of sites can vary freely. For the other, the dimensions of the legal blocks stay bounded as the block length tends to infinity.

\begin{main}\label{integers}
For $D=I_q$ in $\Z$ there are pairs of nondegenerate closed embeddings
\[
 \iota_-,\iota_+: X^q\hookrightarrow\PP^{2nq+1},\qquad
 \iota_\pm^*\cO(1)=\cA^{\bo q},
\]
with the following properties in the two cases below.
\begin{enumerate}
\item If $X=\PP^1$, $\cA=\cO(1)$ and $q\ge9$, then for $\iota_-$ and every hyperplane,
\begin{equation}\label{neg}
 \dc P_{I_N}=\dc Q_{I_N}\ge \lceil N/q\rceil\quad(N\ge1),\qquad
 \md(Y(L),\sigma)\ge 2/q .
\end{equation}
\item For every $X,\cA$ and all sufficiently large $q$, one can choose $\iota_-$ so that every linear section of codimension $n$ satisfies
\begin{equation}\label{manybound}
 \md(Y(L),\sigma)\ge \frac{2n}{2n+1}-O_n(q^{-1/2}).
\end{equation}
\end{enumerate}
In both cases, for $\iota_+$ and a very general section of codimension $n$,
\[
 \dc P_{I_N}=\dc Q_{I_N}=n\min\{N,q-1\}\quad(N\ge1),\qquad
 \md(Y(L),\sigma)=0.
\]
\end{main}

For $q=9$ both embeddings take values in $\PP^{19}$. The first gives mean dimension at least $2/9$ for every hyperplane, while the second gives zero for a very general hyperplane. To see how the extra parameters arise, fix $u=(u_3,u_4,u_5,u_7)$ and consider the configurations given, for $m\in\Z$, by
\[
 (x_{9m},\ldots,x_{9m+8})=(1,1,z_m,u_3,u_4,u_5,0,u_7,0),
 \qquad z_m\in\PP^1 .
\]
Here $0,1$ are the two coordinate points. Each window of length nine contains exactly one free letter $z_m$. Its other eight letters repeat with period nine. For each hyperplane, the construction in Proposition~\ref{binaryemb} gives four multilinear forms $f_1,\ldots,f_4$ in $u$. For the rotation indexed by $j$, the equation in the free letter is
\[
 z_{m,0}(f_1+\lambda_j f_2+\lambda_j^2 f_3)(u)+
 z_{m,1}(f_3+\lambda_j f_4)(u)=0,\qquad z_m=[z_{m,0}:z_{m,1}]\in\PP^1 .
\]
The four forms have a common zero on the Segre fourfold $(\PP^1)^4$. Fix such a zero $u$. All the translated equations now hold for every choice of $(z_m)_{m\in\Z}$. Write $Z_u$ for this set of configurations. Reading the free letters gives a conjugacy
\[
 (Z_u,\sigma^9)\longrightarrow ((\PP^1)^\Z,\sigma),
 \qquad x\longmapsto (x_{9m+2})_{m\in\Z}.
\]
Hence $9\md(Y(L),\sigma)\ge\md(Z_u,\sigma^9)=2$.

The difficulty is to choose a projection center that misses every secant and tangent line of the Segre variety. For $q=9$, the term $\lambda_j^2$ rules out the two possible obstructions left by the comparison of rotations.
For large $q$ we leave $s$ residue classes free. Their values in one window range over $X^s$. We embed the copies of $X^s$ coming from different rotations disjointly in $\PP^{2ns+1}$. We need at least $2ns+2$ periodic parameters and use $O(\sqrt q)$ fixed sites. Thus we can choose
\[
 s=\frac{q}{2n+1}+O_n(\sqrt q).
\]
Under $\sigma^q$ the free coordinates give a full shift on $X^s$. Its contribution $2ns/q$ gives \eqref{manybound}. Theorem~\ref{explicitsize} gives an explicit sufficient length for one free class.

For three sites the expected formula holds for every embedding. On $\Z$ we also obtain the exact dimension of the interval blocks.

\begin{main}\label{three}
Suppose $D\subset\Z^d$ consists of three distinct sites and $r=1$. For every embedding system on $X^D$, a very general hyperplane satisfies
\[
 \md(Y(L),\Z^d)=2(n-1).
\]
On $\Z$, translate the offsets to $0,a,b$ with $0<a<b$. Simultaneously for all $l\ge b$ the legal interval spaces have pure complex dimension
\begin{equation}\label{intervaldim}
 \dc P_{[0,l-1]}=\dc Q_{[0,l-1]}=(n-1)l+b.
\end{equation}
Every legal interval word of length at least $b$ extends to a global solution. If $X$ is not isomorphic to $\PP^1$, a single nonempty Zariski open set suffices. For $X=\PP^1$ with $a=1$ and degree one on each of the two end factors, the interval spaces are also irreducible and rational.
\end{main}
An interval of length $l\ge b$ contains $l-b$ translates of the window. Thus \eqref{intervaldim} gives the expected codimension $l-b$. For fixed $l$ the equality holds on a nonempty Zariski open set. Intersecting these sets over $l$ explains the use of \emph{very general}.

We order the sites and write $b_j$ for the increase in dimension when we add the $j$th coordinate of a component. If a site completes a test, we expect $b_j\le n-1$. For $n\ge2$ we pair each site with $b_j=n$ that completes a test with a distinct earlier site $i$ satisfying $b_i\le n-2$. Each pair then contributes at most $2(n-1)$. For curves the main case is $\PP^1$ with multidegree $(1,k,1)$. We use a product of two bilinear forms when $k=2$, compare degrees on curves of solutions when $k\ge4$, and study Taylor coefficients along the diagonal when $k=3$.

The counterexamples on $\Z$ extend to any group containing an element of infinite order. Indeed, each test uses sites in just one left coset of the cyclic subgroup, so we can choose a solution on each coset independently. For torsion groups we use finite subgroups. In both cases we can fix the same elliptic curve as the alphabet.

\begin{main}\label{universal}
Fix a complex elliptic curve $E$. For every countably infinite amenable group $\G$ there are a finite window $D\subset\G$ and two nondegenerate closed embeddings
\[
 \iota_-,\iota_+:E^D\hookrightarrow\PP^{2|D|+1},\qquad
 \iota_-^*\cO(1)\simeq\iota_+^*\cO(1).
\]
For every hyperplane $H$ of the first embedding,
\[
 \md\big(Y(\iota_-^{-1}H),\G\big)\ge\tfrac12 .
\]
For a very general hyperplane $H$ of the second embedding,
\[
 \md\big(Y(\iota_+^{-1}H),\G\big)=0 .
\]
\end{main}
For torsion groups we use a finite cyclic subgroup of order at least four when one exists. Otherwise Hall's theorem gives finite subgroups of arbitrarily large order. To see why subgroup windows are useful, take $D=H\le\G$ with $|H|=q$. Write $C_q$ for the cyclic group of order $q$. Distinct left cosets are disjoint, and on each coset the allowed blocks form a copy of
\[
 T=\bigcap_{h\in H}\{x\in X^H:(x(ha))_{a\in H}\in L\}.
\]
A configuration in $Y(L)$ is obtained by choosing one block in $T$ independently on each left coset. Thus $t=\dc T$ complex parameters are shared by $q$ sites, and the mean dimension is $2t/q$. To bound the possible values of $t$, we study the ranks of the evaluation maps on $H$-orbits.

\begin{main}\label{subgroups}
Let $D=H\le\G$ have order $q\ge2$. For every embedding system the mean dimension of a general codimension-$r$ section is $2t/q$ for an integer $t$ satisfying
\begin{equation}\label{range}
 q(n-r)\le t\le \max\{q(n-r),\,qn-1-2r\}.
\end{equation}
Suppose $H=C_q$ and $X$ admits a surjective morphism to an elliptic curve. Then every integer in \eqref{range} occurs. For any very ample $A$ on $X$, all these values occur for subsystems of the same line bundle $(A^{\boxtimes q})^{\otimes k}$ for every sufficiently large $k$. The complete system gives the minimum. The realizing subsystems can all be chosen with the same dimension.
\end{main}
In the cyclic case of Theorem~\ref{subgroups} the common target can be taken to be $\PP^{2qn+1}$. For an elliptic curve and a fixed cyclic window of order $q\ge3$, the possible mean dimensions are exactly
\[
 \left\{\frac{2j}{q}:j=0,1,\ldots,q-3\right\}.
\]
The largest value tends to the mean dimension $2$ of the full shift. Allowing the window to vary gives the following result.
\begin{corollary}\label{rational}
Fix $\G=\Z\times(\mathbb Q/\Z)$, a smooth irreducible projective $n$-fold $X$ and $1\le r\le n$. As the nontrivial finite subgroup window and the embedding vary, the mean dimensions of general codimension-$r$ rules are precisely $\mathbb Q\cap[2(n-r),2n)$.
\end{corollary}
We prove Corollary~\ref{rational} at the end of Section~\ref{sec:orbit}. The endpoints are the expected value and the mean dimension of the full shift. For general finite subgroups and arbitrary $X$, Theorem~\ref{arbitraryH} realizes all integers $t$ from $q(n-r)$ up to $qn-O_n(\sqrt q)$. The resulting spectra have dense union in $[2(n-r),2n]$ if the subgroup orders are unbounded. Theorem~\ref{overlap} gives the full range in \eqref{range} for certain overlapping windows as well.

The common tool in these results is a formula for mean dimension in terms of finite blocks. It allows us to work with the local equations on $Q_F$ without first deciding which blocks extend to global orbits. Here $X$ may be any smooth projective variety of pure dimension $n$. For a family of rules, $Y$ is the common solution space and $Q_F$ uses all tests contained in $F$.

\begin{main}\label{blockformula}
If $Y=Y(L)\ne\varnothing$, then for every right F\o lner sequence $(F_i)$,
\begin{equation}\label{formula}
 \frac12\md(Y,\G)
 =\lim_i\frac{\dc P_{F_i}}{|F_i|}
 =\lim_i\frac{\dc Q_{F_i}}{|F_i|}
 =\inf_{0<|K|<\infty}\frac{\dc P_K}{|K|}.
\end{equation}
The same formula holds for a family of projective local rules, testing every rule whose translated window lies in $F$. For a single rule of pure codimension $r$ the common value is at least $n-r$.
\end{main}
The limit involving $P_{F_i}$ is the algebraic mean dimension studied by Ceccherini-Silberstein, Coornaert and Phung \cite{CCP}. See also \cite{CCP2} for the algebraicity of projections. Gromov \cite{G} observed that for each finite $K$ there is a finite $G\supset K$ such that
\[
 Q_G|_K=P_K .
\]
The set $G$ may depend on $K$. We fix $K$ first and count the translates $gK$ for which $gG\subset F_i$. A transcendence basis on a component of $Q_{F_i}$ gives the required average, as in the counting argument of \cite{DFR}. We then use Gromov's cohomological argument \cite{G} to detect the dimensions of all finite projections at one scale.

Formula \eqref{formula} also explains how to obtain an approximate upper bound on a single open set. If the expected value holds for very general parameters, then for any $\eta>0$ we can choose one finite $F$ with $2\dc Q_F/|F|<2(n-r)+\eta$ at such a parameter. By upper semicontinuity the same bound holds on a nonempty open set. Since $P_F\subset Q_F$, the infimum in \eqref{formula} gives the same upper bound for mean dimension.

We prove Theorem~\ref{blockformula} first, since it converts the block estimates in all four preceding theorems into mean dimension. Section~\ref{sec:integers} proves Theorem~\ref{integers}. Section~\ref{sec:finite} proves Theorem~\ref{subgroups} and then uses it to prove Theorem~\ref{universal}. Sections~\ref{sec:reduction} and~\ref{sec:remaining} prove Theorem~\ref{three} independently of these constructions.

\section{Dimensions of finite blocks}\label{sec:blocks}
In Section~\ref{sec:stabilization} we recover $P_K$ from a larger legal block and compare the dimensions of $P_F$ and $Q_F$ by averaging. In Section~\ref{sec:scale} we choose one scale for all coordinate projections and prove Theorem~\ref{blockformula}. Section~\ref{sec:comparison} gives the product equations and linear projections used to compare embeddings.

\subsection{Stabilization and averaging}\label{sec:stabilization}
A sequence $(F_i)$ of nonempty finite subsets of $\G$ is right F\o lner if for each $g\in\G$,
\[
 \lim_{i\to\infty}\frac{|F_i g\mathbin{\triangle} F_i|}{|F_i|}=0 .
\]
For a family $(D_j,L_j)$ use all its tests in the definition of $Q_F$. An arbitrary intersection of algebraic closed sets is closed, so $Q_F$ is projective. Assume throughout this section that the space $Y$ of global solutions is nonempty.

\begin{lemma}\label{stabilize}
For every nonempty finite $K\subset\G$ there exists a finite $G\supset K$ with $Q_G|_K=P_K$. In particular, $P_K$ is projective.
\end{lemma}
\begin{proof}
Choose $K\subset G_1\subset G_2\subset\cdots$ with $|G_m|<\infty$ and $\bigcup_mG_m=\G$. Write $\pi_{B,A}:X^B\to X^A$ for restriction to $A\subset B$. By properness,
\[
 Z_m:=\pi_{G_m,K}(Q_{G_m})\subset X^K
\]
is Zariski closed. Since $\pi_{G_{m+1},G_m}(Q_{G_{m+1}})\subset Q_{G_m}$ and $X^K$ is Noetherian, there is an $m_0$ such that
\[
 P_K\subset\bigcap_{m\ge1}Z_m=Z_{m_0}.
\]
For $u\in Z_{m_0}$ put
\[
 C_m(u)=\{x\in X^\G:x|_K=u,\ x|_{G_m}\in Q_{G_m}\}.
\]
Each $C_m(u)$ is closed in the compact space $X^\G$. As $u\in Z_m$, any lift in $Q_{G_m}$ extends to a point of $C_m(u)$ by assigning arbitrary letters outside $G_m$. Hence
\[
 C_1(u)\supset C_2(u)\supset\cdots,\qquad C_m(u)\ne\varnothing .
\]
Every translated window is finite and thus contained in some $G_m$. It follows that
\[
 \varnothing\ne\bigcap_{m\ge1}C_m(u)
 =\{x\in Y:x|_K=u\}.
\]
Thus $P_K=Z_{m_0}=Q_{G_{m_0}}|_K$, as in \cite[Sections~1.9.5--1.9.7]{G}.
\end{proof}

\pagebreak[4]
\begin{lemma}\label{average}
For every right F\o lner sequence $(F_i)$, the two algebraic limits in \eqref{formula} exist and equal the infimum there.
\end{lemma}
\begin{proof}
We apply the averaging argument of \cite[Proposition~3.3]{DFR} to a transcendence basis. Fix $K$ and its enlargement $G$ as in Lemma~\ref{stabilize}. After a left translation we may assume $e\in K$. On an irreducible component of $Q_F$ of largest dimension choose affine charts of the factors meeting its generic point. The resulting coordinate functions generate its function field. Take a transcendence basis among them and let $b_h$ count the chosen functions from site $h$. Then
\[
 0\le b_h\le n,\qquad \sum_{h\in F} b_h=\dc Q_F,\qquad
 \sum_{h\in J}b_h\le\dc(Q_F|_J)\quad(J\subset F).
\]
The last inequality follows because any relation on the projection would pull back to a relation among the chosen functions. This choice of a single component avoids any irreducibility assumption on the whole block space.

For $gG\subset F$, restriction to $gK$ lands in a translate of $P_K$. Every $h\in F$ with $hK^{-1}G\subset F$ is counted in exactly $|K|$ such translates $gK$, using $g=hk^{-1}$ for $k\in K$. Denote the exceptional set by $B_F$. Since $e\in G$, there are at most $|F|$ admissible $g$. Hence
\[
 |K|\big(\dc Q_F-n|B_F|\big)
 \le\sum_{gG\subset F}\sum_{h\in gK}b_h\le |F|\dc P_K.
\]
Along a right F\o lner sequence, $|B_F|\le\sum_{u\in K^{-1}G}|Fu\setminus F|=o(|F|)$. Divide by $|K||F|$ and take the infimum over $K$. The reverse bound follows from $P_F\subset Q_F$ and the definition of the infimum.
\end{proof}

\subsection{One scale for all projections}\label{sec:scale}
We give the details of the common scale argument for the coordinate pseudometrics, following \cite[Section~2.6.2]{G}. For a compatible metric $d_X$ write $d_F(x,y)=\max_{h\in F}d_X(x(h),y(h))$. For a pseudometric $p$, let $\wid_\eps(Y,p)$ denote the least dimension of a finite polyhedron admitting a continuous map from $Y$ with fibers of $p$-diameter at most $\eps$.

\begin{lemma}\label{width}
There is $\eps_X>0$ independent of the rules and of $F$ such that
\[
 \wid_{\eps_X}(Y,d_F)=2\dc P_F.
\]
\end{lemma}
\begin{proof}
Projection gives the upper bound by semialgebraic triangulation \cite[Theorem~9.2.1]{BCR}, since $P_F$ has real dimension $2\dc P_F$. For the reverse inequality let $m=\dc P_F$, and let $\omega_F$ be the sum of the pullbacks of a fixed ample class on $X$ to $X^F$. We claim that $\omega_F^m$ pulls back nontrivially to $Y$ in real \v Cech cohomology.

For $G\supset F$, the projection $\pi:P_G\to P_F$ is onto. Some irreducible component $W$ of $P_G$ maps onto an $m$-dimensional component of $P_F$. Put $l=\dc W$. Choose a projective resolution $\widetilde W\to W$ in characteristic zero \cite[Part~I]{Hir}. The pullbacks of the K\"ahler forms representing the two ambient classes satisfy
\[
 \int_{\widetilde W} (\pi^*\omega_F)^m\,\omega_G^{l-m}>0,
\]
where pullbacks along the resolution are understood. The integrand is nonnegative everywhere and strictly positive on a smooth open set where the projection has rank $m$ and the resolution is an isomorphism. Thus the class survives on every $P_G$. The inverse limit of the $P_G$ over an exhaustion is $Y$. To apply continuity of \v Cech cohomology \cite[Chapter~VI]{Spanier}, note that every finite open cover of $Y$ is refined by finitely many cylinder sets, all pulled back from one sufficiently large $P_G$. Surjectivity preserves their nerves. Hence
\[
 \check H^{2m}(Y;\R)=\varinjlim_{G\supset F}\check H^{2m}(P_G;\R).
\]
A class that becomes zero in the direct limit vanishes at a finite stage. The positive integral excludes this.

Embed $X$ smoothly by $\iota:X\to\R^b$ and choose a tubular retraction $R$ to $X$ defined on the $\xi$-neighborhood of $\iota(X)$ by compactness and the tubular neighborhood theorem \cite[Theorem~6.24]{Lee}. Choose $\eps_X$ so that $d_X(u,v)<2\eps_X$ implies $|\iota(u)-\iota(v)|<\xi/2$. Suppose $f:Y\to P$ has fibers of $d_F$-diameter at most $\eps_X$. By compactness each point in $f(Y)$ has a neighborhood whose inverse image has diameter less than $2\eps_X$. Add the complement of $f(Y)$ and subdivide $P$ so that each open vertex star refines this cover.

Take the subcomplex $P'$ generated by the simplices whose relative interiors meet $f(Y)$. For each vertex $v$ of $P'$ choose $y_v$ mapping into its open star. On $P'$ define, in barycentric coordinates,
\[
 H_h((t_v))=R\left(\sum_v t_v\iota(y_v(h))\right),\qquad h\in F.
\]
On each generating simplex a point mapping into its relative interior is a common witness for all its vertices. Each convex combination therefore stays in the domain of $R$, also on faces. At $f(y)$ one may use $y$ as witness. Straight segments followed by $R$ give a homotopy in $X^F$ between $Hf$ and projection. The nonzero class of degree $2m$ factors through $P'$, so $\dim P\ge2m$.
\end{proof}

\begin{proof}[Proof of Theorem~\ref{blockformula}]
Choose a product metric $d=\sum_h w_h d_X$ with positive weights of sum one, using $d_X$ in coordinate $h$. In the convention of right F\o lner sets, mean dimension \cite[Sections~1.1 and~1.4]{G}, \cite[Section~2]{LW} is
\[
 \lim_{\eps\downarrow0}\limsup_i
 \frac{\wid_\eps(Y,d_{F_i}^{\rm dyn})}{|F_i|},
 \qquad d_F^{\rm dyn}(x,y)=\max_{g\in F}d(g^{-1}x,g^{-1}y).
\]
For fixed $\eps$ choose $K\ni e$ with weighted tail times $\diam X$ less than $\eps/2$. Then
$w_e d_F\le d_F^{\rm dyn}\le d_{FK}+\eps/2$.
If $0<\eps\le w_e\eps_X$, a fiber of $d_F^{\rm dyn}$-diameter at most $\eps$ has $d_F$-diameter at most $\eps_X$. Conversely, each fiber of the projection onto $P_{FK}$ has $d_F^{\rm dyn}$-diameter at most $\eps/2$. Hence
\[
 2\frac{\dc P_{F_i}}{|F_i|}\le
 \frac{\wid_\eps(Y,d_{F_i}^{\rm dyn})}{|F_i|}
 \le 2\frac{\dc P_{F_iK}}{|F_iK|}\frac{|F_iK|}{|F_i|}.
\]
For fixed $K$ we have
\[
 |F_iK\setminus F_i|\le\sum_{h\in K}|F_ih\setminus F_i|=o(|F_i|).
\]
Thus $(F_iK)$ is right F\o lner and $|F_iK|/|F_i|\to1$. Apply Lemma~\ref{average} to both sequences, then let $\eps\downarrow0$. This proves \eqref{formula}.

For the lower bound in the single-rule case fix a solution and freeze its coordinates outside $F$. Only the tests based at $g\in FD^{-1}$ can change. In the smooth ambient variety $X^F\times (X^D)^{FD^{-1}}$, intersect the graph of the block-reading maps with $X^F\times\prod_g L_g$, choosing a component $L_g$ of $L$ through each prescribed block. The intersection contains the chosen solution on $F$. The intersection dimension inequality \cite[Tag 0AZP]{Stacks} gives
\[
 \dc P_F\ge n|F|-r|FD^{-1}|.
\]
Indeed the graph projects isomorphically to $X^F$ and all points of the intersection extend by the frozen coordinates. Divide by $|F|$ and pass to the limit.
\end{proof}

\begin{remark}
Nonemptiness for an arbitrary rule is essential. For $X=\PP^1\times\PP^2$ and $D=\{0,1\}\subset\Z$ take $L=(\{a\}\times\PP^2)\times(\{b\}\times\PP^2)$ with $a\ne b$. Adjacent tests contradict each other at the shared site, despite the rule being smooth of codimension two.
\end{remark}

\subsection{A comparison system and linear projections}\label{sec:comparison}
We record three facts used in both integer constructions. For $I_N$ a block of length $N$, the first one needs only the two extreme positions of the window.
\begin{lemma}\label{extensions}
Let $D\subset\Z$ have minimum $0$ and maximum $b>0$. For every embedding and every linear section of codimension $r\le n$,
\[
 P_{I_N}=Q_{I_N},\qquad
 \dc Q_{I_N}\ge nN-r\max\{0,N-b\}.
\]
\end{lemma}
\begin{proof}
Starting at length $b$, adjoining one letter at either end introduces one test. With the other letters fixed, the new letter ranges over an embedded copy of $X$, which meets the prescribed linear subspace. Extend shorter words arbitrarily to length $b$, then extend alternately at both ends. The dimension bound follows by counting the defining equations in local trivializations.
\end{proof}

For a window of size $q$ the complete product system is
$H=H^0(X^D,\cA^{\bo q})$. The following form of the product argument in \cite[Section~2.7.7]{G} also applies to subsystems.
\begin{lemma}\label{product}
For each finite $F\subset\G$, a general $r$-dimensional system of equations in $H$ gives
\begin{equation}\label{productbound}
 \dc Q_F=n|F|-r|\{g:gD\subset F\}|.
\end{equation}
This also holds in any subsystem defining an embedding that contains $r$ independent products of the form $\prod_{d\in D}\ell_{\nu,d}(x_d)$ with the $rq$ hyperplane forms on $X$ in linear general position relative to $X$. A very general choice then gives \eqref{prediction}.
\end{lemma}
\begin{proof}
Write $I=\{g:gD\subset F\}$ and $A=\{1,\ldots,r\}\times D$.
Choose forms $\ell_\alpha$, $\alpha\in A$, such that
\[
 X_B:=X\cap\bigcap_{\alpha\in B}\{\ell_\alpha=0\},\qquad
 \dc X_B\le n-|B|\ (|B|\le n),\qquad X_B=\varnothing\ (|B|>n).
\]
At each step avoid the hyperplanes containing a component of any previous intersection. There are finitely many such components. The $r$ products are independent on a nonempty open set since pure tensors span $H$. In a subsystem as in the statement, use the given products.

For each map $\phi:I\times\{1,\ldots,r\}\to D$ put
\[
 B_v(\phi)=\{(\nu,d):\exists g\in I,\ d=\phi(g,\nu),\ gd=v\},\qquad v\in F .
\]
Choosing a zero factor in each product gives
\[
 Q_F=\bigcup_\phi\prod_{v\in F}X_{B_v(\phi)},\qquad
 \sum_{v\in F}|B_v(\phi)|=r|I|.
\]
Indeed, $v,\nu,d$ recover the test $(vd^{-1},\nu)$. Thus every nonempty product has dimension at most $n|F|-r|I|$.

For the chosen ambient system $V$, the incidence
\[
 \{(R,x)\in\Gr(r,V)\times X^F:
       \forall g\in I,\ \forall s\in R,\ s(x|_{gD})=0\}
 \longrightarrow\Gr(r,V)
\]
is projective. Here $x|_{gD}$ is ordered by $d\mapsto gd$.
Upper semicontinuity \cite[Tag 0D4I]{Stacks} gives the same bound on a nonempty open set. Conversely the diagonal gives a solution and $r|I|$ local equations give codimension at most $r|I|$ by successive applications of the principal ideal theorem \cite[Theorem~10.2]{Eis}.
Intersect these opens over the countably many finite $F$. Along any right F\o lner sequence,
\[
 0\le |F|-|I|\le\sum_{d\in D}|Fd\setminus F|=o(|F|),
\]
since $I=\bigcap_{d\in D}Fd^{-1}$, $|I|\le|F|$ and $F\setminus I=\bigcup_{d\in D}\{g\in F:gd\notin F\}$. Apply Theorem~\ref{blockformula}.
\end{proof}

\begin{lemma}\label{flags}
Let $V$ be a linear system defining a closed embedding of a smooth irreducible projective $m$-fold and let $\dim V\ge2m+2$. For any countable collection of dense open subsets of $\Gr(r,V)$ with $r\le m$, one can choose a $(2m+2)$-dimensional embedding subsystem $V'\subset V$ such that a very general member of $\Gr(r,V')$ belongs to all these subsets.
\end{lemma}
\begin{proof}
Let $Z\subset\PP(V^*)$ be the image, $N=\dim V-1$ and $d=2m+2$.
For $\dim V=d$ take $V'=V$. Otherwise let $\Sigma$ be the closure of the union of the lines $\langle x,y\rangle$, $x,y\in Z$, $x\ne y$. Then
\[
 \dim\Sigma\le\dim((Z\times Z)\setminus\Delta_Z)+1=2m+1.
\]
Every tangent line is a limit of such lines, by taking a smooth local arc with the given nonzero velocity. For $W\in\Gr(d,V)$ the center is $\PP(W^\perp)$, and
\[
 \dim\PP(W^\perp)+\dim\Sigma\le N-d+2m+1=N-1.
\]
Thus a general center misses $\Sigma$. Equivalently, the $W$ whose projections have no base point and separate points and tangent vectors contain a dense open set $U$. The resulting map is a closed embedding by \cite[Tag 0E8S]{Stacks}.

Let $\mathcal F=\{(R,W):R\subset W\subset V,\ \dim R=r,\ \dim W=d\}$, with projections $\pi_1,\pi_2$. Their fibers are
\[
 \pi_1^{-1}(R)=\Gr(d-r,V/R),\qquad
 \pi_2^{-1}(W)=\Gr(r,W).
\]
Both maps are locally trivial Grassmann bundles, hence open and onto. For every given dense open $O_j\subset\Gr(r,V)$,
$U_j=\pi_2(\pi_1^{-1}(O_j))$ is open and dense.
By the Baire category theorem in the classical topology choose
\[
 V'\in U\cap\bigcap_j U_j .
\]
Then $O_j\cap\Gr(r,V')$ is nonempty and open for each $j$. It is dense by irreducibility, as required.
\end{proof}

\begin{corollary}\label{plus}
If $h=\dim H^0(X,\cA)$ and $h^q\ge 2nq+2$, there is an embedding in $\PP^{2nq+1}$ with polarization $\cA^{\bo q}$ for which \eqref{productbound} holds for a very general choice simultaneously for all finite $F$. For $D=I_q$ and $r=n$ this is the embedding $\iota_+$ in Theorem~\ref{integers}.
\end{corollary}
\begin{proof}
Apply Lemma~\ref{flags} to the opens of Lemma~\ref{product}, with $m=nq$ and with $r$ equations. For consecutive sites apply Lemma~\ref{extensions} and count the $\max\{0,N-q+1\}$ internal tests.
\end{proof}

\section{Consecutive windows on the integers}\label{sec:integers}
Section~\ref{multi} proves Theorem~\ref{integers}\,\textup{(2)} by leaving several residue classes free. Section~\ref{oneclass} gives a projection for one free class. In Section~\ref{nine} we prove that it embeds $(\PP^1)^q$ for $q\ge9$. Section~\ref{smallall} treats general alphabets, proves Theorem~\ref{integers}\,\textup{(1)} and transfers the construction to cyclic quotients.

\subsection{Several free residue classes}\label{multi}
Each interval of length $q$ meets each class of $J=\Z/q\Z$ once. We fix letters on a set $K\subset J$, choose periodic parameters on a second set and allow the remaining coordinates to vary independently in each period. Write $\omega:K\to\{0,1\}$ for the fixed letters. A rotation by $j$ assigns $\omega(i-j)$ at $i\in K+j$. Two rotations $j,j'$ conflict at $i$ if
\[
 i\in(K+j)\cap(K+j'),\qquad \omega(i-j)\ne\omega(i-j').
\]
We choose $\omega$ so that the rotations can be distinguished in each of three groups of tensor factors.

\begin{lemma}\label{partition}
For all sufficiently large $q$ one can choose $\omega:K\to\{0,1\}$ and a partition $J=J_1\sqcup J_2\sqcup J_3$ such that $|K|\le8\lceil\sqrt q\rceil+14$ and each $J_i$ contains a conflict between any two distinct rotations.
\end{lemma}
\begin{proof}
Put $m=\lceil\sqrt q\rceil$ and take
\[
 (b_1,\ldots,b_7)=(0,16,33,51,70,90,111),\qquad
 a_i=\left\lfloor qb_i/133+1/2\right\rfloor\pmod q .
\]
Write $\|x\|_q=\min_{l\in\Z}|x-lq|$. The $21$ values
$\|b_i-b_j\|_{133}$, $i<j$, in increasing order are
\[
 16,17,18,19,20,21,22,33,35,37,38,39,41,43,51,54,55,57,59,60,63.
\]
Thus the $42$ ordered nonzero differences are distinct modulo $133$.
For $\Delta=\{0\}\cup\{a_i-a_j:i\ne j\}$ and the largest gap $G_q$ between consecutive $a_i$, rounding gives, for large $q$,
\[
 |\Delta|=43,\qquad
 \min_{\delta\ne\delta'\in\Delta}\|\delta-\delta'\|_q
 \ge q/133-2>2m,\qquad G_q\le22q/133+1.
\]
Since $44/133<1/3$, it follows that
\begin{equation}\label{roundgap}
 2G_q+m+2<\lfloor q/3\rfloor .
\end{equation}
Put $R_i=a_i+I_m$, $R=\bigcup_i R_i$ and $T=\{lm:0\le lm<q,\ l\in\Z\}$. Prescribe one on $R$ and zero on
\[
 Z=(T\setminus R)\cup\bigcup_i\{a_i-1,a_i+m\}.
\]
The separation of the starts gives $R\cap Z=\varnothing$ and
$|K|=|R\cup Z|\le7m+14+\lceil q/m\rceil\le8m+14$.

Fix $d\ne0$ in $J$. If $1\le d\le m$, then $a_i-1+d\in R_i\cap(Z+d)$ for every $i$. For $-m\le d\le-1$ use $a_i+m+d$ instead. If $\|d\|_q>m$, then
\[
 R_i\cap(R_j+d)\ne\varnothing
 \ \Longrightarrow\ i\ne j,\quad \|d-(a_i-a_j)\|_q\le m-1 .
\]
At most one ordered pair satisfies this inequality. Each of the other runs meets $T+d$ since the largest gap in $T$ is at most $m$. Such a meeting point lies in $(T\setminus R)+d$. Hence at least six runs contain a conflict.

Take three consecutive intervals with lengths differing by at most one. For rotations by $u,v$, use $d=v-u$ and translate the preceding conflicts by $u$. In each interval the second start of the rotated runs occurs within $2G_q$ positions of the left endpoint. By \eqref{roundgap} the interval contains two full runs, at least one of which contains a conflict.
\end{proof}

Set $E=H^0(X,\cA)^*$ and $h=\dim E$. Choose a basis containing representatives $e_0,e_1$ of two distinct points of $X\subset\PP(E)$. A prescribed symbol stands for its basis vector. Divide the remaining sites into a set $S$ of $s$ free sites and a set $C$ of $c$ parameter sites, where
\begin{equation}\label{allocation}
 s=\left\lfloor\frac{q-|K|-2}{2n+1}\right\rfloor,\qquad c=q-|K|-s\ge 2ns+2.
\end{equation}
We work with $q$ large enough that $s\ge1$ and $h^s\ge 2ns+2$. Put $W=E^{\otimes c}$. Inserting the prescribed vectors and rotating all positions by $j$ defines
\[
 \theta_j:E^{\otimes s}\otimes W\longrightarrow E^{\otimes q},\qquad
 U_j=\operatorname{im}\theta_j .
\]
The order inside each list of sites is kept fixed. The $U_j$ have disjoint coordinate supports. In the grouping of tensor factors given by $J_1,J_2,J_3$ we have
\[
 U_j=U_{j,1}\otimes U_{j,2}\otimes U_{j,3}.
\]
For each $i$, the sum of the $U_{j,i}$ over $j$ is direct by Lemma~\ref{partition}.

For $i\in\{1,2,3\}$ write $F_i(v):A_i^*\to\bigotimes_{k\ne i}A_k$ for contraction in the $i$th factor of $v\in A_1\otimes A_2\otimes A_3$. We use the following fact about the ranks of these maps.

\begin{lemma}\label{threeblocks}
For $1\le i\le3$ suppose that the subspaces $U_{j,i}\subset A_i$ form a direct sum. Put
\[
 0\ne v=\sum_j v_j,\qquad v_j\in\bigotimes_{i=1}^3 U_{j,i},
 \qquad I=\{j:v_j\ne0\}.
\]
Let $\Sigma$ be the affine cone of pure tensors. Then
\[
 v\in\Sigma+\Sigma\ \Longrightarrow\ |I|\le2,\qquad
 v\in T_p\Sigma,\ p\in\Sigma\setminus\{0\}\ \Longrightarrow\ |I|=1 .
\]
If $I=\{j,k\}$ and $v=u+w$ with $u,w\in\Sigma$, then
$\{u,w\}=\{v_j,v_k\}$.
\end{lemma}
\begin{proof}
The restrictions $A_i^*\to\bigoplus_j U_{j,i}^*$ are onto, and the images of the block contractions lie in a direct sum. Hence
\[
 |I|\le\sum_{j\in I}\rk F_i(v_j)=\rk F_i(v).
\]
For $v=u+w$ with $u,w\in\Sigma$ the right side is at most two. For $v\in T_p\Sigma$ write
\[
 v=w_1\otimes p_2\otimes p_3+p_1\otimes w_2\otimes p_3
       +p_1\otimes p_2\otimes w_3 .
\]
Then $\rk F_i(v)\le\dim\langle p_i,w_i\rangle\le2$.

Suppose $I=\{j,k\}$. Each block has rank one in every contraction. Rank one in the first factor splits off a vector, and rank one in the second splits the remaining matrix. Thus
\[
 v_j=a_1\otimes a_2\otimes a_3,\qquad
 v_k=b_1\otimes b_2\otimes b_3,\qquad
 \dim\langle a_i,b_i\rangle=2 .
\]
In the bases $(a_i,b_i)$ for $i=2,3$ the image of $F_1(v)$ is
\[
 \langle a_2\otimes a_3,b_2\otimes b_3\rangle
 \simeq\left\{\begin{pmatrix}s&0\\0&t\end{pmatrix}:s,t\in\C\right\}.
\]
The rank-one locus has exactly two projective points, given by $st=0$. In any decomposition $v=u+w$ the last two factors of $u,w$ therefore give these two lines. Comparing their coefficients in $A_1$ gives $\{u,w\}=\{v_j,v_k\}$.

In the tangent case, $\rk F_i(v)=2$ forces $p_i,w_i$ to be independent for each $i$. In the bases $(p_i,w_i)$ for $i=2,3$ we obtain instead
\[
 \operatorname{im} F_1(v)\simeq
 \left\{\begin{pmatrix}s&t\\t&0\end{pmatrix}:s,t\in\C\right\}.
\]
Its determinant is $-t^2$, so it contains only one projective rank-one point. This contradiction gives $|I|=1$.
\end{proof}

To separate the two possible nonzero blocks in Lemma~\ref{threeblocks}, we choose maps $M_j:E^{\otimes s}\to B$ with $\dim B=2ns+2$ such that each $\PP(M_j)$ embeds $X^s$ and the images are pairwise disjoint. Lemma~\ref{flags} gives one such embedding with image $Y_0\subset\PP(B)$. For $G=\operatorname{PGL}(B)$ and $x,y\in Y_0$,
\[
 \codim_G\{g:gx=y\}=2ns+1>2\dim Y_0 .
\]
Thus $gY_0\cap Y_0=\varnothing$ for general $g$. Repeating this choice finitely many times gives the required maps.

Let $U_*$ be the span of the unused basis words. Define the linear map
\begin{equation}\label{multiprojection}
 \Pi:E^{\otimes q}=U_*\oplus\bigoplus_j U_j
 \longrightarrow U_*\oplus (B\otimes W),\qquad
 \Pi|_{U_*}=\mathrm{id},\qquad
 \Pi\theta_j(v\otimes u)=M_jv\otimes u.
\end{equation}
The target of the induced projective map is the projectivization of the image of $\Pi$.

\begin{proposition}\label{multiseparate}
The projection \eqref{multiprojection} induces a closed embedding of $X^q$.
\end{proposition}
\begin{proof}
Let $\widehat X_j\subset E^{\otimes j}$ denote the affine cone over $X^j$. By \cite[Tag 0E8S]{Stacks} it suffices to prove
\[
 \ker\Pi\cap(\widehat X_q+\widehat X_q)=\{0\},
 \qquad \ker\Pi\cap T_p\widehat X_q=\{0\}
 \quad(0\ne p\in\widehat X_q).
\]
Suppose that $v\ne0$ belongs to one of these intersections. Since $\Pi|_{U_*}=\mathrm{id}$ and $\Pi(U_j)\subset B\otimes W$,
\[
 v=\sum_{j\in J}v_j,\qquad v_j\in U_j,\qquad \sum_j\Pi v_j=0.
\]
Grouping by $J_1,J_2,J_3$ sends pure tensors to pure tensors and preserves the tangent condition. Lemma~\ref{threeblocks} leaves two cases.

If $v_j,v_k$ are the only nonzero terms and $j\ne k$, the lemma identifies them with the two original product tensors. Thus for $i=j,k$,
\[
 v_i=\theta_i(x_i\otimes u_i),\qquad
 0\ne x_i\in\widehat X_s,\quad 0\ne u_i\in W,\qquad
 \Pi v_i=M_ix_i\otimes u_i\ne0.
\]
Cancellation would imply $[M_jx_j]=[M_kx_k]$, contrary to the disjointness of the two images.

If $v=v_j$, write $v=\theta_j(w_0)$ and choose $\eta\in W^*$ with
$w=(1\otimes\eta)w_0\ne0$. Then
\[
 M_jw=(1\otimes\eta)\Pi v=0 .
\]
The contraction on the whole tensor space first undoes the rotation, then applies the prescribed dual basis vectors and $\eta$. On a product $p$ it has the form $p\mapsto c(p)p_S$, where $p_S$ is the product of the free factors. It therefore sends a sum of two products into $\widehat X_s+\widehat X_s$. For a tangent vector use local lifts of the factors of a smooth arc $p(t)$ with $p'(0)=v$. Its contraction is
\[
 w=c'(0)p_S(0)+c(0)p_S'(0)\in T_{p_S(0)}\widehat X_s.
\]
This formula also holds when $c(0)=0$. In either case $M_jw=0$ contradicts the fact that $M_j$ defines a closed embedding.
\end{proof}

\begin{proof}[Proof of Theorem~\ref{integers}\,\textup{(2)}]
Extend each of the $n$ defining forms from the image of $\Pi$ to its full target. For a basis $(b_j)$ of $B$ and the extended forms $f_1,\ldots,f_n$, put
\[
  \lambda_{ij}(w)=f_i(b_j\otimes w),\qquad
  1\le i\le n,\quad 1\le j\le 2ns+2 .
\]
Then $f_i(b\otimes u)=0$ for every $i$ and every $b\in B$ if and only if $\lambda_{ij}(u)=0$ for all $i,j$. All $n(2ns+2)$ coefficients have a common zero $[u]\in X^C\subset\PP(W)$ by \eqref{allocation} and the projective dimension theorem. Repeat these letters and the prescribed ones with period $q$. Every translated window is now a rotation of a word of the form $\theta_0(v\otimes u)$ for some product $v$ on the free sites. All the equations vanish by \eqref{multiprojection}, with no compatibility condition on letters at different free sites. Thus
\[
 \dc P_{I_N}\ge ns\lfloor N/q\rfloor,\qquad
 \md(Y(L),\sigma)\ge 2ns/q
\]
by Theorem~\ref{blockformula}. More explicitly, \eqref{allocation} gives
\[
 \frac{2ns}{q}\ge\frac{2n}{2n+1}
 \left(1-\frac{8\lceil\sqrt q\rceil+2n+17}{q}\right),
\]
which proves \eqref{manybound}.

The property holds for every section and so persists under further embedding projections. The unused space has dimension $h^q-qh^{q-|K|}$. Since $|K|\ge7\lceil\sqrt q\rceil$ in the construction, this dimension exceeds $2nq+2$ for large $q$. Project to $\PP^{2nq+1}$ by Lemma~\ref{flags}. Corollary~\ref{plus} supplies the comparison.
\end{proof}

\subsection{One free residue class}\label{oneclass}
For the smallest windows used here we replace the three-part separation in Section~\ref{multi} by a calculation with basis words. The next theorem gives an explicit bound for a general alphabet. For the projective line we will use the smaller bound $q\ge9$ of Theorem~\ref{integers}\,\textup{(1)}.

\begin{theorem}\label{explicitsize}
Fix a very ample line bundle $\cA$ on $X$, and write $h=\dim H^0(X,\cA)$. If $q\ge 2h+5+2\lceil\sqrt{4h+2}\rceil$ and $D=I_q$, there are two nondegenerate embeddings of $X^q$ in $\PP^{2nq+1}$ with polarization $\cA^{\bo q}$. For the first, \emph{every} linear section of codimension $n$ permits a free residue class in the sense of \eqref{freeclass}. Consequently
\[
 \ldim(Y(L);L)\ge n/q,\qquad \md(Y(L),\sigma)\ge 2n/q .
\]
For the second embedding, a very general section of codimension $n$ satisfies the following equality for all $N\ge1$.
\[
 \dc P_{I_N}=\dc Q_{I_N}=n\min\{N,q-1\}.
\]
\end{theorem}

Say that $Y(L)$ admits a \emph{free residue class} if for some $b\in\res$ and some $u_c\in X$, $c\ne b$, we have
\begin{equation}\label{freeclass}
 \{x\in X^\Z:\ \forall j\in\Z\setminus(b+q\Z),\ x_j=u_{j\bmod q}\}\subset Y(L).
\end{equation}
This closed subset is invariant under $\sigma^q$, and with that action it is conjugate to the full shift on $X$.

\begin{lemma}\label{dimension}
If \eqref{freeclass} holds, then $\dc P_{I_N}\ge n\lceil N/q\rceil$ and $\md(Y(L),\sigma)\ge 2n/q$. Conversely, if $\dc Q_{I_N}$ is bounded independently of $N$, then $\md(Y(L),\sigma)=0$.
\end{lemma}
\begin{proof}
Write $N=lq+r_0$ with $0\le r_0<q$. Since $\sigma^jY(L)=Y(L)$, we may move the free class to $0$. Then
\[
 m_N=|I_N\cap q\Z|=l+\mathbf 1_{\{r_0>0\}}=\lceil N/q\rceil .
\]
Fix all other coordinates as in \eqref{freeclass}. Every tuple in $X^{m_N}$ extends by assigning arbitrary values at the remaining free sites. Hence
\[
 X^{m_N}\simeq\prod_{i\in I_N}Z_i\subset P_{I_N},
 \quad Z_i=\begin{cases}X,&q\mid i,\\
 \{u_{i\bmod q}\},&q\nmid i,\end{cases}
\]
where the $u_c$ have been relabeled after shifting. By Theorem~\ref{blockformula},
\[
 \tfrac12\md(Y(L),\sigma)
 =\lim_{N\to\infty}\frac{\dc P_{I_N}}N
 \ge n\lim_{N\to\infty}\frac{m_N}N=\frac nq .
\]
Conversely, if $\dc Q_{I_N}\le C$ for all $N$, then
$0\le N^{-1}\dc P_{I_N}\le C/N\to0$.
\end{proof}

Choose a closed embedding $X\hookrightarrow\PP(E)$ by $\cA$, where $E=H^0(X,\cA)^*$ has dimension $h$. Choose a basis $e_0,\ldots,e_{h-1}$ with $[e_0],[e_1]\in X$. Start with the Segre embedding in $\PP(E^{\otimes q})$. Set $J=\res$ and index its tensor factors by $J$. Let $\tau_j$ move the factor in position $i$ to $i+j$.

Consider a word on $J$ with some entries prescribed to be $e_0$ or $e_1$, a distinguished variable at $b$, and $2h$ other variables on a set $C$. Put $W=\bigotimes_{c\in C} E$, ordering factors by their representatives in $I_q$. Inserting the fixed vectors gives an injection
\[
 \theta:E\otimes W\longrightarrow E^{\otimes q},\qquad
 \theta_j=\tau_j\theta,\qquad U_j=\operatorname{im}\theta_j .
\]
We choose the word so that for any two distinct rotations at least one coordinate is prescribed differently in the two words. Thus the $U_j$ are spanned by disjoint sets of basis vectors. We call these sets the coordinate supports of the $U_j$. Write
\begin{equation}\label{projection}
 E^{\otimes q}=U_*\oplus\bigoplus_{j\in J}U_j,\qquad
 \Pi:E^{\otimes q}\longrightarrow U_*\oplus (B\otimes W),
 \quad \dim B=2h,
\end{equation}
where $U_*$ is spanned by the unused basis vectors. Take linear injections $M_j:E\to B$. On $U_*$ let $\Pi$ be the identity and on $U_j$ put
\begin{equation}\label{restriction}
 \Pi\theta_j(x\otimes u)=M_jx\otimes u.
\end{equation}
For $j\ne k$ we always choose $M_j E\oplus M_k E=B$, so $\Pi$ is onto.

\begin{proposition}\label{freeprop}
If $\Pi$ induces a closed embedding on $X^q$, every codimension-$n$ linear section of this embedding admits a free residue class. This property persists under any further linear projection which is a closed embedding on $X^q$.
\end{proposition}

\begin{proof}
Let $\ell_1,\ldots,\ell_n$ define the section, and fix a basis $b_1,\ldots,b_{2h}$ of $B$. Put $f_{\nu,k}(w)=\ell_\nu(b_k\otimes w)$. Thus
\[
 \ell_\nu\Big(\sum_k t_k b_k\otimes w\Big)=\sum_k t_k f_{\nu,k}(w).
\]
In $\PP(W)$ consider the linear space defined by
\begin{equation}\label{controls}
 f_{\nu,k}(u)=0,\qquad 1\le \nu\le n,\quad 1\le k\le 2h .
\end{equation}
Its codimension is at most $2hn=\dc X^C$. By the projective dimension theorem \cite[Chapter~I, Theorem~7.2]{Hart}, it contains a point
$[u]=[\bigotimes_{c\in C}u_c]\in X^C$.

Fix these values and the prescribed letters periodically. For every $i\in\Z$, the interval $i+I_q$ contains a unique $p_i\equiv b\bmod q$. If $x$ represents the letter at $p_i$, write $M_{-i}x=\sum_k t_k(x)b_k$. Then
\[
 \ell_\nu\Pi\theta_{-i}(x\otimes u)
 =\ell_\nu(M_{-i}x\otimes u)
 =\sum_{k=1}^{2h}t_k(x)f_{\nu,k}(u)=0 .
\]
The same $u$ works for all $i$ and all $[x]\in X$, which gives \eqref{freeclass}. For a further projection $A$ replace $\ell_\nu$ by $\ell_\nu\circ A$.
\end{proof}

To prove that $\PP(\Pi)$ restricts to a closed embedding of the Segre variety, it suffices to exclude from $\ker\Pi$ all nonzero sums of two pure tensors and all nonzero vectors tangent to the affine cone at its nonzero pure tensors. This excludes base points, identifies no two projective points and kills no projective tangent direction. The point and tangent criterion for a very ample subsystem then applies \cite[Tag 0E8S]{Stacks}.

Give a basis word $e_{a_0}\otimes\cdots\otimes e_{a_{q-1}}$ weight $\sum_i a_i$. For a nonzero tensor $v$, let $\mathcal M(v)$ be the set of basis words with nonzero coefficient of least weight. The Hamming distance between two words counts the coordinates where they differ.

\begin{lemma}\label{lowlemma}
Suppose $v$ is a sum of two pure tensors or a vector tangent to the affine Segre cone at a nonzero pure tensor. If $\size{\mathcal M(v)}\ge3$, all words in $\mathcal M(v)$ are obtained from a common word by changing one coordinate. In particular their pairwise Hamming distances are at most two.
\end{lemma}
\begin{proof}
For a nonzero vector $p_i$ put $a_i=\min\{j:(p_i)_j\ne0\}$.
The unique least word of $p=\bigotimes_i p_i$ is $a=(a_i)_i$ and its weight is $|a|=\sum_i a_i$. A sum of two products has at most two least words unless their leading terms cancel. In that case, after rescaling,
\[
 v=\lambda\left(\bigotimes_i p_i-\bigotimes_i z_i\right)
 =\lambda\sum_i
 \Big(\bigotimes_{j<i}z_j\Big)\otimes(p_i-z_i)
 \otimes\Big(\bigotimes_{j>i}p_j\Big),
\]
where both $p_i,z_i$ have leading term $e_{a_i}$. For $p_i\ne z_i$ let $b_i$ be the least index in $p_i-z_i$. Then $b_i>a_i$, and the leading word of the $i$-th term is
\[
 a^{(i)}=(a_0,\ldots,a_{i-1},b_i,a_{i+1},\ldots,a_{q-1}),
 \qquad |a^{(i)}|=|a|+b_i-a_i .
\]
These words are distinct. At the smallest weight no cancellation is possible, so $\mathcal M(v)$ consists of those $a^{(i)}$ minimizing $b_i-a_i$.

For a tangent vector normalize $(p_i)_{a_i}=1$. Differentiate the tensor product and subtract the $e_{a_i}$ coefficient times $p_i$ from each derivative, absorbing the removed terms into $cp$. This gives

\begin{equation}\label{tangent}
 v=c p+\sum_i p_0\otimes\cdots\otimes p_{i-1}\otimes w_i\otimes p_{i+1}\otimes\cdots\otimes p_{q-1},
\end{equation}
with $(w_i)_{a_i}=0$. If $w_i\ne0$, its least index $b_i$ satisfies $b_i\ne a_i$. The corresponding leading words $a^{(i)}$ are distinct and their weights differ from $|a|$. Thus $cp$ cannot contribute to three or more least words. In both cases
\[
 \mathcal M(v)\subset\{a^{(i)}:b_i\text{ is defined}\},
 \qquad d_{\rm Ham}(a^{(i)},a^{(j)})\le2 .
\]
\end{proof}

For $h=2$ identify a word with its set of ones $S\subset J$, and denote its coefficient by $v_S$. We reserve $S+j$ for the cyclic translate of $S$ by $j\in J$.

\begin{lemma}\label{binary}
Under the hypotheses of Lemma~\ref{lowlemma} with $h=2$ and $\size{\mathcal M(v)}\ge3$, there is a set $P\subset J$ such that one of the following holds.
\begin{enumerate}
\item All minimal words are $P\cup\{i\}$ with $i\notin P$, and every supported word contains $P$. For each $\ell\notin P$ with $v_{P\cup\{\ell\}}=0$, there is a scalar $t_\ell$ such that for every minimal word $P\cup\{i\}$,
\begin{equation}\label{up}
 v_{P\cup\{i,\ell\}}=t_\ell v_{P\cup\{i\}}.
\end{equation}
\item All minimal words are $P\setminus\{i\}$ with $i\in P$, and every supported word contains at least $|P|-1$ elements of $P$. For each $\ell\notin P$ there is a scalar $t_\ell$ such that for every minimal word $P\setminus\{i\}$,
\begin{equation}\label{down}
 v_{(P\setminus\{i\})\cup\{\ell\}}=t_\ell v_{P\setminus\{i\}}.
\end{equation}
\end{enumerate}
\end{lemma}
\begin{proof}
For a difference of two products as in Lemma~\ref{lowlemma}, let $P$ be the common leading word. Both factors at $i\in P$ equal $e_1$. Off $P$ use $e_0+a_i e_1$ and $e_0+b_i e_1$. Up to a common nonzero scalar,
\[
 v_S=0\quad(P\not\subset S),\qquad
 v_{P\cup D}=\prod_{i\in D}a_i-\prod_{i\in D}b_i
 \quad(D\subset J\setminus P).
\]
Some $a_i\ne b_i$ since $v\ne0$. The least words have weight $|P|+1$. If $v_{P\cup\{\ell\}}=0$, then $a_\ell=b_\ell=t_\ell$ and
\[
 a_i a_\ell-b_i b_\ell=t_\ell(a_i-b_i).
\]
This proves \eqref{up}.

For \eqref{tangent} take $p_i=e_1,\ w_i=d_i e_0$ on $P$ and $p_i=e_0+t_i e_1,\ w_i=c_i e_1$ off $P$. A word omitting two elements of $P$ has zero coefficient. For $i\in P$, $D\subset J\setminus P$,
\[
 v_{(P\setminus\{i\})\cup D}=d_i\prod_{j\in D}t_j .
\]
If some $d_i\ne0$, the least weight is $|P|-1$ and this is \eqref{down}. Otherwise $v_P=c$, so $c=0$ by $|\mathcal M(v)|\ge3$. For distinct $i,\ell\notin P$ we obtain
\[
 v_{P\cup\{i\}}=c_i,\qquad
 v_{P\cup\{i,\ell\}}=c_i t_\ell+c_\ell t_i .
\]
Taking $c_\ell=0$ proves \eqref{up}.
\end{proof}

\subsection{Nine or more sites on the projective line}\label{nine}
Use the basis of $E=\C^2$ and prescribe the ones, the free position, the four parameter positions and the zeros by
\begin{equation}\label{marker}
 A=\{0,1\},\qquad b=2,\qquad C=\{3,4,5,7\},\qquad
 Z=\{6\}\cup\{8,\ldots,q-1\}.
\end{equation}
The sets $Z-A$ and $A-Z$ together cover all nonzero residues. Indeed they contain $[5,q-1]$ and $[1,q-5]$, respectively. Thus the subspaces $U_j$ in \eqref{projection} have disjoint coordinate supports. In particular each word occurring in them has a unique expression
\[
 S_\delta(T)+j,\qquad S_0(T)=A\cup T,\quad
 S_1(T)=A\cup T\cup\{2\},\quad T\subset C,\quad j\in J.
\]
Here and below adding $j$ translates every element modulo $q$.

Choose pairwise distinct complex numbers $\lambda_j$, for example the integers $0,\ldots,q-1$ in order. In \eqref{restriction} use
\begin{equation}\label{matrix}
 M_j=
 \begin{pmatrix}
 1&0\\
 \lambda_j&0\\
 \lambda_j^2&1\\
 0&\lambda_j
 \end{pmatrix}.
\end{equation}
For $j\ne k$ the four columns of $M_j,M_k$ are independent by the two Vandermonde determinants. In particular \eqref{projection} is onto. In the notation of Proposition~\ref{freeprop}, the restriction of a hyperplane to the $j$-th rotated word is
\begin{equation}\label{explicit}
 x_0(f_1+\lambda_j f_2+\lambda_j^2 f_3)(u)+
 x_1(f_3+\lambda_j f_4)(u).
\end{equation}
This is the four-equation construction from the introduction.

\begin{lemma}\label{triple}
If $0\ne v\in\ker\Pi$, then $\mathcal M(v)$ contains at least three distinct translates of a single word $S_\delta(T)$.
\end{lemma}
\begin{proof}
Fix $T$ and put $a_j=v_{S_0(T)+j}$, $b_j=v_{S_1(T)+j}$. The kernel equations for these coefficients are
\begin{equation}\label{kernel}
 \sum_j a_j=\sum_j\lambda_j a_j=0,\qquad
 \sum_j(\lambda_j^2 a_j+b_j)=\sum_j\lambda_j b_j=0.
\end{equation}
No coordinate outside the rotated words can occur. Choose $T$ giving a word of minimum weight. If it is of type zero, the first two equations force at least three nonzero $a_j$. If it is of type one, all $a_j$ for this $T$ vanish by minimality. The last two equations force at least three nonzero $b_j$.
\end{proof}

To compare three rotations of one word, we identify a binary word with its set of ones in $\Z/q\Z$.
\begin{lemma}\label{circle}
Let $P,S\subset J=\Z/q\Z$, and let $S+j_i$ $(0\le i\le2)$ be pairwise distinct. Suppose that for some $a_0,a_1,a_2\in J$ either
\[
 S+j_i=P\sqcup\{a_i\}\quad(0\le i\le2)
 \quad\text{or}\quad
 P=(S+j_i)\sqcup\{a_i\}\quad(0\le i\le2).
\]
Then $H=\langle j_1-j_0,j_2-j_0\rangle$ satisfies
\[
 |H|\ge3,\qquad P+H=P,\qquad a_i-a_0=j_i-j_0\quad(0\le i\le2).
\]
\end{lemma}
\begin{proof}
Translate $P$ and the $a_i$ by $-j_0$ and replace $j_i$ by $j_i-j_0$. Write $\zeta=\exp(2\pi\mathrm i/q)$ and $z(U)=\sum_{a\in U}\zeta^a$. Then
\[
 \zeta^{j_i} z(S)=z(P)\pm\zeta^{a_i}
\]
with the same sign for all $i$. The $a_i$ are distinct, so the circles
$|z|=|z(S)|$ and $|z-z(P)|=1$ have three distinct common points. Hence $z(P)=0$ and $\zeta^{a_i}=\zeta^{j_i+a_0}$. Translating the identity for $i=0$ by $j_i$ now gives $P+j_i=P$. Thus $P+H=P$ and $|H|\ge|\{0,j_1,j_2\}|=3$ in these coordinates.
\end{proof}

\begin{lemma}\label{exceptions}
Suppose $0\ne v\in\ker\Pi$ is a sum of two pure tensors or a tangent vector as in Lemma~\ref{lowlemma}. Then $q=9$. After a cyclic change of coordinates the only possibilities for the common set $P$ in Lemma~\ref{binary} and the unshifted word $S$ in Lemma~\ref{triple} are
\begin{equation}\label{cases}
 (P,S)=
 \begin{cases}
  (R_1,R_1\cup\{0\}) & \text{in the insertion case},\\
  (R_0\cup R_1,R_1\cup\{0,3\}) & \text{in the deletion case},
 \end{cases}
 \qquad R_i=i+\{0,3,6\}\pmod 9.
\end{equation}
In either case the three translates are indexed by $R_0$ and $S=S_0(T)$ for a subset $T\subset C$.
\end{lemma}
\begin{proof}
Apply Lemmas~\ref{binary}, \ref{triple} and~\ref{circle}, shifting so that one of the three words is $S=S_\delta(T)$. This reindexes the $\lambda_j$ in \eqref{kernel}, preserving distinctness. The set $P$ has a period $p$ dividing $q$ with $p\le q/3$. It cannot have period one, since $S$ contains $0,1$ and omits $6,8$.

For $q\ge10$ we have $q-p\ge8$. For $q=10,11$ this follows from divisibility, and for $q\ge12$ from $p\le q/3$. In the insertion case $P$ contains at least one of $0,1$. Translating that element by $-p$ puts a forbidden zero position in $P\subset S$. In the deletion case $P$ contains both $0,1$, hence also $q-p,q-p+1$. Deleting one element cannot remove both forbidden positions.

For $q=9$ necessarily $p=3$, so $P$ is a union of the $R_i$. In the insertion case $P$ misses $6,8$ and contains at least one of $0,1$, forcing $P=R_1$. In the deletion case it contains $R_0,R_1$ and cannot contain $R_2$, as $6$ and $8$ are both absent from $S$. Thus the deleted position is $6$. In both cases the three translating residues belong to the order-three subgroup, and neither displayed $S$ contains $2$.
\end{proof}

\begin{proposition}\label{binaryemb}
Let $q\ge9$, $J=\Z/q\Z$, $C=\{3,4,5,7\}$ and $\lambda_j\in\C$ $(j\in J)$ be pairwise distinct. In $(\C^2)^{\otimes q}$ let $e_S$ denote the basis tensor with ones at $S\subset J$ and zeros elsewhere. For $T\subset C$ put
\[
 S_0(T)=\{0,1\}\cup T,\qquad S_1(T)=\{0,1,2\}\cup T.
\]
Let $U_*$ be spanned by the $e_S$ with $S\ne S_\delta(T)+j$ for all $\delta,T,j$, and let $(w_T)_{T\subset C}$ be the standard basis of $\C^{16}$. Define
\[
 \Pi:(\C^2)^{\otimes q}\longrightarrow U_*\oplus(\C^4\otimes\C^{16})
\]
by $\Pi|_{U_*}=\mathrm{id}$ and, for each $T\subset C$ and $j\in J$, by
\[
 \Pi e_{S_\delta(T)+j}=
 \begin{cases}
 (1,\lambda_j,\lambda_j^2,0)^{\mathsf T}\otimes w_T,&\delta=0,\\[3pt]
 (0,0,1,\lambda_j)^{\mathsf T}\otimes w_T,&\delta=1.
 \end{cases}
\]
Then $\PP(\Pi)$ restricts to a closed embedding of the Segre variety $(\PP^1)^q$.
\end{proposition}
\begin{proof}
Let $0\ne v\in\ker\Pi$ be a sum of two pure tensors or a tangent vector. Lemma~\ref{exceptions} gives $q=9$. Put $R_i=i+\{0,3,6\}$ modulo nine. Rotating the sites and reindexing the $\lambda_j$ gives, for some $T\subset C$,
\[
 S=S_0(T),\quad S'=S\cup\{2\},\quad
 a_j=v_{S+j},\quad b_j=v_{S'+j},\qquad a_0a_3a_6\ne0.
\]
Set $c(U)=(|U\cap R_0|,|U\cap R_1|,|U\cap R_2|)$. If $P=R_1$, then $c(S)=(1,3,0)$ and $c(S')=(1,3,1)$. By Lemma~\ref{binary},
\[
 v_U\ne0\ \Longrightarrow\ |U\cap R_1|=3.
\]
If $P=R_0\cup R_1$, then $c(S)=(2,3,0)$ and $c(S')=(2,3,1)$. Now the same lemma gives
\[
 v_U\ne0\ \Longrightarrow\ |U\cap(R_0\cup R_1)|\ge5 .
\]
For $j\notin R_0$, the cyclic permutation of either triple gives $|(U+j)\cap R_1|\le1$ in the first case and $|(U+j)\cap(R_0\cup R_1)|\le4$ in the second, for $U=S,S'$. Thus $a_j=b_j=0$ off $R_0$.

Put $U=S\cup\{8\}$. Each $S_\delta(T')+k$ contains $k,k+1$ and omits $k+6,k+8$. We have
\[
 \{k:k,k+1\in U\}=
 \begin{cases}\{0,7,8\},&P=R_1,\\
 \{0,3,7,8\},&P=R_0\cup R_1 .
 \end{cases}
\]
For $k=0,3,7,8$ the respective forbidden positions $8,0,4,7$ belong to $U$ whenever that $k$ occurs. Thus $e_U\in U_*$, as are all its translates. Hence

\begin{equation}\label{forbidden}
 v_{(S\cup\{8\})+i}=0\qquad(i\in J).
\end{equation}
For $j\in R_0$ choose $i=j+3$ and $\ell=j+2=i+8\pmod9$. Then
\[
 \ell\in R_2,\quad \ell\notin P,\quad
 (S+i)\cup\{\ell\}=U+i,\quad (S+j)\cup\{\ell\}=S'+j .
\]
When $P=R_1$, the only consecutive pair in $P\cup\{\ell\}$ starts at $\ell-1$, but $(\ell-1)+6\in P$. Thus $v_{P\cup\{\ell\}}=0$. By \eqref{up} in this case and \eqref{down} in the other, one scalar $t_\ell$ satisfies
\[
 0=v_{(S+i)\cup\{\ell\}}=t_\ell a_i,\qquad
 b_j=v_{(S+j)\cup\{\ell\}}=t_\ell a_j .
\]
Since $a_i\ne0$, both $t_\ell$ and $b_j$ vanish.

Projecting $\Pi v=0$ onto the first three coordinates at $w_T$ now gives
\[
 \begin{pmatrix}1&1&1\\
 \lambda_0&\lambda_3&\lambda_6\\
 \lambda_0^2&\lambda_3^2&\lambda_6^2
 \end{pmatrix}
 \begin{pmatrix}a_0\\a_3\\a_6\end{pmatrix}=0.
\]
The determinant is $(\lambda_3-\lambda_0)(\lambda_6-\lambda_0)(\lambda_6-\lambda_3)\ne0$. This contradicts $a_0a_3a_6\ne0$. The embedding criterion \cite[Tag 0E8S]{Stacks} proves the claim.
\end{proof}

\begin{remark}\label{shear}
For $q\ge10$ one may omit the entry $\lambda_j^2$ from \eqref{matrix}. For $q=9$ setting this entry to zero puts a tangent vector in the kernel. At the basis tensor indexed by $R_1$, take a nontrivial linear combination of the three insertions at $0,3,6$ whose coefficients annihilate $1$ and $\lambda_j$. The third equation of \eqref{kernel} is precisely what rules out this vector.
\end{remark}

\subsection{General projective alphabets and cyclic quotients}\label{smallall}
For a general alphabet we use a longer window. We need only Lemma~\ref{lowlemma} from the separation argument.
Let $E$ and $h$ be as in Section~\ref{oneclass}. Put $t=2h+1$. We use a run of $k+2$ consecutive ones, where $2\le k\le t$ is an integer. The following length suffices.
\begin{equation}\label{widermask}
 q\ge t+k+4+2\lceil t/k\rceil .
\end{equation}
Write $k+2$ copies of $e_1$, then two copies of $e_0$. Divide the $t$ variable positions into successive groups of size $k$, allowing the last group to be shorter. After each group insert two copies of $e_0$. Fill any remaining positions with $e_0$. Choose any one variable position for $b$ and let the others form $C$. In \eqref{projection} put $B=E\oplus E$ and choose distinct $\lambda_j\in\C$. Define
\begin{equation}\label{graphs}
 M_j x=(x,\lambda_jx).
\end{equation}

\begin{proposition}\label{generalemb}
The rotated subspaces $U_j$ have disjoint coordinate supports, and $\Pi$ induces a closed embedding of $\PP(E)^q$.
\end{proposition}
\begin{proof}
Let $R=I_{k+2}$ be the run of ones and $Z$ the prescribed zeros. Write $L=k+2$, $\delta=\min_{m\in\Z}|d+mq|$ for $d\ne0$ in $J$. Since $q\ge2L$, the number of conflicting sites is
\[
 c(d)=|R\cap(Z+d)|+|(R+d)\cap Z|
     =|(R-d)\cap Z|+|(R+d)\cap Z|.
\]
If $1\le\delta<L$, each of $R+d,R-d$ extends by $\delta$ positions past one end of $R$. The first two positions at either end lie in $Z$, so $c(d)\ge2\min\{\delta,2\}$.
If $\delta\ge L$, both intervals avoid $R$. An interval of length $L$ meeting two variable groups contains the separating pair of zeros. If it meets at most one, it contains at least $L-k=2$ zeros. Hence for words $w_i,w_j$ in the respective supports,
\[
 d_{\rm Ham}(w_i,w_j)\ge c(j-i)\ge
 \begin{cases}2,&j-i=\pm1,\\4,&j-i\notin\{0,1,-1\}.\end{cases}
\]
In particular the supports are disjoint.

Take a least word of $0\ne v\in\ker\Pi$. Fix its unrotated basis indices on $\{b\}\cup C$, and let $c_j$ denote the coefficients of the $q$ rotations. Projecting to the corresponding coordinate in the two copies of $E\otimes W$ gives
\[
 \sum_j c_j=\sum_j\lambda_j c_j=0,\qquad
 \det\begin{pmatrix}1&1\\ \lambda_i&\lambda_j\end{pmatrix}\ne0\quad(i\ne j).
\]
Thus at least three $c_j$ are nonzero. Their words have the same weight. Two of the three residues are nonconsecutive since $q>3$. Their distance is at least four, contrary to Lemma~\ref{lowlemma} for a secant or tangent vector. Apply \cite[Tag 0E8S]{Stacks}.
\end{proof}

To obtain the stated bound in Theorem~\ref{explicitsize}, put $s=\lceil\sqrt{2t}\rceil$, $a=\lfloor s/2\rfloor$ and $k=2a$. Then $2\le k\le t$ and
\[
  2a(s-a)=\lfloor s^2/2\rfloor\ge t .
\]
Consequently $k+2\lceil t/k\rceil\le2s$, proving that $q\ge 2h+5+2\lceil\sqrt{4h+2}\rceil$ suffices.

\begin{remark}
There is a simple constraint on words in this construction. If $u$ sites are prescribed to be $e_0$ and $v$ to be $e_1$, the disjoint coordinate supports require every nonzero shift to occur as a difference between prescriptions of opposite types. Thus
\[
 q-1\le 2uv\le (u+v)^2/2=(q-t)^2/2.
\]
This explains the order of the additional $\sqrt{h}$ sites in the bound. It is a constraint on this choice of rotated coordinate subspaces, with no implication for arbitrary embeddings.
\end{remark}

In both constructions the periodic values supplied by Proposition~\ref{freeprop} can be counted for a general linear section. Let $\deg_{\cA}X$ be the degree of $X$ in the embedding defined by $\cA$.

\begin{proposition}\label{count}
Before any further projection, the scheme of parameter choices $[u]\in X^C$ satisfying \eqref{controls} for a general codimension-$n$ section consists of
\begin{equation}\label{degree}
 \frac{(2hn)!}{(n!)^{2h}}(\deg_{\cA}X)^{2h}
\end{equation}
distinct points. These are exactly the choices in the prescribed word for which the distinguished class is free. For the binary construction this gives $24$ disjoint copies of the full shift under $\sigma^q$ with the same designated free class.
\end{proposition}
\begin{proof}
For fixed $[u]$ the equations for all rotations and all $[x]\in X$ are precisely \eqref{controls}. Indeed $X$ spans $\PP(E)$, and any two different spaces $M_j E$ span $B$ together. As the $n$ defining forms vary, their restrictions to $B\otimes W$ vary independently and arbitrarily by \eqref{projection}. Thus the $2hn$ forms in \eqref{controls} are general hyperplanes on the Segre image of $X^C$. Bertini's theorem \cite[Tag 0FD6]{Stacks} gives a reduced intersection of dimension zero, of degree
\[
 \int_{X^{C}}\Big(\sum_{c\in C}\operatorname{pr}_c^*c_1(\cA)\Big)^{2hn}.
\]
Only the term with exponent $n$ on each factor contributes, giving \eqref{degree}. Distinct tuples give disjoint sets of sequences since at least one prescribed letter differs.
\end{proof}

\begin{proof}[Proof of Theorem~\ref{integers}\,\textup{(1)} and Theorem~\ref{explicitsize}]
Use Proposition~\ref{binaryemb} for $X=\PP^1$, $q\ge9$, and Proposition~\ref{generalemb} for the general construction. In both cases restrict to $X^q$. Since the complete product image spans $\PP(E^{\otimes q})$ and $\Pi$ is onto, the resulting system has dimension
\[
 D_q=\dim U_*+\dim B\dim W .
\]
For the binary construction, $\dim U_j=2^5$ and $\dim B\dim W=4\cdot2^4$. Thus
\[
 D_q=2^q-32q+64,\qquad
 D_9=288,\qquad D_{q+1}-D_q=2^q-32>2 .
\]
In particular $D_q\ge2q+2$. For the general construction,
\[
 \dim U_j=h^{2h+1},\qquad
 D_q=h^q-qh^{2h+1}+2h^{2h+1}.
\]
Here $h\ge n+1\ge2$ and $q\ge2h+6$. At $q=2h+6$ we have $h^5\ge4h+12$. Increasing $q$ by one multiplies $h^{q-2h-1}$ by $h\ge2$, so
\[
 h^{q-2h-1}\ge2q,\qquad D_q\ge(q+2)h^{2h+1}\ge2nq+2.
\]
By Lemma~\ref{flags} take a subsystem of dimension $2nq+2$ retaining the open condition of Proposition~\ref{count}. Proposition~\ref{freeprop} holds for every section of this subsystem. Lemmas~\ref{extensions} and~\ref{dimension} give, for $N\ge1$,
\[
 \dc P_{I_N}=\dc Q_{I_N}\ge n\lceil N/q\rceil,\qquad
 \ldim(Y(L);L)\ge n/q,\qquad \md(Y(L),\sigma)\ge2n/q .
\]
For the second embedding, Corollary~\ref{plus} gives the same polarization and target. For a very general section,
\[
 \dc P_{I_N}=\dc Q_{I_N}=nN-n\max\{0,N-q+1\}=n\min\{N,q-1\}.
\]
The last bound is independent of $N$, so $\md(Y(L),\sigma)=0$.
\end{proof}

\begin{corollary}\label{lattice}
Let $\rho:\G\to\res$ be a surjective homomorphism and suppose $\rho|_D$ is bijective. Under the hypotheses on $X,\cA,q$ in Theorem~\ref{integers} or~\ref{explicitsize}, the corresponding lower bounds on mean dimension hold for every codimension-$n$ section of one embedding of $X^D$. For another with the same target and polarization the mean dimension is zero for a very general section.
\end{corollary}
\begin{proof}
Write $D=\{d_j:j\in J\}$, where $J=\res$ and $\rho(d_j)=j$. Let $S\subset J$ be the free classes in the corresponding construction and set $s=|S|$. For each section choose the fixed and periodic letters $(u_j)_{j\notin S}$ as above. Since $\rho(gd_j)=\rho(g)+j$, every test sees the rotation by $-\rho(g)$. Hence
\[
 \{x\in X^\G:\ \forall g\in\G,\ \rho(g)\notin S\Rightarrow x(g)=u_{\rho(g)}\}\subset Y(L).
\]
Put $U=\rho^{-1}(S)$. For any finite $F\subset\G$, restriction to $F\cap U$ is onto $X^{F\cap U}$, so $\dc P_F\ge n|F\cap U|$.

For each $g$ we have $\sum_{j\in J}\mathbf1_U(gd_j)=s$. Summing over $F_i$ in a right F\o lner sequence gives
\[
 \left|\frac{|F_i\cap U|}{|F_i|}-\frac{s}{q}\right|
 \le\frac1q\sum_{j\in J}\frac{|F_i d_j\mathbin{\triangle}F_i|}{|F_i|}
 \longrightarrow0 .
\]
By Theorem~\ref{blockformula},
\[
 \md(Y(L),\G)=2\lim_i\frac{\dc P_{F_i}}{|F_i|}\ge \frac{2ns}{q}.
\]
Taking $s=1$ or $s$ as in \eqref{allocation} gives the claimed bounds. For a very general section of the comparison embedding, Corollary~\ref{plus} with $r=n$ gives $\md(Y(L),\G)=0$.
\end{proof}

As an example with a nonhomogeneous alphabet, let $X$ be a smooth plane quartic with $\cA=\cO_X(1)$. It has genus three and finite automorphism group. Here $n=1$ and $h=3$, so Theorem~\ref{explicitsize} applies with $q=19$. The two embeddings in $\PP^{39}$ have polarization $\cA^{\bo 19}$. For the first embedding every hyperplane gives mean dimension at least $2/19$. For the second a very general hyperplane gives zero.

For the integers the construction also works on any arithmetic progression of length $q$ and nonzero step, by applying it independently on each coset of the step subgroup. For the comparison embedding one uses Lemma~\ref{product} on intervals. The number of missing tests is bounded by the span of the progression.

\section{Finite subgroups and overlapping windows}\label{sec:finite}
Theorem~\ref{blockformula} reduces the proof of Theorem~\ref{subgroups} to a dimension estimate on one coset. Section~\ref{sec:orbit} gives this estimate by evaluating sections on a finite orbit. Section~\ref{sec:uniform} treats translates sharing columns and bounds each new fiber uniformly in the earlier columns. Section~\ref{sec:design} constructs the systems for Theorems~\ref{subgroups} and~\ref{overlap} and completes the proof of Theorem~\ref{universal}.

\subsection{Evaluation on a finite orbit}\label{sec:orbit}
Take $D=H$ as in Theorem~\ref{subgroups}, put $P=X^H$ and let $R_hx=(x(ha))_{a\in H}$. These maps give a right action on $P$. Put
\[
 T=\bigcap_{h\in H}R_h^{-1}L,\qquad
 a(x)=\rk\left(V\longrightarrow\bigoplus_{h\in H}\cL_{R_hx}\right),
 \qquad S_a=\{x:a(x)=a\}.
\]
Repeated orbit points do not increase the rank. We use $\dc\varnothing=-\infty$. A system \emph{interpolates $b$ points} if evaluation onto the sum of the fibers is surjective at every set of at most $b$ distinct points.

\begin{lemma}\label{orbit}
For a general section,
\begin{equation}\label{rankupper}
 \frac q2\md(Y(L),\G)=\dc T\le\max_{1\le a\le q}\{\dc S_a-ar\}.
\end{equation}
If $V$ interpolates $q$ points, then $\dc T=q(n-r)$.
\end{lemma}

\begin{proof}
Put $F^\circ=\{g\in F:gH\subset F\}$. On a full coset $gH\subset F$ write $x_g=(x(ga))_{a\in H}$. The tests at the centers $gh$ are equivalent to $x_g\in T$. No test contained in $F$ meets $F\setminus F^\circ$. Thus
\[
 Q_F\simeq T^{|F^\circ|/q}\times X^{F\setminus F^\circ}.
\]
Taking complex dimensions and dividing by $|F|$, we obtain
\[
 \frac{\dc Q_F}{|F|}
 =\frac{|F^\circ|}{|F|}\frac{\dc T}{q}
   +n\frac{|F\setminus F^\circ|}{|F|}.
\]
Since $F\setminus F^\circ=\bigcup_{h\in H}\{g\in F:gh\notin F\}$,
\[
 \frac{|F\setminus F^\circ|}{|F|}
 \le\sum_{h\in H}\frac{|Fh\setminus F|}{|F|}\longrightarrow0
\]
along a right F\o lner sequence. Theorem~\ref{blockformula} gives the equality in \eqref{rankupper} for every section.

Let $m=\dim V$ and $s=(s_1,\ldots,s_r)\in V^r$. On $S_a$ write
\[
 E_x:V\to\bigoplus_{h\in H}\cL_{R_hx},\qquad
 E_x(f)=(f(R_hx))_{h\in H}.
\]
The incidence $\mathcal I_a=\{(x,s):x\in S_a,\ s\in(\ker E_x)^r\}$ is a vector bundle over $S_a$ of rank $r(m-a)$. For an irreducible component $C$ of $\mathcal I_a$ dominating $V^r$, the fiber dimension theorem \cite[Chapter~I, Exercise~3.22]{Hart} gives, for general $s$,
\[
 \dc C_s=\dc C-rm\le\dc S_a-ar.
\]
The images of the other components lie in proper closed subsets after taking closures. Intersect the finitely many open conditions for all $a$ and all components. Since $T=\bigcup_a(\mathcal I_a)_s$, this proves the upper bound. The map sending an independent tuple to its span is an open frame bundle over $\Gr(r,V)$, and the condition depends only on the span.

If $V$ interpolates $q$ points, then $a(x)=|H\cdot x|$. For $K=\operatorname{Stab}_H(x)$ the coordinates are constant on sets $Kb$, $b\in H$. Hence
\[
 S_a\subset\bigcup_{[H:K]=a} P^K,\qquad P^K\simeq X^{K\backslash H},
 \qquad \dc S_a\le an .
\]
Theorem~\ref{blockformula} and \eqref{rankupper} now give
$q(n-r)\le\dc T\le\max_a a(n-r)=q(n-r)$.
\end{proof}

\begin{lemma}\label{genericrank}
Every embedding system on $P$ has $a(x)=q$ on a dense open set.
\end{lemma}
\begin{proof}
Fix $p\in X$ and a holomorphic arc $\gamma$ with $\gamma(0)=p$, $\gamma'(0)=v\ne0$. Put $\bar p=(p)_{a\in H}$ and define $x_e(z)=\gamma(z)$, $x_a(z)=p$ for $a\ne e$. In $T_{\bar p}P=\bigoplus_{a\in H}T_pX$,
\[
 (v_h)_a:=\left.\frac{d}{dz}x_{ha}(z)\right|_{z=0}
 =\begin{cases}v,&a=h^{-1},\\0,&a\ne h^{-1}.\end{cases}
\]
Thus the $v_h$ are independent. In an affine chart at the image of $\bar p$, let $\iota$ denote the embedding and put $u_h(z)=\iota(R_hx(z))$. Since $d\iota_{\bar p}$ is injective,
\[
 \lim_{z\to0}\bigwedge_{h\ne e}\frac{u_h(z)-u_e(z)}{z}
 =\bigwedge_{h\ne e}d\iota_{\bar p}(v_h-v_e)\ne0 .
\]
Here we fix any order of $H\setminus\{e\}$. For small $z\ne0$ the vectors $(1,u_h(z))$, $h\in H$, are linearly independent. They represent the evaluation functionals in local frames. Hence $a(x(z))=q$. The locus $a(x)<q$ is cut out by the $q$-rowed minors, so its complement is nonempty and dense in the irreducible variety $P$.
\end{proof}

The equality in Lemma~\ref{orbit} follows from Theorem~\ref{blockformula}. We now combine it with Lemma~\ref{genericrank} to prove the bounds in Theorem~\ref{subgroups}. In Section~\ref{sec:design} we construct the cyclic examples together with those for Theorem~\ref{overlap}.

\begin{proof}[Proof of the bounds in Theorem~\ref{subgroups}]
Put $t=\dc T$. Since $V$ defines an embedding,
\[
 a(x)=1\ \Longleftrightarrow\ \{R_hx:h\in H\}=\{x\}
 \ \Longleftrightarrow\ x\in\Delta_X .
\]
Here $\Delta_X$ is the constant diagonal in $X^H$. By Lemma~\ref{genericrank}, $\dc S_a\le qn-1$ for $a<q$. Thus
\[
 \dc S_a-ar\le
 \begin{cases}
 n-r,&a=1,\\
 qn-1-2r,&2\le a<q,\\
 q(n-r),&a=q .
 \end{cases}
\]
Combining \eqref{rankupper} with Theorem~\ref{blockformula} gives
\[
 q(n-r)\le t=\frac q2\md(Y(L),\G)
 \le\max\{q(n-r),qn-1-2r\}.\qedhere
\]
\end{proof}

For equivariant systems of an abelian group the incidence bound is exact. This also explains why forcing just two characters to survive is effective.

\begin{proposition}\label{abelian}
Suppose $H$ is abelian, $\cL$ is $H$-linearized and $V$ is invariant. Write $V=\bigoplus_{\chi\in\widehat H}V_\chi$. For $I\subset\widehat H$ put
\[
 Z_I=\bigcap_{\chi\notin I}\bigcap_{f\in V_\chi}\{x\in P:f(x)=0\}.
\]
Then for general sections
\begin{equation}\label{character}
 \dc T=\max_I(\dc Z_I-r|I|)=\max_a(\dc S_a-ar).
\end{equation}
In particular the expected value holds if and only if for every $I$ with $Z_I\ne\varnothing$,
\[
 \codim_P Z_I\ge r(q-|I|).
\]
\end{proposition}
\begin{proof}
Use the linearization to transport each value to $\cL_x$. With the convention giving $\chi(h)$ for the translated value (or replacing all characters by their inverses), write
\[
 I(x)=\{\chi:\ev_x(V_\chi)\ne0\},\qquad
 \operatorname{im} E_x=\bigoplus_{\chi\in I(x)}\C\!\cdot\!(\chi(h))_{h\in H}
\]
in a frame at $x$. Indeed, character orthogonality \cite[Chapter~2]{Serre} gives
\[
 \frac1q\sum_{h\in H}\chi(h)\overline{\psi(h)}=\mathbf1_{\{\chi=\psi\}},
 \qquad a(x)=|I(x)|.
\]
This uses the list indexed by $H$, even if orbit points repeat. Thus
\[
 S_a\subset\bigcup_{|I|=a}Z_I,\qquad
 \dc T\le\max_a(\dc S_a-ar)\le\max_I(\dc Z_I-r|I|)
\]
by Lemma~\ref{orbit}.

Write $s_\nu=\sum_\chi s_{\nu,\chi}$. For each $\nu$ and $x\in Z_I$, character orthogonality gives
\[
 \sum_{\chi\in I}\chi(h)s_{\nu,\chi}(x)=0\quad(h\in H)
 \quad\Longleftrightarrow\quad
 s_{\nu,\chi}(x)=0\quad(\chi\in I).
\]
Choose $I$ attaining the last maximum. It gives a value at least $qn-rq\ge0$ by comparison with $I=\widehat H$. In the complete embedding of $P$ by $\cL$, the $r|I|$ sections cut a largest component of $Z_I$ in dimension at least $\dc Z_I-r|I|$ \cite[Chapter~I, Theorem~7.2]{Hart}. Zero components of sections impose no condition. This gives both equalities. Finally,
\[
 \dc Z_I-r|I|\le q(n-r)
 \quad\Longleftrightarrow\quad
 \codim_P Z_I\ge r(q-|I|),
\]
which proves the criterion.
\end{proof}

We first realize a long interval of dimensions for an arbitrary finite group $H$. This construction uses disjoint translates of a subvariety. The sharper cyclic construction in Section~\ref{sec:design} allows translates to intersect.

A difference basis of $H$ is a set $K\subset H$ with $KK^{-1}=H$. Write $\Delta(H)$ for the minimum size of such a set. The decomposition theorem of Kozma and Lev \cite[Theorem~1]{KL}, in the difference-basis form of \cite[Theorem~2.1]{BG}, gives
\[
 \Delta(H)\le \frac{4}{\sqrt3}\sqrt q .
\]
Indeed take a factorization $H=AB$ with $|A|+|B|\le4\sqrt{q/3}$ and use $K=A\cup B^{-1}$.

\begin{theorem}\label{arbitraryH}
Let $D=H$ have order $q\ge2$, and let $X$ be arbitrary as in the introduction. Every integer $t$ in
\begin{equation}\label{largerange}
 q(n-r)\le t\le \max\{q(n-r),\, n(q-\Delta(H))-2r\}
\end{equation}
is realized by a nondegenerate embedding of $X^H$ in $\PP^{2nq+1}$ with mean dimension $2t/q$ for a general codimension-$r$ section. For any very ample $A$ on $X$ we may use the common polarization $(A^{\boxtimes H})^{\otimes k}$ for every sufficiently large $k$. In each example the same number is a lower bound for \emph{every} section of that codimension.
\end{theorem}

\begin{proof}
Let $P=X^H$, $B=A^{\boxtimes H}$ and $B_k=B^{\otimes k}$. For $s=(s_1,\ldots,s_r)$ the diagonal meets $L_s$ and
\[
 T=\{x:s_\nu(R_hx)=0,\ h\in H,\ 1\le\nu\le r\},
 \qquad \dc T\ge\dc P-qr=q(n-r).
\]
For the lower endpoint take the complete system. Fix $m\le q$ distinct points $p_1,\ldots,p_m$. For each $i$ choose $l_i\in H^0(P,B)$ with $l_i(p_i)\ne0$. For $j\ne i$ choose $l_{ij}\in H^0(P,B)$ with $l_{ij}(p_j)=0$ and $l_{ij}(p_i)\ne0$. If $k\ge q-1$, then
\[
 u_i=l_i^{\,k-m+1}\prod_{j\ne i}l_{ij}\in H^0(P,B_k),\qquad
 u_i(p_j)=0\ (j\ne i),\quad u_i(p_i)\ne0.
\]
Thus $H^0(P,B_k)$ interpolates $q$ points. For general equations, Lemma~\ref{orbit} gives $\dc T=q(n-r)$.

Suppose now that $t>q(n-r)$. Choose $K\subset H$ with $KK^{-1}=H$, $|K|=\Delta(H)$. For distinct $p_a\in X$, $a\in K$, put
\[
 z=t+2r\le n(q-|K|),\qquad
 D_K=\{x\in P:x_a=p_a\ (a\in K)\}\simeq X^{H\setminus K}.
\]
For $h\ne e$ write $h=ab^{-1}$ with $a,b\in K$. Then
\[
 x\in D_K\ \Longrightarrow\ (R_hx)_b=x_{hb}=p_a\ne p_b
 \ \Longrightarrow\ R_hx\notin D_K .
\]
For $h\ne h'$, applying an inverse translate gives $R_hD_K\cap R_{h'}D_K=\varnothing$.

Write $z=ln+s$, $0\le s<n$. Leave $l$ factors free. If $s>0$, take a smooth $s$-dimensional linear section in one more factor by Bertini \cite[Tag 0FD6]{Stacks}. Fix all remaining factors. This gives a smooth $Z\subset D_K$ with $\dc Z=z$. Set
\[
 Z_h=R_hZ,\qquad W=\bigsqcup_{h\in H}Z_h,\qquad
 D_k=H^0(Z,B_k|_Z).
\]
Use the permutation of the factors of $B$ to identify all the restriction spaces with $D_k$. By Serre vanishing \cite[Chapter~III, Theorem~5.2]{Hart}, for large $k$,
\[
 H^1(P,\cI_W\otimes B_k)=0,\qquad
 0\longrightarrow H^0(P,\cI_W\otimes B_k)
 \longrightarrow H^0(P,B_k)\xrightarrow{\rho_k} \bigoplus_{h\in H}D_k\longrightarrow0 ,
\]
where $\rho_k$ is restriction to the disjoint union $W$. Choose distinct scalars $\lambda_h$ and put
\begin{equation}\label{gluing}
 V=\rho_k^{-1}\{(f+\lambda_hg)_{h\in H}:f,g\in D_k\}.
\end{equation}

We prove that $V$ separates points and tangent vectors. We first restrict to $W$, then consider directions transverse to $W$ and finally use sections vanishing on $W$ to treat its complement.

For $h\ne h'$,

\[
 \det\begin{pmatrix}1&\lambda_h\\1&\lambda_{h'}\end{pmatrix}
 =\lambda_{h'}-\lambda_h\ne0 .
\]
Hence $V\to H^0(Z_h,B_k|_{Z_h})\oplus H^0(Z_{h'},B_k|_{Z_{h'}})$ is onto. Each restriction is very ample, so $V$ separates points on $W$ and tangent vectors in $T_xW$.

Choose $d$ so that $\cI_W\otimes B_d$ is globally generated \cite[Chapter~II, Theorem~5.17]{Hart}. In local frames at $x\in W$ the differentials of its sections span
\[
 N^*_{W/P,x}=\ker(T_x^*P\to T_x^*W).
\]
For $v\in T_xP\setminus T_xW$ choose $u$ with $du_x(v)\ne0$ and $w\in H^0(P,B_{k-d})$ with $w(x)\ne0$. Then
\[
 uw\in\ker\rho_k,\quad (uw)(x)=0,\quad d(uw)_x(v)=w(x)du_x(v)\ne0.
\]

For $m\le q$ and distinct $x_i\notin W$, choose $u\in H^0(P,\cI_W\otimes B_d)$ outside $\bigcup_i\ker\ev_{x_i}$. If $k-d\ge q$, the products used above and $u(x_i)\ne0$ give a surjection
\[
 uH^0(P,B_{k-d})\longrightarrow\bigoplus_{i=1}^m (B_k)_{x_i}.
\]
At each $x_i$, multiplication by $u$ is invertible on first jets. Very ampleness of $B_{k-d}$ gives all such jets there. The products vanish on $W$ and thus separate $x_i$ from every point of $W$. By \cite[Tag 0E8S]{Stacks}, $V$ defines a closed embedding.

For $x\in Z$, the evaluation vectors along its orbit span the two vectors $(1)_h$ and $(\lambda_h)_h$. This gives rank two throughout $W$. Outside $W$ the preceding surjection gives rank equal to the orbit size. Lemma~\ref{orbit}, applied to these strata, yields for general equations
\[
 \dc T\le\max\{z-2r,\max_{1\le a\le q}a(n-r)\}=t .
\]
Conversely, write $\rho_k(s_\nu)=(f_\nu+\lambda_hg_\nu)_h$. For every choice,
\[
 T\cap Z=\bigcap_{\nu=1}^r\{f_\nu=g_\nu=0\},\qquad
 \dc T\ge\dc(T\cap Z)\ge z-2r=t .
\]
Here $B_k|_Z$ is very ample and $z\ge2r$. The coset calculation in Lemma~\ref{orbit} gives $\md(Y(L),\G)=2\dc T/q$.

Finally, for fixed $0\ne u\in H^0(P,\cI_W\otimes B_d)$,
$\dim V\ge h^0(P,B_{k-d})\to\infty$. The same growth holds for the complete system. Apply Lemma~\ref{flags} with $m=nq$ to retain the nonempty open set of equations attaining the upper bound in a system of dimension $2nq+2$. The lower bound holds for every tuple in the subsystem. Taking the largest threshold over the finitely many $t$ gives a common $k$-range.
\end{proof}

\begin{corollary}\label{dense}
If $\G$ contains finite subgroups of unbounded order, then for every fixed $X$ and $r$ the closure of the set of mean dimensions of general codimension-$r$ rules with nontrivial finite subgroup windows is $[2(n-r),2n]$. If subgroup orders include arbitrarily large multiples of each positive integer, the set itself is $\mathbb Q\cap[2(n-r),2n)$.
\end{corollary}
\begin{proof}
The upper endpoint of \eqref{largerange} multiplied by $2/q$ tends to $2n$, and the mesh is $2/q$. Under the divisibility hypothesis choose $q$ large enough that a prescribed rational $v<2n$ in the interval has $qv/2$ integral and in \eqref{largerange}. The reverse inclusions follow from \eqref{range}.
\end{proof}

\begin{proof}[Proof of Corollary~\ref{rational}]
For each integer $q\ge2$, the group $\G=\Z\times(\mathbb Q/\Z)$ contains the cyclic subgroup
\[
 H_q=\{0\}\times\left(\frac1q\Z/\Z\right),\qquad |H_q|=q .
\]
In particular, for every positive integer $m$, the orders $|H_{jm}|=jm$ with $j\ge2$ are arbitrarily large multiples of $m$. By Corollary~\ref{dense}, the set of possible mean dimensions is exactly
\[
 \mathbb Q\cap[2(n-r),2n).\qedhere
\]
\end{proof}

\subsection{Uniform estimates for overlapping windows}\label{sec:uniform}

For a subgroup window, the equations on different left cosets are independent. The next result retains the entire interval of examples when consecutive translates share variables. A group is left-orderable if it admits a total order invariant under left multiplication.

\begin{theorem}\label{overlap}
Suppose $\La$ is a countably infinite left-orderable amenable group and $X$ admits a surjective morphism onto an elliptic curve. Fix a nonempty finite $S\subset\La$, an integer $q\ge2$ and a very ample line bundle $A$ on $X$. Put
\[
 \G=\La\times C_q,\qquad D=S\times C_q,\qquad B=A^{\boxtimes D}.
\]
For every sufficiently large $k$ and each integer $t$ in \eqref{range}, there is an embedding system $V_t\subset H^0(X^D,B^{\otimes k})$ such that for general $R\in\Gr(r,V_t)$,
\[
 \md(Y(L_R),\G)=\frac{2t}{q}.
\]
The systems $V_t$ can be chosen with a common dimension. The complete system gives the minimum $2(n-r)$.

If $|S|\ge2$, we may also require that for general $R$ and every infinite $U\subset X^{C_q}$,
\[
 U^\La\not\subset Y(L_R)\subset (X^{C_q})^\La .
\]
\end{theorem}

In particular, $S=\{0,1\}\subset\Z$ gives the excess $2/3$ on two adjacent columns for $X=E\times\PP^1$ with $r=2$ and $q=3$. The upper bound for arbitrary embeddings in Theorem~\ref{subgroups} concerns subgroup windows only.

The following sufficient condition also applies to windows without a subgroup factor.

\begin{theorem}\label{interpolation}
If $\G$ is left-orderable and $V$ interpolates $n(|D|-1)+1$ points, then a general codimension-$r$ section satisfies
\[
 \md(Y(L),\G)=2(n-r).
\]
In particular this holds for the complete system of $B^{\otimes k}$ for any very ample $B$ on $X^D$ and $k\ge\max\{1,n(|D|-1)\}$. For an arbitrary amenable $\G$ and every $\eta>0$, all sufficiently large $k$ give
\[
 2(n-r)\le\md(Y(L),\G)\le 2(n-r)+\eta
\]
on a nonempty Zariski open set of sections of the complete system of $B^{\otimes k}$.
\end{theorem}

The general-fiber estimate at a single fixed context does not control all configurations. We obtain uniformity by putting several distinct points of a putative exceptional fiber into one incidence space.

\begin{lemma}\label{uniform}
Let $P$ and $B_0$ be varieties with actions of a finite group $H$. Give $P\times B_0$ the diagonal action. For a locally closed $S_0\subset P\times B_0$ write $\pi:S_0\to B_0$ for the projection. Fix nonnegative integers $a,d$ such that
\[
 \sup_{y\in B_0}\dc\pi^{-1}(y)\le d .
\]
Put $b=\dc B_0$ and $N=b+1$. Suppose a linear system $V$ on $P\times B_0$ satisfies the following rank condition. For every $y\in B_0$ and any $p_1,\ldots,p_N\in\pi^{-1}(y)$ with pairwise disjoint $H$-orbits,
\[
 \rk\big(\ev_{\bigcup_{i=1}^N Hp_i}|_V\big)\ge Na .
\]
Then there is a nonempty Zariski open set $\Omega\subset V^r$ such that for every $s\in\Omega$ and every $y\in B_0$,
\begin{equation}\label{uniformbound}
 \dc\{x:(x,y)\in S_0,\ s_j|_{H\cdot(x,y)}=0\ (1\le j\le r)\}
 \le\max\{0,d-ar\}.
\end{equation}
\end{lemma}
\begin{proof}
In the $N$-fold fiber product of $S_0$ over $B_0$ put
\[
 D_N=\{(p_1,\dots,p_N):p_i\in S_0,\ \pi(p_1)=\cdots=\pi(p_N),
                  \ p_i\notin Hp_j\ (i\ne j)\}.
\]
The orbit restrictions remove finitely many closed graphs. Each fiber of $D_N\to B_0$ has dimension at most $Nd$, so $\dc D_N\le b+Nd$.
For $\mathbf p\in D_N$ let $E_{\mathbf p}$ be the joint evaluation on $\bigcup_i Hp_i$. On each rank stratum $D_{N,l}=\{\rk E_{\mathbf p}=l\}$ the incidence
\[
 \mathcal I_l=\{(\mathbf p,s):\mathbf p\in D_{N,l},\ s\in(\ker E_{\mathbf p})^r\}
\]
has dimension
\[
 \dc D_{N,l}+r(\dim V-l)\le r\dim V+b+N(d-ar)
\]
since $l\ge Na$. As in Lemma~\ref{orbit}, discard the nondominating components and apply the fiber dimension theorem to the others. Thus on a single nonempty open subset of $V^r$,
\[
 \dc\bigcup_l(\mathcal I_l)_s\le b+N(d-ar).
\]
Fix $s$ there. If the solution set over some $y$ has a component $C$ of dimension $u>\max\{0,d-ar\}$, then $u>0$. Each condition $p_i=hp_j$ cuts out a subset of $C^N$ of dimension at most $(N-1)u$. Consequently
\[
 Nu=\dc(C^N\cap D_N)\le b+N(d-ar).
\]
But $u,d,a,r$ are integers, so $Nu\ge N(d-ar+1)=b+N(d-ar)+1$. This contradiction proves the bound simultaneously for all $y$.
\end{proof}

We apply Lemma~\ref{uniform} to the last column of a window. Take $\La$ as in Theorem~\ref{overlap} and a finite group $H$ of order $q$, possibly trivial. Put $\G=\La\times H$, $P=X^H$, $D=S\times H$ and $M=P^S$. Left translation of $S$ only relabels the tests, so we may take $\max S=e$. Write
\[
 M=P\times B_0,\qquad B_0=P^{S\setminus\{e\}},\quad
 b=qn(|S|-1),\quad N=b+1.
\]
Here the first factor is the column at $e$, and $H$ acts simultaneously on all columns by $R_h$. For $y\in B_0$ let $T_y$ be the set of $x\in P$ for which all the translates by $H$ of $(x,y)$ lie in $L$.

\begin{lemma}\label{sweep}
If $\dc T_y\le u$ for all $y$, with $u\ge0$, then $\md(Y(L),\G)\le 2u/q$.
\end{lemma}
\begin{proof}
Take right F\o lner sets $F$ in $\La$ and list their elements in increasing order. At $g$ with $gS\subset F$ all sites $gs$, $s\ne e$, precede $g$ by left invariance. Over every prefix occurring in $Q_{F\times H}$ the next column lies in the corresponding $T_y$. At other sites the fiber dimension is at most $qn$. Applying the fiber dimension inequality to successive prefix projections gives
\[
 \dc Q_{F\times H}\le u|F|+qn\sum_{s\in S}|Fs\setminus F|.
\]
The products $F\times H$ are right F\o lner in $\G$. Apply Theorem~\ref{blockformula}.
\end{proof}

\begin{proposition}\label{expected}
If $V$ interpolates $qN$ points of $M$, a general section has mean dimension $2(n-r)$.
\end{proposition}
\begin{proof}
Stratify by the stabilizer $K\le H$ of $(x,y)$, of index $a$. For fixed $y$ the column $x$ is fixed by $K$, so its stratum has dimension at most $an$. Any $N$ disjoint orbits on this stratum have $Na$ distinct points. Lemma~\ref{uniform} bounds their solution fibers by $a(n-r)\le q(n-r)$. There are finitely many strata. Lemma~\ref{sweep} and Theorem~\ref{blockformula} give equality.
\end{proof}

\begin{proof}[Proof of Theorem~\ref{interpolation}]
For the first assertion use Proposition~\ref{expected} with $H$ trivial. For any very ample $B$, sections of $B^{\otimes k}$ interpolate $k+1$ points. To isolate one point multiply linear forms through each of the others missing that point, and complete the degree with a form nonzero there.

For the last assertion no order is needed. Fix a finite $F\subset\G$, set $I=\{g:gD\subset F\}$, and choose $k\ge |I|$ with $k\ge1$. Partition $X^F$ according to which of the $|I|$ tested blocks are identical. If a stratum has $a$ distinct blocks, fix $d_0\in D$. The coordinates at $gd_0$, $g\in I$, are constant within each block class. These $|I|$ sites are distinct, so the stratum has dimension at most $n(|F|-|I|+a)$. Interpolation imposes $ar$ independent conditions on the parameters. The incidence argument of Lemma~\ref{orbit} gives, for general equations,
\[
 \dc Q_F\le \max_{0\le a\le |I|}\{n(|F|-|I|)+a(n-r)\}=n|F|-r|I|
\]
after maximizing over the finitely many strata. Choose $F$ first so that $2r(1-|I|/|F|)<\eta$, possible by the right F\o lner property. The infimum in Theorem~\ref{blockformula} and $P_F\subset Q_F$ prove the estimate. Only one finite window is required for each tolerance.
\end{proof}

\subsection{Proofs of Theorems~\ref{subgroups}, \ref{overlap} and~\ref{universal}}\label{sec:design}
Let $H=C_q$ and $P=X^H$. We treat the subgroup case by taking a single column ($B_0$ a point and $N=1$), independently of the ambient group containing $H$. For the overlapping case use $M=P\times B_0$ as in Section~\ref{sec:uniform}. In both cases $B=A^{\boxtimes D}$ on $M$. The identical factors give a natural $H$-linearization.

\begin{lemma}\label{freedivisor}
Suppose $X$ admits a surjective morphism $f:X\to E$ to an elliptic curve. For every $1\le c\le qn$ there exists an invariant closed subset $Z\subset P$ of pure codimension $c$ on which $H$ acts freely.
\end{lemma}
\begin{proof}
Index $E^q$ by $\Z/q\Z$ and put $(Ry)_j=y_{j+1}$. In the endomorphism ring of $E^q$ define
\[
 U=\prod_{\substack{p\mid q\\p\ {\rm prime}}}(1-R^{q/p}).
\]
Let $\zeta$ be a primitive $q$th root of unity and $0\ne v\in T_0E$.
For $w=(\zeta^jv)_{j=0}^{q-1}$ we have
\[
 dR_0(w)=\zeta w,\qquad
 dU_0(w)=\prod_{p\mid q,\ p\ {\rm prime}}(1-\zeta^{q/p})w\ne0 .
\]
Thus some coordinate $u=\operatorname{pr}_jU:E^q\to E$ has nonzero differential. Its image is closed and has dimension one, so $u$ is onto.

Write $F=f^q:P\to E^q$ for the product map. If $x$ has a nontrivial stabilizer, this cyclic stabilizer contains a subgroup of prime order $p$. Hence
\[
 R^{q/p}F(x)=F(x),\qquad U(F(x))=0,\qquad (u\circ F)(x)=0.
\]
For any $a\in E\setminus\{0\}$, $D=(u\circ F)^{-1}(a)$ is nonempty by surjectivity. A local parameter at $a$ pulls back to a nonzero divisor on the integral variety $P$. Thus $D_{\rm red}$ is pure of dimension $qn-1$ and lies in the free locus.

Choose general hyperplanes $L_i$ in a very ample embedding of $P$ and set
\[
 Z'=D_{\rm red}\cap L_1\cap\cdots\cap L_{c-1},\qquad
 Z=\left(\bigcup_{h\in H}R_hZ'\right)_{\rm red}.
\]
At step $i$ each component has dimension $qn-i\ge1$ before cutting. It meets $L_i$ and is not contained in it. Hence the dimension drops by one on every component \cite[Chapter~I, Theorem~7.2]{Hart}. It follows that $Z$ is invariant, nonempty and pure of dimension $qn-c$. Freeness is preserved by translation.
\end{proof}

Fix such a $Z$, put $W=Z\times B_0$ and let $H_j(k)$ denote the eigenspace of the $j$th character in $H^0(M,B^{\otimes k})$, numbering the characters so that the first two are the trivial character and a faithful character. Define
\begin{equation}\label{system}
 V_c(k)=H_0(k)+H_1(k)+H^0(M,\cI_W\otimes B^{\otimes k}).
\end{equation}
In this construction we need only $q\ge3$. We use the complete system for the minimum.

\begin{lemma}\label{interp}
Fix an integer $J\ge2$. For all sufficiently large $k$, $V_c(k)$ is an embedding system. On any collection of at most $J$ disjoint $H$-orbits in $W$ the joint evaluation has rank twice the number of orbits. On at most $J$ disjoint orbits outside $W$ it has rank equal to the number of distinct points there.
\end{lemma}
\begin{proof}
Put $B_k=B^{\otimes k}$ and $J^1_x(B_k)=(B_k)_x/\mathfrak m_x^2(B_k)_x$, using the stalk at $x$. For distinct $x_1,\ldots,x_m$ choose sections $l_{ij}$ of $B$ with $l_{ij}(x_j)=0$, $l_{ij}(x_i)\ne0$ for $j\ne i$. For $k\ge2m-1$ set
\[
 u_i=b_i^{\,k-2m+1}\prod_{j\ne i}l_{ij}^2,\qquad
 b_i\in H^0(M,B),\quad b_i(x_i)\ne0.
\]
Then $u_i$ has degree $k-1$, is a unit in local frames at $x_i$, and vanishes to order at least two at the other points. Given $\xi_i\in J^1_{x_i}(B_k)$, very ampleness gives $a_i\in H^0(M,B)$ with $j^1_{x_i}(a_i)=u_i^{-1}\xi_i$. Hence
\[
 s=\sum_i u_i a_i\quad\Longrightarrow\quad j^1_{x_i}(s)=\xi_i
 \quad(1\le i\le m).
\]

Choose $d$ so that $\cI_W\otimes B_d$ is globally generated \cite[Chapter~II, Theorem~5.17]{Hart}. Take $k\ge d+2qJ-1$.
Let $x_1,\ldots,x_l$ represent $l\le J$ disjoint orbits in $W$. By Lemma~\ref{freedivisor} these contain $ql$ distinct points. Prescribe jets $q\xi_i$ at $x_i$ and zero jets elsewhere on these orbits. For either of the two characters use the projector
\[
 P_\chi s=\frac1q\sum_{h\in H}\chi(h)^{-1}\rho(h)s ,
\]
where $\rho$ is the representation on sections induced by the linearization. Reindexing gives $\rho(g)P_\chi s=\chi(g)P_\chi s$. At $x_i$ only the identity term has a possibly nonzero jet, so $j^1_{x_i}(P_\chi s)=\xi_i$.
After identifying fibers along each orbit the image of evaluation is therefore
\[
 \bigoplus_{i=1}^l\langle(1)_{h\in H},(\chi_1(h))_{h\in H}\rangle
 \simeq\C^{2l}.
\]
Here $\chi_1$ is faithful, inversion of $h$ merely reorders each list, and the ideal summand vanishes on $W$.

For $m\le qJ$ distinct points outside $W$ choose
\[
 u\in H^0(M,\cI_W\otimes B_d)\setminus\bigcup_{i=1}^m\ker\ev_{x_i}.
\]
Each kernel is proper, so such $u$ exists. The preceding interpolation in degree $k-d$ gives a surjection
\[
 uH^0(M,B_{k-d})\longrightarrow\bigoplus_{i=1}^m J^1_{x_i}(B_k).
\]
In particular evaluation on any $l\le J$ disjoint orbits outside $W$ has rank equal to the size of their union.

The system gives all first jets at every point, and $J\ge2$ gives separation on distinct orbits in $W$. The ideal summand separates points off $W$ from one another and from $W$. On one orbit in $W$ choose $s_i\in H_i(k)$, $i=0,1$, nonzero at $x$. The ratios
\[
 \left\{\frac{s_1}{s_0}(R_hx):h\in H\right\}
 =\left\{\chi_1(h)\frac{s_1}{s_0}(x):h\in H\right\}
\]
have cardinality $q$. This proves the embedding assertion by \cite[Tag 0E8S]{Stacks}. The complete system has rank $q>2$ on a free orbit in $W$, so $V_c(k)$ is proper.
\end{proof}

For a value strictly above the minimum in \eqref{range} put
\begin{equation}\label{choose}
 c=qn-2r-t,\qquad 1\le c<(q-2)r,\qquad z=\dc Z=qn-c=t+2r.
\end{equation}
In particular $q\ge3$. Fix $J\ge\max\{2,N\}$ and take $k$ as in Lemma~\ref{interp}.

\begin{proof}[Proof of Theorem~\ref{subgroups}]
For $t=q(n-r)$ the complete system interpolates $q$ points for $k\ge q-1$. Lemma~\ref{orbit} gives the required equality. Suppose $t>q(n-r)$ and take $M=P$, $V=V_c(k)$ as in \eqref{system} and \eqref{choose}.

By Lemma~\ref{interp} the evaluation rank is two on $Z$. For $x\notin Z$ and $K=\operatorname{Stab}_H(x)$,
\[
 a(x)=[H:K],\qquad x\in P^K\simeq X^{K\backslash H}.
\]
The union of the fixed loci with $[H:K]=a$ has dimension at most $an$. Thus for general $s\in V^r$, \eqref{rankupper} gives
\[
 \dc T\le\max\{z-2r,\max_{1\le a\le q}a(n-r)\}=t .
\]

Write $B_k=B^{\otimes k}$. On $Z$ the ideal summand in \eqref{system} vanishes. After identifying the fibers along each orbit and reindexing by inversion if needed, we have
\[
 (s_\nu(R_hx))_{h\in H}
   =s_{\nu,0}(x)(1)_{h\in H}+s_{\nu,1}(x)(\chi_1(h))_{h\in H}.
\]
Here $s_{\nu,i}\in H^0(Z,B_k|_Z)$ are the restrictions of the two character components. Since $\chi_1$ is nontrivial, the two vectors are independent. Hence
\[
 T\cap Z=\bigcap_{\nu=1}^r\{x\in Z:s_{\nu,0}(x)=s_{\nu,1}(x)=0\}.
\]
The bundle $B_k|_Z$ is very ample and $z\ge2r$. For every tuple the projective dimension theorem \cite[Chapter~I, Theorem~7.2]{Hart} yields
\[
 \dc T\ge\dc(T\cap Z)\ge z-2r=t .
\]
This proves equality for general tuples. We choose the common target at the end of the proof of Theorem~\ref{overlap}.
\end{proof}

\begin{example}\label{table}
Let $q=3$, $X=E\times\PP^1$, $r=2$, and let $f:X\to E$ be the first projection. Fix $a\in E\setminus\{0\}$. In $P=X^3$ set
\[
 \Delta=\{(x,x,x):x\in X\},\qquad
 Z=\bigcup_{i\in\Z/3\Z}\{x:f(x_i)-f(x_{i+1})=a\}.
\]
Then $\dc P=6$, $\dc\Delta=2$, $\dc Z=5$ and $\Delta\cap Z=\varnothing$.
For $k$ large let $V_{\rm all}=H^0(P,B^{\otimes k})$. By Lemma~\ref{interp} the two evaluation ranks are
\[
 (a_{V_{\rm all}}(x),a_{V_1(k)}(x))=
 \begin{cases}
 (1,1),&x\in\Delta,\\
 (3,2),&x\in Z,\\
 (3,3),&x\notin Z\cup\Delta .
 \end{cases}
\]
For the complete system, Proposition~\ref{abelian} gives
\[
 \dc T_{\rm all}=\max\{2-2,5-6,6-6\}=0 .
\]
For $V_1(k)$ the rank on $Z$ drops from three to two, so
\[
 \dc T_{V_1(k)}=\max\{2-2,5-4,6-6\}=1 .
\]
By Lemma~\ref{orbit} the respective mean dimensions for general equations are $0$ and $2/3$, with the same polarization.
\end{example}

\begin{proof}[Proof of Theorem~\ref{overlap}]
For $t=q(n-r)$, Proposition~\ref{expected} applies to the complete system once $k\ge qN-1$. Suppose $t>q(n-r)$. Use $V=V_c(k)$ on $M=P^S$ with $c$ as in \eqref{choose}. For $y\in B_0$, write $T_y$ for the allowed last columns. On $W=Z\times B_0$, Lemma~\ref{interp} gives joint rank $2N$ on $N$ disjoint orbits. Applying Lemma~\ref{uniform} with $(d,a)=(z,2)$ gives
\[
 \sup_{y\in B_0}\dc(T_y\cap Z)\le z-2r=t .
\]
Off $W$ fix the stabilizer $K$ of $(x,y)$ and put $a=[H:K]$. Then $x\in P^K$ and $\dc P^K=an$. Each of $N$ disjoint orbits has $a$ points, so their joint rank is $Na$. By Lemma~\ref{uniform},
\[
 \sup_{y\in B_0}\dc\{x\in T_y\setminus Z:\operatorname{Stab}_H(x,y)=K\}
 \le an-ar\le t .
\]
Intersecting the open sets for the finitely many $K$ and applying Lemma~\ref{sweep}, we get $\md(Y(L),\G)\le2t/q$.

Choose a component $Z_0\subset Z$ with $\dc Z_0=z$. On $Z_0^S$ the orbit equations reduce to the $2r$ character equations in the proof of Theorem~\ref{subgroups}. Pull them back by the closed embedding
\[
 Z_0\longrightarrow Z_0^S,\qquad x\longmapsto(x)_{s\in S}.
\]
Their common zero set has dimension at least $z-2r=t$ by the projective dimension theorem. Fix a common zero $x_*$. For a finite $F\subset\La$, set $x_g=x_*$ on $\La\setminus F$ and let the other columns vary in $Z_0^F$. Only tests with centers in
\[
 \{g\in\La:gS\cap F\ne\varnothing\}=FS^{-1}
\]
can change. The constant configuration is a solution. Each center imposes at most $2r$ equations near this solution. The height theorem gives
\[
 \dc P_{F\times H}\ge z|F|-2r|FS^{-1}|,
\]
since every such block extends by $x_*$. Along a right F\o lner sequence $|FS^{-1}|/|F|\to1$. By Theorem~\ref{blockformula},
\[
 \frac q2\md(Y(L),\G)=\lim_F\frac{\dc P_{F\times H}}{|F|}
 \ge z-2r=t .
\]

Suppose $|S|\ge2$. We prove that for general equations there is no infinite $U\subset P$ with $U^\La\subset Y(L)$. Choose $s_1\in S\setminus\{e\}$ and put
\[
 l=qn+1,\qquad J\ge\max\{N,l^2\}.
\]
Take $x_1,\ldots,x_l$ in distinct $H$-orbits. For $1\le i,j\le l$ define $p_{ij}\in P^S$ by
\[
 p_{ij}(s)=
 \begin{cases}
 x_i,&s=e,\\
 x_j,&s=s_1,\\
 x_1,&s\in S\setminus\{e,s_1\}.
 \end{cases}
\]
If $hp_{ij}=p_{i'j'}$, comparison at $e,s_1$ gives $i=i'$ and $j=j'$. Thus the $l^2$ orbits are disjoint. For $t>q(n-r)$ restrict the lists to $Z^l$ or $(P\setminus Z)^l$. The $p_{ij}$ then all lie in $W$ or all lie outside $W$. In both cases Lemma~\ref{interp} gives
\[
 \rk\big(\ev_{\bigcup_{i,j}Hp_{ij}}|_V\big)\ge l^2 .
\]
For the complete system take $k\ge ql^2-1$. Interpolation at $ql^2$ points gives the same inequality without partitioning the lists. The incidence space of lists and tuples vanishing on these orbits has dimension at most
\[
 l\dim P+r(\dim V-l^2)=r\dim V-l(rl-qn)<r\dim V.
\]
Its projection misses a nonempty open subset of $V^r$. An infinite $U$ contains $l$ points in distinct orbits, since $H$ is finite. For $t>q(n-r)$ take the list in whichever of $U\cap Z$ and $U\setminus Z$ is infinite. Then $U^\La\subset Y(L)$ would make every $p_{ij}$ admissible, a contradiction.

It remains to choose a common target in both theorems. Put $m=\dc M$. For a proper prescribed locus $W$, take $0\ne f\in H^0(M,\cI_W\otimes B^{\otimes d})$ with $d$ fixed and large. Multiplication by $f$ gives
\[
 \dim V_c(k)\ge h^0(M,B^{\otimes(k-d)})\longrightarrow\infty .
\]
The complete system also has dimension at least $2m+2$ for large $k$. The upper bounds and the exclusion of $U^\La$ hold on nonempty open sets of tuples and depend only on their span. The lower bounds hold for every tuple. By Lemma~\ref{flags} we can choose subsystems $V_t$ preserving these conclusions with
\[
 \dim V_t=2m+2,\qquad \PP(V_t^*)\simeq\PP^{2m+1}.
\]
The maximum of the finitely many thresholds for $k$ works for all $t$ in \eqref{range}.
\end{proof}
\begin{proof}[Proof of Theorem~\ref{universal}]
Fix the elliptic curve $E$ and a very ample line bundle on it. We distinguish three cases according to the orders of elements of $\G$.

(1) Suppose $\operatorname{ord}(a)=\infty$. For $n=1$ the integer $s$ in \eqref{allocation} satisfies $s/q\to1/3$. Choose $q$ large enough that $2s/q\ge1/2$ and set
\[
 D=\{e,a,\ldots,a^{q-1}\}.
\]
The windows on different left cosets of $\langle a\rangle$ are disjoint. With a transversal $R$ and the $s$ free classes $S\subset\res$ from Theorem~\ref{integers}\,\textup{(2)}, put
\[
 U=\{ga^j:g\in R,\ j\bmod q\in S\}.
\]
For every $h\in\G$, $\sum_{j=0}^{q-1}\mathbf1_U(ha^j)=s$. Thus, along any right F\o lner sequence,
\[
 \left|\frac{|F_i\cap U|}{|F_i|}-\frac sq\right|
 \le\frac1q\sum_{j=0}^{q-1}\frac{|F_i a^j\mathbin{\triangle} F_i|}{|F_i|}
 \longrightarrow0.
\]
For each hyperplane we choose the periodic letters on each coset as in Section~\ref{multi}. Since the letters on $U$ are independent, Theorem~\ref{blockformula} gives
\[
 \md(Y(L),\G)=2\lim_i\frac{\dc P_{F_i}}{|F_i|}
 \ge 2\lim_i\frac{|F_i\cap U|}{|F_i|}=\frac{2s}q\ge\frac12 .
\]
Corollary~\ref{plus} gives zero for the comparison embedding.

(2) Suppose $4\le\operatorname{ord}(a)=q<\infty$. Take $D=\langle a\rangle$. For $n=r=1$ the endpoints of \eqref{range} are $0$ and $q-3$. The construction in Theorem~\ref{subgroups} gives, for every hyperplane of the latter system,
\[
 \md(Y(L),\G)\ge\frac{2(q-3)}q=2-\frac6q\ge\frac12 .
\]
At the lower endpoint the mean dimension is zero on a nonempty open set.

(3) Otherwise every $g\in\G$ satisfies $g^6=e$. By Hall's theorem \cite[Theorem~3.1]{Hall}, every finitely generated subgroup is finite. As $\G$ is infinite, adjoining arbitrarily many distinct elements gives finite subgroups $H$ of unbounded order $q$. The upper endpoint $t_H$ in \eqref{largerange} satisfies
\[
 2\ge\frac{2t_H}{q}\ge2-\frac{2\Delta(H)+4}{q}
 \ge 2-\frac{8}{\sqrt{3q}}-\frac4q\longrightarrow2 .
\]
Choose $H$ with $2t_H/q\ge1/2$ and take $D=H$. Apply Theorem~\ref{arbitraryH} at $t_H$ and $0$. The first bound holds for every hyperplane and the second is attained on a nonempty open set. In all three cases the two embeddings have the same polarization and target $\PP^{2|D|+1}$.
\end{proof}

\section{Three sites and exceptional fibers}\label{sec:reduction}
In Section~\ref{sec:charge} we order the coordinates and estimate the dimension added at each step. In Section~\ref{sec:three} we apply this estimate to three sites and reduce Theorem~\ref{three} to the projective line. Section~\ref{sec:sparse} treats the case in which two successive sites are one step apart.

\subsection{Dimension estimates for ordered windows}\label{sec:charge}

We bound the dimension of the set of fibers on which the equations impose fewer than $r$ conditions.

Let $D\subset\Z^d$ have $m$ elements. We call $D$ an arithmetic progression if $D=\{a+iv:0\le i<m\}$ for some $v\ne0$. The step need not be primitive.

\begin{theorem}\label{short}
For every embedding system on $X^D$, a general codimension-$r$ section satisfies
\begin{equation}\label{positive}
 \md(Y(L),\Z^d)=2(n-r)
\end{equation}
under either of the following conditions.
\begin{enumerate}
\item $n+3\ge (r+1)m$.
\item $D$ is an arithmetic progression and $n+1\ge rm$.
\end{enumerate}
The first condition works on any countably infinite left-orderable amenable group.
\end{theorem}

Some fibers may be larger than expected. We bound the dimension lost in the preceding coordinates whenever such a fiber occurs. In an arithmetic progression, one can group successive increments into disjoint intervals.

For a window of size $m$ put $p=n-r$ and order the group by a left-invariant total order. Translating the window on the left, we may write $D=D_-\cup\{e\}$ with every element of $D_-$ smaller than $e$. Put $B_0=X^{D_-}$ and $b=n(m-1)$. For $s=(s_1,\ldots,s_r)\in V^r$ set
\[
 L_s(y)=\{x\in X:s_i(y,x)=0\ (1\le i\le r)\},\qquad
 B_j(s)=\{y\in B_0:\dc L_s(y)\ge p+j\}.
\]
The sets $B_j(s)$ are closed by properness and upper semicontinuity of fiber dimension \cite[Tag 0D4I]{Stacks}. We use the same fact for the universal sets of pairs $(s,y)$.

\begin{lemma}\label{jump}
For a general tuple $s$ and all $1\le j\le r$,
\begin{equation}\label{jumpcod}
 \dc B_j(s)\le b-j(p+j+1).
\end{equation}
If $V$ interpolates $k$ points, the factor $p+j+1$ can be replaced by $\max\{k,p+j+1\}$.
\end{lemma}
\begin{proof}
Fix $j\in\{1,\ldots,r\}$ and put $u=p+j$, $l=u+1$. For $\mathbf x=(x_1,\ldots,x_l)\in X^l$, let $E_{y,\mathbf x}$ be evaluation at $(y,x_1),\ldots,(y,x_l)$. Consider the open set
\[
 D_l=\{(y,\mathbf x)\in B_0\times X^l:\rk E_{y,\mathbf x}=l\}.
\]
Over $D_l$ the incidence space
\[
 \mathcal I_l=\{(y,\mathbf x,s):(y,\mathbf x)\in D_l,\ s\in(\ker E_{y,\mathbf x})^r\}
\]
is a vector bundle of rank $r(\dim V-l)$. By the fiber dimension theorem, for general $s\in V^r$,
\[
 \dc(\mathcal I_l)_s\le b+ln+r(\dim V-l)-r\dim V=b+lp .
\]
This includes the case of an empty general fiber.

Fix such an $s$. For $y\in B_j(s)$ choose an irreducible component $C_y\subset L_s(y)$ of dimension at least $u$. Since
$\dim\langle\iota(\{y\}\times C_y)\rangle\ge u=l-1$,
we can choose $l$ independent points on this image. The fiber over $y$ contains the nonempty open subset $(\{y\}\times C_y^l)\cap D_l$ of $\{y\}\times C_y^l$. Consequently
\[
 \dc B_j(s)+lu\le\dc(\mathcal I_l)_s\le b+lp .
\]
Rearranging gives
\[
 \dc B_j(s)\le b-l(u-p)=b-j(p+j+1).
\]
If $V$ interpolates $k>u+1$ points, take $l=k$. Since $u\ge1$, the distinct lists in $C_y^k$ form a nonempty open set and lie in $D_k$. The same estimate gives $\dc B_j(s)\le b-jk$. Intersect the finitely many open sets for $1\le j\le r$.
\end{proof}

Fix $s$ in the open set of Lemma~\ref{jump} and an irreducible component $C$ of $Q_F$. For $h\in F$ write $F_{\le h}=\{v\in F:v\le h\}$, and define $F_{<h}$ similarly. Put
\[
 b_h=\dc(C|_{F_{\le h}})-\dc(C|_{F_{<h}}),\qquad e_h=b_h-p,
\]
taking the empty projection to have dimension zero. The increments satisfy
\begin{equation}\label{ordered}
 0\le b_h\le n,\qquad \sum_{h\in F} b_h=\dc C,\qquad
 \sum_{h\in J} b_h\le\dc(C|_J)\quad(J\subset F).
\end{equation}
Indeed, at the generic point of $C$, $b_h$ is the transcendence degree contributed by coordinate $h$ over all preceding coordinates. Conditioning only on the preceding coordinates of $J$ can only increase it. Summation gives the last inequality.

If $hD\subset F$ and $e_h=j>0$, the general fiber of the corresponding prefix projection has dimension $p+j$. It is contained in $L_s(y)$, with $y$ given by the preceding coordinates in $hD_-$. By closedness the entire projection $C|_{hD_-}$ lies in $B_j(s)$ after relabelling. Therefore
\begin{equation}\label{cost}
 \sum_{v\in hD_-}e_v\le r(m-1)-j(p+j+1).
\end{equation}
This estimate applies to each component separately and does not assume that its image dominates the context space.

\begin{proof}[Proof of Theorem~\ref{short}]
For $m=1$ the conclusion follows from the product formula for the independent coordinates. Suppose $m\ge2$. Let $I=\{h\in F:hD\subset F\}$, $A_+=\{h\in I:e_h>0\}$ and $e_v^-=\max\{-e_v,0\}$. Summing \eqref{cost} over $A_+$ gives
\[
 (p+2)\sum_{h\in A_+}e_h
 \le r(m-1)|A_+|+(m-1)\sum_{v\in F} e_v^- .
\]
Here a given $v$ belongs to at most $m-1$ preceding windows, and we dropped their positive contributions. Since the increments are integers, $|A_+|\le\sum_{h\in A_+}e_h$. Under the first condition $p+2\ge(r+1)(m-1)$, so $\sum_{h\in A_+}e_h\le\sum_v e_v^-$. Thus
\[
 \dc C\le p|F|+r|F\setminus I|.
\]
The boundary term is negligible along right F\o lner sets. Theorem~\ref{blockformula} gives equality in \eqref{positive}.

For the second assertion choose an order with $v>0$ and take the translated progression $\{-(m-1)v,\ldots,-v,0\}$ in additive notation. When $h\in A_+$, \eqref{cost} implies
\[
 \sum_{i=0}^{m-1}e_{h-iv}\le r(m-1)-j(p+j)\le r(m-1)-(p+1)\le0.
\]
On each coset of $\Z v$, split $F$ into maximal runs of consecutive sites in step $v$. Read a run from its right endpoint. If the last remaining increment is nonpositive, remove it alone. If it is positive and at least $m$ sites remain, remove the last $m$ sites. The displayed inequality shows that their total is nonpositive. In each run fewer than $m$ sites may remain untreated. The number of runs is $|F\setminus(F+v)|$. Hence
\[
 \dc C\le p|F|+r(m-1)|F\setminus(F+v)|.
\]
Apply Theorem~\ref{blockformula} once more.
\end{proof}

\begin{remark}
For a window in $\Z^d$ and the additive notation used above, $hD$ means $h+D$. Neither estimate requires a choice of a primitive step. For a progression the proof works on any union of finite runs, including the intersection of a box with an oblique lattice line.
\end{remark}

\subsection{Reduction to the projective line}\label{sec:three}
For a collinear triple on $\PP^1$, write $(1,k,1)$ when the degrees on the three coordinate lines, in order, are $1,k,1$. When $k=1$ we show below that the system is complete, so Lemma~\ref{product} applies. Section~\ref{sec:sparse} deals with a gap equal to one after division by the greatest common divisor of the gaps. It also gives the rationality assertion. For the remaining spacings we treat $k=2$, $k\ge4$ and $k=3$ in Sections~\ref{sec:quadratic}, \ref{sec:degrees} and~\ref{sec:cubic}, respectively.

We start with three sites in a left-ordered group and a hyperplane rule. Suppose $n\ge2$ and order the three coordinates chronologically, writing $(y,z,x)$ for them. A forward exceptional pair $(y,z)$ is one for which the entire fiber $\{(y,z)\}\times X$ lies in the hyperplane. These pairs form $B_1(s)$.

\begin{lemma}\label{twofib}
For a general hyperplane and every $y$, the set of $z$ with $(y,z)\in B_1(s)$ has dimension at most $\max\{0,\lfloor(n-2)/2\rfloor\}$.
\end{lemma}
\begin{proof}
Write $m=\dim V$ and $X_{y,z}=\iota(\{(y,z)\}\times X)$. If $z_1\ne z_2$, then $X_{y,z_1}\cap X_{y,z_2}=\varnothing$. Hence
\[
 d=\dim\langle X_{y,z_1},X_{y,z_2}\rangle\ge2n+1,
\]
since $d\le2n$ would force an intersection by \cite[Chapter~I, Theorem~7.2]{Hart}. The sections containing this span form a linear subspace of $V$ of codimension $d+1$. For
\[
 \mathcal I=\{(s,y,z_1,z_2):z_1\ne z_2,\ (y,z_i)\in B_1(s),\ i=1,2\}
\]
the fiber dimension theorem gives, for general $s$,
\[
 \dc\mathcal I\le 3n+m-(2n+2)=m+n-2,\qquad
 \dc\mathcal I_s\le n-2 .
\]
Fix such an $s$. If $C$ is a component of $\{z:(y,z)\in B_1(s)\}$ of dimension $u>0$, then
\[
 \{y\}\times(C^2\setminus\Delta_C)\subset\mathcal I_s,\qquad
 2u=\dc(C^2\setminus\Delta_C)\le n-2 .
\]
Taking the integer part and allowing $u=0$ proves the assertion for every $y$.
\end{proof}

\begin{proof}[Proof of Theorem~\ref{three} for $n\ge2$]
Translate the ordered window to $\{a,c,e\}$ with $a<c<e$. Put $I=\{h\in F:hD\subset F\}$ and take $p=n-1$ in \eqref{ordered}. If $h\in I$ and $e_h>0$, then $b_h=n$ and $e_h=1$. The whole last fiber satisfies the equation, so $(x_{ha},x_{hc})\in B_1(s)$ at the generic point of the component. Lemma~\ref{twofib} gives
\[
 b_{hc}\le \operatorname{trdeg}_{\C(x_{ha})}\C(x_{ha},x_{hc})
 \le\max\{0,\lfloor(n-2)/2\rfloor\}\le n-2 .
\]
Here $\C(x_v)$ is generated by the affine coordinates of the letter at $v$. The first inequality uses $ha<hc$. Write $A_+=\{h\in I:e_h>0\}$. Since $e_{hc}\le-1$, the sets $A_+$ and $A_+c$ are disjoint and
\[
 \sum_{h\in A_+}(e_h+e_{hc})\le0 .
\]
The other interior increments are nonpositive and each boundary increment is at most one. Hence
\[
 \dc C=(n-1)|F|+\sum_{h\in F}e_h\le(n-1)|F|+|F\setminus I| .
\]
Apply Theorem~\ref{blockformula} along a right F\o lner sequence.
\end{proof}

Suppose now that $\dim X=1$ and the last coordinate in a translation-invariant order has degree $d\ge2$. For $y\in X^2$ put $C_y=\iota(\{y\}\times X)$. The degree is constant in this connected family. Since $C_y$ is not a line, $\dim\langle C_y\rangle\ge2$. Thus
\[
 \dc\{(y,[s])\in X^2\times\PP(V):s|_{C_y}=0\}
 \le 2+\dim\PP(V)-3<\dim\PP(V).
\]
For general $[s]$ each last coordinate has finitely many choices. By \eqref{ordered},
\[
 b_h=0\quad(h\in I),\qquad \dc Q_F\le |F\setminus I| .
\]
This proves \eqref{positive} for $X\not\simeq\PP^1$ and for $X=\PP^1$ if an end degree is at least two.

For a noncollinear triple in $\Z^d$, a separating linear functional followed by lexicographic tie breaking makes any chosen site last. It remains to treat $(\PP^1)^3$ with multidegree $(1,1,1)$. Let $\widehat\Sigma$ be the Segre cone and put $p_i=e_i^{\otimes3}$ for a basis $e_0,e_1$ of $\C^2$. The tangent spaces at $p_0,p_1$ contain the basis tensors of weights $0,1$ and $2,3$, respectively. Hence
\[
 T_{p_0}\widehat\Sigma+T_{p_1}\widehat\Sigma=(\C^2)^{\otimes3}.
\]
The differential of addition is onto, so the secant variety is $\PP^7$. Every limiting secant is a secant or a tangent line. An embedding projection must therefore have empty center. For the complete system, Lemma~\ref{product} with three distinct linear forms gives \eqref{positive} for very general hyperplanes.

The smallest two-site case missed by Theorem~\ref{short} admits a different reduction.
\begin{proposition}\label{surf}
Let $D$ consist of two distinct sites of $\Z^d$, and let $X$ be a smooth irreducible projective surface. For any embedding and $r=2$ a very general section has mean dimension zero. A single nonempty Zariski open set suffices unless $X=\PP^2$ up to isomorphism and the polarization is $\cO(1,1)$.
\end{proposition}
\begin{proof}
Write $m=\dim V$, $X_y=\iota(\{y\}\times X)$ and
\[
 C_y(s)=X_y\cap\{s_1=s_2=0\},\qquad s=(s_1,s_2)\in V^2.
\]
If $\dc C_y(s)\le0$ for all $y$ on a nonempty open set of pairs, ordering the two sites as $a<e$ gives
\[
 \dc Q_F\le2|\{g\in F:ga\notin F\}|=o(|F|).
\]
Theorem~\ref{blockformula} gives the conclusion. Otherwise the incidence $\{(s,y):\dc C_y(s)\ge1\}$ dominates $V^2$, by upper semicontinuity and properness.

For $j=2,3$ consider lists $(y,x_1,\ldots,x_j)$ whose images $p_i=\iota(y,x_i)$ span a $(j-1)$-plane. At a fixed list, the conditions
\[
 s_\nu(p_i)=0,\quad 1\le i\le j,\quad \nu=1,2
\]
have rank $2j$. Hence a family of lists of dimension $d$ contributes at most $d-2j$ dimensions for general $s$.

For $j=3$ this bound is $2+3\cdot2-6=2$. If a positive-dimensional integral component $C\subset C_y(s)$ were not a line, then
\[
 \{(p_1,p_2,p_3)\in C^3:\dim\langle p_1,p_2,p_3\rangle=2\}
\]
would be nonempty and open in $C^3$, of dimension $3\dc C\ge3$. Thus a line occurs for general $s$.

For $j=2$ use only the lists in
\[
 A=\{(y,x_1,x_2):x_1\ne x_2,\ \langle p_1,p_2\rangle\subset X_y\}.
\]
This condition is closed on the distinct-pair locus. Indeed the universal line there is a projective line bundle. The locus on the line outside $X_y$ is open and has open image under the bundle projection. For a line $L\subset C_y(s)$, the ordered pairs in $L^2\setminus\Delta_L$ have dimension two. Consequently
\[
 2\le\dc A-4,\qquad \dc A\le\dc X^3=6.
\]
Equality gives density, hence every line joining two points of a general $X_y$ lies in $X_y$. Its affine cone is closed under addition and scalar multiplication. Thus $X_y$ is a linear plane. Reversing the order proves the open-set assertion unless $X\simeq\PP^2$ and both degrees are one.

In the remaining case the complete embedding is
$\PP^2\times\PP^2\hookrightarrow\PP(\operatorname{Mat}_3)=\PP^8$.
The secant variety is $\{\det T=0\}$ since a matrix of rank at most two is a sum of two rank-one matrices (allowing a zero summand). The center of an embedding projection avoids it. As every projective line meets this hypersurface, the center is empty or a point $[T]$ with $\det T\ne0$.
In the latter case
\[
 a\otimes b\in V\quad\Longleftrightarrow\quad a^{\mathsf T}Tb=0.
\]
The incidence $A_T=\{([a],[b]):a^{\mathsf T}Tb=0\}$ is a $\PP^1$-bundle over either dual plane. For general $(a_i,b_i)\in A_T$ we have $[a_i]\ne[b_i]$. Once one pair is fixed, each entry of the other pair avoids the line through the fixed pair on a dense open set. Intersect these four open sets in $A_T^2$. Then for any three distinct entries $c_1,c_2,c_3$ of $(a_1,b_1,a_2,b_2)$,
\[
 \det(c_1,c_2,c_3)\ne0 .
\]
The same choice is possible for the complete system. Apply Lemma~\ref{product} to $a_1\otimes b_1,a_2\otimes b_2$ with $n=r=2$.
\end{proof}

\subsection{Three sites with a unit gap}\label{sec:sparse}
We treat the unit-gap assertion of Theorem~\ref{three}. Translate the window and work along a line in step $v$, so the offsets are $0,1,b$ with $b\ge2$. By Section~\ref{sec:three} we need only consider an embedding system $V$ on $(\PP^1)^3$ of multidegree $(1,k,1)$. Write
\[
 s(x,y,z)=x^{\mathsf T}M_s(y)z.
\]
Let $F_s(y,z)$ be the unique solution $x$ when $M_s(y)z\ne0$. It is regular on this domain, jointly in all arguments including $[s]$. Reading an interval in reverse order gives $s(u_j,u_{j-1},u_{j-b})=0$. Whenever $M_s(u_{j-1})u_{j-b}\ne0$, this is equivalent to
\begin{equation}\label{backward}
 u_j=F_s(u_{j-1},u_{j-b}).
\end{equation}

\begin{lemma}\label{critical}
On a nonempty Zariski open set of parameters, $\det M_s$ has $2k$ simple roots $\beta_i$. At each root there are unique $\alpha_i,\gamma_i\in\PP^1$ such that for all $x,z\in\PP^1$,
\[
 s(\alpha_i,\beta_i,z)=s(x,\beta_i,\gamma_i)=0 .
\]
The $\gamma_i$ are pairwise distinct, and so are the $\alpha_i$. The pairs $(\beta_i,\gamma_i)$ are precisely the indeterminacies of the formula for $F_s$. For $z\ne\gamma_i$,
\begin{equation}\label{constantvalue}
 F_s(\beta_i,z)=\alpha_i .
\end{equation}
The two coefficients of $x$ in $s$ cut out a reduced set of $2k$ points on $\PP^1_y\times\PP^1_z$.
\end{lemma}
\begin{proof}
For each $y$ the map $s\mapsto M_s(y)$ has rank four. Otherwise the embedded surface $\PP^1\times\PP^1$ of degree two would lie in a plane and would equal that plane. Thus for fixed $y_0$ the condition $\det M_s(y_0)\ne0$ is nonempty and open. Moreover,
\[
 \dc\{(s,y):M_s(y)=0\}= \dim V-4+1<\dim V .
\]
Choose $s$ avoiding zero matrices, with $\det M_s\not\equiv0$ and smooth divisor by Bertini \cite[Tag 0FD6]{Stacks}.

At a root $\beta$ use a local parameter $t$ and constant changes of basis to write
\[
 M_s(t)=\begin{pmatrix}a(t)&b(t)\\c(t)&d(t)\end{pmatrix},
 \qquad M_s(0)=\begin{pmatrix}1&0\\0&0\end{pmatrix}.
\]
In the charts $x=(u,1)^{\mathsf T}$ and $z=(v,1)^{\mathsf T}$,
\[
 s=auv+bu+cv+d,\qquad
 (s_u,s_v,s_t)(0,0,0)=(0,0,d'(0)).
\]
Smoothness gives $(\det M_s)'(0)=d'(0)\ne0$. Thus $\det M_s$, a section of $\cO(2k)$, has $2k$ distinct roots. At each root the equations for $M_s(t)z=0$ have Jacobian
\[
 \left.\frac{\partial(av+b,cv+d)}{\partial(v,t)}\right|_{(0,0)}
 =\begin{pmatrix}1&b'(0)\\0&d'(0)\end{pmatrix}.
\]
The base ideal is therefore the maximal ideal at each of the $2k$ pairs.

For $y\ne y'$ and fixed $z$, the two lines with varying $x$ are disjoint. Their span is a $\PP^3$, so
\[
 \dc\{(s,y,y',z):y\ne y',\ M_s(y)z=M_s(y')z=0\}
 \le\dim V+3-4<\dim V.
\]
Thus the right kernels are pairwise distinct. Transposition gives the same for the left kernels. Finally $M_s(\beta_i)=v_iw_i^{\mathsf T}$ gives
\[
 s(x,\beta_i,z)=(x^{\mathsf T}v_i)(w_i^{\mathsf T}z),\quad
 \alpha_i=\PP(\ker v_i^{\mathsf T}),\qquad
 \gamma_i=\PP(\ker w_i^{\mathsf T}),
\]
which proves \eqref{constantvalue}.
\end{proof}

We first construct a section that need not be smooth. The important point is that its one-variable maps have a common fixed point, even after cancelling a common factor in one of them.

\begin{lemma}\label{special}
Let $k\ge2$. There exist $0\ne s_*\in V$ and distinct $p,c\in\PP^1$ such that $F_{s_*}(p,z)=p$ for $z\ne c$. For \emph{every} $z$, the rational map $y\mapsto F_{s_*}(y,z)$ is defined generically, is nonconstant and extends to a morphism fixing $p$.
\end{lemma}
\begin{proof}
Use local affine coordinates centered at $p$ in the first two factors and local polynomial representatives. We impose
\begin{equation}\label{tangentconditions}
 s(p,p,\cdot)=0,\qquad s_x(p,p,c)=s_y(p,p,c)=0.
\end{equation}
We seek, simultaneously,
\begin{equation}\label{nonvanishing}
 s_x(p,p,\cdot)\ne0,\quad s_y(p,p,\cdot)\ne0,\quad
 s_{xy}(p,p,c)\ne0,\quad s(p,\cdot,c)\not\equiv0.
\end{equation}
First assume these conditions. If $z\ne c$, both derivatives in $x,y$ are nonzero at $(p,p,z)$. Hence
\[
 F_s(p,z)=p,\qquad \partial_y F_s(p,z)=-s_y(p,p,z)/s_x(p,p,z)\ne0.
\]
At $z=c$ take $p=0$ in local coordinates. Since $s$ is linear in $x$, \eqref{tangentconditions} gives
\[
 s(x,y,c)=y\{xA(y)+B(y)\},\quad A(0)=s_{xy}(p,p,c)\ne0,\quad B(0)=0 .
\]
The last condition in \eqref{nonvanishing} gives $B\not\equiv0$. After cancellation $-B/A$ is nonconstant and fixes $0$. Each rational map extends to $\PP^1$ by cancelling common factors.

We now construct $s$. For general $(p,c)$ it suffices to prove each inequality separately on the linear space defined by \eqref{tangentconditions}, since a finite union of proper subspaces cannot cover it.

(1) Put $U=V^*$ and write evaluation as $T(x,y)z$, with $T(x,y):\C^2\to U$. Evaluate $T_0=T(p,p),T_x,T_y,T_{xy}$ at $(p,p)$. In $U/\operatorname{im}T_0$ set $A=\overline{T_y}$, $B=\overline{T_x}$. Immersivity implies
\[
 \rk T_0=2,\qquad \rk[Az,Bz]=2\quad(0\ne z\in\C^2).
\]
Indeed, a relation would send a nonzero direction in $x,y$ into the tangent line of the third factor. Thus the space in \eqref{tangentconditions} is $W_c^\perp$, where
\[
 W_c=\operatorname{im}T_0+\langle T_yc,T_xc\rangle,\qquad \dim W_c=4.
\]
If $\operatorname{im}A=\operatorname{im}B$, an eigenvector of $A^{-1}B$ contradicts the rank condition. Hence for general $c$,
$Bc\notin\operatorname{im}A$ and $Ac\notin\operatorname{im}B$. Neither image lies in $\langle Ac,Bc\rangle$. Duality gives the first two inequalities.

(2) Suppose $T_{xy}c\in W_c$ for all $[c]$. Then
\[
 \overline{T_{xy}c}=\lambda(c)Ac+\mu(c)Bc.
\]
Solving with any nonzero two-row minor gives regular functions of degree zero in $c$. Uniqueness glues these functions on $\PP^1$, so $\lambda,\mu$ are constant. Consequently
\[
 T_{xy}=\lambda T_y+\mu T_x+T_0H,\qquad H\in\operatorname{End}(\C^2).
\]
At an eigenvector of $H$ the four columns $T_0c,T_xc,T_yc,T_{xy}c$ would be dependent. But the first two span the first-coordinate line, and at $[u:v]$ on this line the derivative in $y$ is represented by $uT_yc+vT_{xy}c$. Immersivity gives
\[
 uT_yc+vT_{xy}c\notin\langle T_0c,T_xc\rangle
 \qquad ((u,v)\ne(0,0)).
\]
This contradiction proves the third inequality for general $c$.

(3) To restrict to $z=c$, we first record two bounds. For embedding systems of the indicated multidegrees and $m\ge2$,
\[
 \dim V_{\cO(1,m)}\ge6,\qquad
 \dim V_{\cO(1,2,1)}\ge8.
\]
In the complete embedding of multidegree $\mathbf d$, the affine tangent spaces at opposite coordinate points have bases indexed by
\[
 \{0,e_1,\ldots,e_l\},\qquad
 \{\mathbf d,\mathbf d-e_1,\ldots,\mathbf d-e_l\},
\]
where $l$ is the number of factors. The two sets are disjoint for the indicated degrees. Addition on the cones has differential of rank $2(l+1)$, so the projective secant closure has dimension at least $2l+1$. The projection center must miss this closure, as in Section~\ref{sec:three}. The bounds follow from \cite[Chapter~I, Theorem~7.2]{Hart}.

For $k=2$, restriction $\rho_c$ to $z=c$ has rank six and
\[
 \ker\rho_c=\ell_c(z)K_c,\qquad \ell_c(c)=0,\qquad
 K_c\subset H^0(\cO(1,2)),\quad \dim K_c=\dim V-6\ge2 .
\]
Let $\Delta=\{x=y\}$. If $P(p,p)=0$ for all $P\in K_c$ and general $(p,c)$, then for general $c$
\[
 K_c\subset H^0(\cI_\Delta(1,2))\simeq H^0(\cO(0,1)).
\]
Both sides have dimension two, and $\dim V=8$. Two independent choices of $\ell_c$ give a four-dimensional subspace vanishing on $\Delta\times\PP^1$. The restriction of type $(3,1)$ would have rank at most four, contradicting the bound six. Thus for general $(p,c)$ take $P\in K_c$ with $P(p,p)\ne0$. Lift $L(x)\ell_p(y)^2$ with $L(p)\ne0$ to $s_0\in V$. Since $s_0(p,p,z)=\lambda\ell_c(z)$, put
\[
 s=s_0-\frac{\lambda}{P(p,p)}\ell_c(z)P(x,y).
\]
This satisfies \eqref{tangentconditions} and $s(p,\cdot,c)\not\equiv0$.

Suppose now $k\ge3$ and fix $p$. If the last inequality were impossible for general $c$, then $T(p,y)c\in W_c$ for all $y,c$, by closedness. For fixed $y$, solve
\[
 \overline{T(p,y)c}=f(y,c)Ac+g(y,c)Bc
 \quad\text{in }U/\operatorname{im}T_0 .
\]
The two coefficients are unique. On each chart defined by a nonzero minor they are regular and homogeneous of degree zero in $c$. They agree on overlaps, hence are constant on $\PP^1_c$. Fixing one $c$ in the same equations shows that they are forms of degree $k$ in $y$. Consequently
\begin{equation}\label{scroll}
 T(p,y)=T_0 H(y)+T_y f(y)+T_x g(y),
\end{equation}
where the columns of $T_0,T_y,T_x$ span the restriction at $x=p$. There are six columns and the restriction has rank at least six by (3). They are independent. Evaluating and differentiating \eqref{scroll} at $p$ in a local frame gives
\[
 f(p)=g(p)=0,\qquad f'(p)=1,\qquad g'(p)=0 .
\]
Any other common zero $y$ would imply $\operatorname{im}T(p,y)=\operatorname{im}T_0$, contradicting disjointness of distinct third-coordinate lines. Thus after cancellation $h=[f:g]$ has degree $k-1\ge2$.

Normalize an irreducible curve in the closure of $\{(y,y'):y\ne y',\ h(y)=h(y')\}$ and denote it by $C$. Such a curve exists because a general fiber has $k-1$ distinct points. Both projections $\pi_i$ are nonconstant by finiteness of $h$. Put
\[
 Q=h\pi_1=h\pi_2,\qquad
 \cO_C(i,j)=\pi_1^*\cO(i)\otimes\pi_2^*\cO(j).
\]
At $Q=[r:t]$, the columns of $T(p,y)$ and $T(p,y')$ lie in the span of the columns of $T_0,rT_y+tT_x$. By independence the corresponding bundle is
\[
 E\simeq\cO_C^{\oplus2}\oplus(Q^*\cO(-1))^{\oplus2}.
\]
Let $\omega$ be the wedge of the four columns of $T(p,y),T(p,y')$. It is a section of $\det E\otimes\cO_C(2k,2k)$, nonzero off the diagonal. If $\delta$ is the diagonal equation, subtract the first two columns from the last two. In a common chart $\omega/\delta^2$ is the wedge of the columns of
\[
 T(p,y),\qquad \frac{T(p,y')-T(p,y)}{y'-y}.
\]
At coincidence the second matrix is $\partial_y T(p,y)$. Its columns are independent modulo $\operatorname{im}T(p,y)$ by immersivity at every point of that line. The divided difference is regular before pullback to $C$, so this also covers tangencies to the diagonal. Thus $\omega/\delta^2$ is nowhere zero. Its line bundle has degree
\[
 \begin{aligned}
 \deg\big(Q^*\cO(-2)\otimes\cO_C(2k-2,2k-2)\big)
 &=-2\deg Q+(2k-2)(\deg\pi_1+\deg\pi_2)\\
 &=2\deg Q>0 ,
 \end{aligned}
\]
since $(k-1)\deg\pi_i=\deg Q$. A nowhere vanishing section trivializes its line bundle. This contradiction proves the last inequality, and intersecting the four nonempty opens in $W_c^\perp$ gives $s_*$.
\end{proof}

\begin{lemma}\label{testletter}
For $k\ge2$ and each $N\ge1$ there is a nonempty Zariski open subset of $\PP(V)$ with the following property, also over field extensions of $\C$. For any $u_{1-b},\ldots,u_{-1}$, a nonempty open set of choices of $u_0$ permits $N$ successive uniquely determined steps in \eqref{backward}.
\end{lemma}
\begin{proof}
Put $B=(\PP^1)^{b-1}$ and fix $w=(u_{1-b},\ldots,u_{-1})\in B$. Use $s_*,p,c$ from Lemma~\ref{special}. Let $G_z$ be the extension of $y\mapsto F_{s_*}(y,z)$ and put
\[
 A_z=\{y:M_{s_*}(y)z=0\},\quad
 g_0(t)=t,\qquad g_j=G_{u_{j-b}}\circ g_{j-1}\quad(1\le j<b).
\]
Each $A_z$ is finite and $g_j$ is nonconstant with $g_j(p)=p$. Thus
\[
 E=\bigcup_{1\le j\le\min\{N,b-1\}}g_{j-1}^{-1}(A_{u_{j-b}})
\]
is finite. For $t\notin E$ the recursion from $u_0=t$ gives $u_j=g_j(t)$ up to step $\min\{N,b-1\}$.
For $b\le j\le N$ define
\[
 g_j(t)=F_{s_*}(g_{j-1}(t),g_{j-b}(t)).
\]
Since $p\ne c$, $F_{s_*}$ is regular at $(p,p)$ and takes the value $p$. Induction gives a common open neighborhood of $p$ on which these finitely many maps are regular and fix $p$. Removing $E$ leaves a nonempty open set.

For $t\in\PP^1(\C)$ let $U_t\subset\PP(V)\times B$ be the set where all $N$ steps from $t$ are regular. This is open by successive pullback of the condition $M_s(y)z\ne0$. The set
\[
 U=\PP(V)\setminus\operatorname{pr}_1
 \left((\PP(V)\times B)\setminus\bigcup_t U_t\right)
\]
is open because $B$ is projective. The preceding construction gives $[s_*]\in U$. For each $([s],w)\in U\times B$, at least one initial letter works, and regularity is open in that letter. The covering $U\times B\subset\bigcup_t U_t$ persists after base change, proving the assertion over field extensions.
\end{proof}

\begin{lemma}\label{contract}
For each $N\ge1$ and a general $[s]$ as in Lemma~\ref{critical}, every state
\[
 (u_{1-b},\ldots,u_{-2},\beta_i,\alpha_i)
\]
with the first $b-2$ entries generic admits $N$ regular steps of \eqref{backward}. The list of generic entries is empty if $b=2$.
\end{lemma}
\begin{proof}
Mark a line by considering $\{([s],x,y):s(x,y,\cdot)=0\}$. This is an irreducible projective bundle over $(\PP^1)^2$ of dimension $\dim\PP(V)$, since a line imposes two conditions. Success for some choice of the other entries preceding $y,x$ is open, as in Lemma~\ref{testletter}. It holds at a hyperplane through the third-coordinate line at $(p,p,p)$ missing part of the first-coordinate line there. Such a hyperplane exists since the two lines are distinct. Take all entries equal to $p$, so every step returns $p$. The closed failure set has dimension less than $\dim\PP(V)$ and its projection is closed. Outside this projection every marked line works, and success for some entries implies success for generic ones.
\end{proof}

\begin{proof}[Proof of Theorem~\ref{three} for $a=1$ and end degrees one]
Fix $l\ge b$ and $k\ge2$. Intersect the open sets in Lemmas~\ref{critical}, \ref{testletter} and~\ref{contract} for $N=l$. Write $B=(\PP^1)^b$ and
\[
 \Phi(p_1,\ldots,p_b)=(p_2,\ldots,p_b,F_s(p_b,p_1)).
\]
For fixed $y$ with $\det M_s(y)\ne0$, $z\mapsto F_s(y,z)$ is the projective map of
$\left(\begin{smallmatrix}0&-1\\1&0\end{smallmatrix}\right)M_s(y)$.
Thus $\Phi$ is an isomorphism from $\{\det M_s(p_b)\ne0\}$ onto $\{\det M_s(p_{b-1})\ne0\}$. In particular a general state admits all $l-b$ steps.

Let $U_l\subset B$ be the open set where every one of these successive steps is defined. We first show that
\[
 \codim_B(B\setminus U_l)\ge2.
\]
Take a prime divisor $D\subset B$. Until the last entry reaches some $\beta_i$, the generic point of $D$ maps to the generic point of a divisor by the above isomorphism. At the first such encounter the image is dense in $\{p_b=\beta_i\}$, since both have dimension $b-1$. Thus $p_1\ne\gamma_i$ generically, and
\[
 (p_1,\ldots,p_{b-1},\beta_i)\longmapsto
 (p_2,\ldots,p_{b-1},\beta_i,\alpha_i).
\]
The first $b-2$ entries on the right are generic. Lemma~\ref{contract} gives all remaining steps, including when $b=2$. Hence no divisor lies in $B\setminus U_l$.

Let $C$ be a component of the legal space. Read its generic word in reverse order and set, in affine charts,
\[
 K_j=\C(u_0,\ldots,u_j),\quad
 \delta_j=\operatorname{trdeg}_{K_{j-1}}K_j\in\{0,1\},\quad
 \dc C=\operatorname{trdeg}_{\C}K_{b-1}+\sum_{j=b}^{l-1}\delta_j .
\]
If $\delta_j=1$ for the first time at $j\ge b$, the letter $u_j$ is transcendental over $K_{j-1}$. Use Lemma~\ref{testletter} over this field with past $(u_{j-b+1},\ldots,u_{j-1})$. Its nonempty open set contains the generic point $u_j$. Thus
\[
 u_{j+1},\ldots,u_{l-1}\in K_j,\qquad
 \sum_{i=b}^{l-1}\delta_i\le1 .
\]
The last inequality also holds if there is no increase. If the initial state lay generically outside $U_l$, the height theorem would give
\[
 b=l-(l-b)\le\dc C\le\dc(B\setminus U_l)+1\le b-1 .
\]
Hence every component meets the graph over $U_l$. This graph is isomorphic to $U_l$ and is dense in the whole legal space. Its closure is irreducible and rational of dimension $b$.

For $k=1$ the system is complete by Section~\ref{sec:three}. Apply Proposition~\ref{markedproduct} below to a product of three distinct linear forms. Intersect the opens over $l\ge b$ and apply Lemma~\ref{extensions}. For a finite $F\subset\Z^d$, split $F$ into maximal runs in step $v$. Their starting points form $F\setminus(F+v)$. Dropping the tests between runs gives
\[
 \dc Q_F\le\sum_{\text{runs }I}\min\{|I|,b\}
 \le b|F\setminus(F+v)|.
\]
After division by $|F|$ the right side tends to zero along a F\o lner sequence. Apply Theorem~\ref{blockformula}.
\end{proof}

\begin{proposition}\label{markedproduct}
Let $D=\{0,a,b\}$, $0<a<b$, and let $V\subset H^0((\PP^1)^3,\cO(1,k,1))$ be an embedding system. Suppose
\[
 0\ne s_0=\ell_1(x)P(y)\ell_3(z)\in V,\qquad
 Z(\ell_1),\ Z(P),\ Z(\ell_3)\ \text{pairwise disjoint},
\]
where $\deg\ell_1=\deg\ell_3=1$ and $\deg P=k$. For very general $[s]\in\PP(V)$ and every $l\ge b$,
\[
 Q_{I_l}(s)\ \text{is irreducible},\qquad
 Q_{I_l}(s)\ \text{is birational to }(\PP^1)^b .
\]
The hypothesis holds for a general embedding system of codimension at most $k+2$. For $k=2$ this includes all admissible system dimensions.
\end{proposition}
\begin{proof}
Write $Q_j(s)=Q_{I_j}(s)$ in reverse order. At step $j\ge b$ the new equation is
\[
 s(u_j,u_{j-a},u_{j-b})=0.
\]
It determines $u_j$ unless $s(\cdot,u_{j-a},u_{j-b})=0$ identically. Consider
\[
 \mathcal B=\{([s],y,z):s(\cdot,y,z)=0\},\qquad
 C_j(s,y,z)=\{u\in Q_j(s):u_{j-a}=y,\ u_{j-b}=z\}.
\]
Restriction to a first-coordinate line has rank two. Thus $\mathcal B$ is an irreducible projective bundle over $(\PP^1)^2$ of dimension $2+\dim V-3=\dim\PP(V)$.

Choose $Y\in Z(P)$ and $Z\in Z(\ell_3)$. In $C_j(s_0,Y,Z)$ each old test $b\le i<j$ selects one of
\[
 u_i\in Z(\ell_1),\qquad u_{i-a}\in Z(P),\qquad u_{i-b}\in Z(\ell_3).
\]
A selected site determines its role by disjointness, and then determines $i$. Hence all $j-b$ sites are distinct. Neither $j-a$ nor $j-b$ is selected, since its prescribed value would force $i=j$. For each selection the remaining number of free letters is at most
\[
 j-2-(j-b)=b-2 .
\]
There are finitely many selections and finitely many roots. Thus $\dc C_j(s_0,Y,Z)\le b-2$.

By \cite[Tag 0D4I]{Stacks}, the locus $\mathcal E_j=\{\dc C_j\ge b-1\}$ in $\mathcal B$ is closed. The specialization gives
\[
 \dc\operatorname{pr}_1\mathcal E_j\le\dc\mathcal E_j
 <\dc\mathcal B=\dim\PP(V).
\]
The projection is proper, so for general $s$ every exceptional pair satisfies the bound. There are finitely many such pairs by Lemma~\ref{critical}. Over them the dimension of the extension locus is at most $(b-2)+1=b-1$. Every component of $Q_{j+1}(s)$ has dimension at least $(j+1)-(j+1-b)=b$. Hence the graph of the unique extension on the remaining open set is dense. Starting with $Q_b=(\PP^1)^b$ gives the assertion by induction and countable intersection.

Finally, products form the Segre variety
$\Sigma=\PP^1\times\PP^k\times\PP^1$ of dimension $k+2$. Products with a common root between two factors form a proper closed subset $\Sigma'$. For a general linear subspace $L$ of codimension $c\le k+2$,
\[
 \dc(L\cap\Sigma')<\dc(L\cap\Sigma)=k+2-c .
\]
This follows by $c$ successive general hyperplane cuts. Intersect with the open embedding condition. If $k=2$, Lemma~\ref{special} and its proof give $\dim V\ge8$, so $c=12-\dim V\le4=k+2$.
\end{proof}

\section{Three sites on the projective line}\label{sec:remaining}
It remains to study the multidegrees $(1,k,1)$ with $k\ge2$. In Section~\ref{sec:quadratic} we split a limit equation into two factors when $k=2$. In Section~\ref{sec:degrees} we compare degrees on curves of solutions when $k\ge4$. The inequality $3(k-1)>2k$ used there fails at $k=3$, so in Section~\ref{sec:cubic} we study Taylor coefficients along the diagonal. Section~\ref{sec:spacings} combines the cases and proves Theorem~\ref{three}.

\subsection{Middle degree two}\label{sec:quadratic}

For multidegree $(1,2,1)$ the boundary projection can be controlled without an order. Translate the window so that its quadratic site is the identity $e$.

\begin{theorem}\label{quadratic}
Let $D=\{h,e,k\}$ have three distinct elements of a countable group $\G$, with $X=\PP^1$ and any embedding system of multidegree $(1,2,1)$ in this order. For a very general hyperplane and every finite $F\subset\G$, put
\[
 I_F=\{i\in F:ih,ik\in F\}.
\]
The projection $Q_F\to(\PP^1)^{F\setminus I_F}$ is finite and maps each irreducible component onto the target. Thus $\dc Q_F=|F|-|I_F|$. If $\G$ is left-orderable, $Q_F$ is irreducible and rational. For fixed $F$ these conclusions hold on a nonempty Zariski open set. If $\G$ is infinite and amenable, $\md(Y(L),\G)=0$ for a very general hyperplane.
\end{theorem}

In particular, on $\Z$ with offsets $0,a,b$ and $0<a<b$, take $h=-a$ and $k=b-a$. The legal space on every interval of length at least $b$ has dimension $b$. For offsets $0,2,5$ the first two and last three values admit a finite nonempty set of completions. Corollary~\ref{permanent} counts the completions with multiplicity.

We prove Theorem~\ref{quadratic}. A test centered at $i$ uses $ih,i,ik$. We pass to a product of two bilinear forms. Each factor gives an invertible map along an edge.

To obtain the two factors, we first study quadratic terms at $(p,p,p)$. Put $H=H^0((\PP^1)^3,\cO(1,2,1))$ and let $V\subset H$ be the given embedding system. For $p$ in an affine chart of $\PP^1$, let $J_p\subset\C^4$ consist of the coefficient vectors of the forms
\begin{equation}\label{quadraticrule}
 q(x,y,z)=A xz+Bxy+Cyz+D_0y^2
\end{equation}
arising as the quadratic parts of sections in $V$ with zero first jet at $(p,p,p)$. Here $x,y,z$ are centered coordinates. Write $S$ for the affine Zariski closure of the union of $J_p$ over the open set of general rank.

\begin{lemma}\label{quadraticdensity}
The set $S$ is an irreducible cone of dimension at least three and is stable under translation by the line $\C(1,2,2,1)$. It is not contained in $A=D_0$.
\end{lemma}
\begin{proof}
Write $W=V^\perp\subset H^*$, $w=\dim W\le4$ by the secant dimension bound in Lemma~\ref{special}. To $\lambda\in W$ associate the polynomial
\[
 R_\lambda(u,v,h)=\lambda\big((x-u)(y-v)^2(z-h)\big).
\]
As a polynomial in $u,v,h$, the product has coefficients forming a basis of $H$, so $\lambda\mapsto R_\lambda$ is an isomorphism onto the polynomials of multidegree at most $(1,2,1)$. At $p^\Delta=(p,p,p)$ write
\[
 L_p\lambda=(R_\lambda,\partial_uR_\lambda,\partial_vR_\lambda,
                \partial_hR_\lambda)(p^\Delta).
\]
Denote the quadratic coefficients in the centered variables, in the order $uh,uv,vh,v^2$, by $Q_p\lambda$. Put $R_p=Q_p(\ker L_p)$ and let $r$ be the general rank of $L_p$.

For $X=x-p$, $Y=y-p$, $Z=z-p$, expansion gives
\[
 Q_p\lambda=\big(\lambda(Y^2),2\lambda(YZ),2\lambda(XY),\lambda(XZ)\big).
\]
If $L_p\lambda=Q_p\lambda=0$, then $\lambda$ annihilates all centered monomials of degrees $2,3,4$ in $H$. It therefore factors through the first jet. Since $V$ gives an embedding, $j^1_{p^\Delta}:V\to\C^4$ is onto. As $\lambda|_V=0$, we get $\lambda=0$. Thus for every $p$ the map
\[
 \Psi_p=(L_p,Q_p):W\longrightarrow\C^4\oplus\C^4
\]
is injective. For general $p$ this gives $\dim R_p=\dim\ker L_p=w-r$.

The condition $L_p\lambda=0$ means that $\lambda$ vanishes on the monomials of degrees three and four. On a section with zero first jet it acts only on the quadratic part. The expansion above gives
\begin{equation}\label{dualjet}
 J_p^\perp=\{(d_0,c_0/2,b_0/2,a_0):(a_0,b_0,c_0,d_0)\in R_p\}.
\end{equation}
Indeed, any functional on quadratic terms annihilating $J_p$ restricts on $V$ to a functional of the first jet. Subtract that functional on $H$ to obtain an element of $W\cap\ker L_p$ with the same quadratic coefficients.

Fix $c=(a_0,b_0,c_0,d_0)$ belonging to $R_p$ for general $p$. There is a unique $\lambda(p)\in W$ satisfying
\[
 \Psi_p\lambda(p)=(0,c).
\]
We prove that $\lambda(p)$ is constant. If $W=0$ the assertion is immediate. Otherwise, near any finite $p_0$, select $w$ rows $I$ with $\det\Psi_{p_0,I}\ne0$. On $\{\det\Psi_{p,I}\ne0\}$ we have
\[
 \lambda(p)=\frac{\operatorname{adj}(\Psi_{p,I})(0,c)_I}
                   {\det\Psi_{p,I}} .
\]
The full system holds there by density. Uniqueness makes these local solutions agree on overlaps.

In the chart at infinity put $\tau=1/p$ and
\[
 \widetilde R_\lambda(u,v,h)=uv^2h\,R_\lambda(1/u,1/v,1/h).
\]
For each centered coordinate $\xi$ we have
$(\tau+\xi)^{-1}=p-p^2\xi+O(\xi^2)$. Since the lower jets vanish, the quadratic term in this chart satisfies
\[
 \widetilde Q_\tau\lambda(p)=p^{-4}(-p^2)^2 Q_p\lambda(p)=c .
\]
The same first-jet argument gives $\rk\widetilde\Psi_0=w$. Solving by a nonzero minor at $\tau=0$ extends $\lambda$ to $\PP^1$. Each coordinate is a global regular function, so $\lambda(p)=\lambda_0$.

Differentiating $\nabla R_{\lambda_0}(p,p,p)=0$ with respect to $p$ gives
\[
 0=\operatorname{Hess}(R_{\lambda_0})(p^\Delta)
 \begin{pmatrix}1\\1\\1\end{pmatrix}
 =\begin{pmatrix}a_0+b_0\\ b_0+c_0+2d_0\\ a_0+c_0\end{pmatrix}
 =:\Phi(c).
\]
Thus $\ker\Phi=\C e$ with $e=(1,-1,-1,1)$. By \eqref{dualjet}, the only possible common linear relation on the $J_p$, up to a scalar, is
\[
 A-(B+C)/2+D_0=0 .
\]

On the open set of rank $r$, extend any $\lambda\in\ker L_p$ to a local section $\lambda(p)$ of the kernel bundle. Differentiating $L_p\lambda(p)=0$ gives
\[
 L_p\lambda'(p)=-\big(0,\Phi(Q_p\lambda(p))\big).
\]
Consequently
\[
 w-r=\dim R_p=\dim\Phi(R_p)+\dim(R_p\cap\C e)\le r+1 .
\]
If $R_\lambda(p,p,p)\not\equiv0$ for some $\lambda\in W$, then
$\dim(\operatorname{im}L_p\cap(\{0\}\times\C^3))=r-1$ at general $p$. In that case $w-r\le r$. In either case $2(w-r)\le w+1\le5$, so $\dim J_p=4-(w-r)\ge2$.

The cone $S$ is irreducible as the closure of the image of a vector bundle. If $\dim S=2$, all general $J_p$ equal the same plane, giving two independent common relations. Therefore $\dim S\ge3$. The possible relation above excludes $S\subset\{A=D_0\}$. If $S$ is linear it contains $v_0=(1,2,2,1)$ and $S+\C v_0=S$.

Suppose $S$ is nonlinear. Then $\dim S=3$, $\dim J_p=2$ and $w-r=2$. If some $R_\lambda$ is nonzero on the diagonal, then $2\le r\le w-2\le2$. This gives $\dim\Phi(R_p)\le1$ and hence $e\in R_p$ for general $p$. By \eqref{dualjet} the cone would lie in the hyperplane above and thus equal it. It follows that all $R_\lambda$ vanish on the diagonal. Taking quadratic terms there gives
\[
 (a_0,b_0,c_0,d_0)\in R_p\ \Longrightarrow\
 a_0+b_0+c_0+d_0=0 .
\]
By \eqref{dualjet}, $v_0\in J_p$ for general $p$. Taking closures in $J_p+\C v_0=J_p$ proves the assertion.
\end{proof}

\begin{lemma}\label{goodproduct}
There are $u,v\in\C^*$ such that
\[
 (1,-v,-u,uv)\in S,\qquad u^n v^m\ne1\quad(n,m\ge0,\ n+m>0).
\]
\end{lemma}
\begin{proof}
Write $Y=\PP(S)$ and identify $\PP^3$ with the projective space of matrices
$\left(\begin{smallmatrix}A&B\\C&D_0\end{smallmatrix}\right)$. Put
\[
 Q=\{AD_0=BC\},\qquad
 P(u,v)=[1:-v:-u:uv],\qquad o=[1:2:2:1].
\]
If $Y=\PP^3$, take $u=v=2$. Otherwise Lemma~\ref{quadraticdensity} gives an irreducible surface $Y$ with $o\in Y\setminus Q$ and
$\langle o,p\rangle\subset Y$ for $p\in Y\setminus\{o\}$. Thus $Y\cap Q$ is a union of curves, and $Y$ is the union of their lines to $o$. On the line through $o$ and $P(u,v)$,
\[
 \det\begin{pmatrix}1+\lambda&-v+2\lambda\\-u+2\lambda&uv+\lambda\end{pmatrix}
 =\lambda(1+uv+2u+2v)-3\lambda^2 .
\]
The second root gives the involution of $Q\simeq(\PP^1)^2$
\[
 \tau(u,v)=(m(v),m(u)),\qquad m(t)=-\frac{2t+1}{t+2},
 \qquad \tau(Y\cap Q)=Y\cap Q .
\]

Suppose the conclusion fails. On $(\C^*)^2$ all points of $Y\cap Q$ then lie in
\[
 \bigcup_{\substack{r,s\ge0,\ \gcd(r,s)=1\\ \zeta\text{ a root of unity}}}
 \{u^rv^s=\zeta\}.
\]
Indeed divide the two exponents by their greatest common divisor. Each displayed curve is irreducible since a primitive exponent vector extends to a basis of $\Z^2$. An irreducible complex curve cannot be a countable union of finite sets. Hence every component is either a boundary line or the closure of one of these curves.

No component can be a ruling line. Otherwise its span with $o$ is a plane in $Y$, hence equals $Y$. By Lemma~\ref{quadraticdensity} the only possible plane cuts $Q$ in
\[
 1+(u+v)/2+uv=0 .
\]
The coefficient matrix has determinant $1-1/4\ne0$, excluding every ruling, including those at infinity. Thus $r,s>0$.

The bidegree of the image under $\tau$ is $(s,r)$. Parametrize our component by
\[
 u=t^s,\qquad v=\eta t^{-r},\qquad \eta^s=\zeta .
\]
Then $m(v)^s m(u)^r$ is a nonzero constant. The zero set of $m(u)$ in $\C^*$ must equal the pole set of $m(v)$, so
\[
 \{t:t^s=-1/2\}=\{t:t^r=-\eta/2\}.
\]
These sets have $s$ and $r$ distinct points. Hence $r=s=1$ and $\eta=\zeta=1$. All components therefore lie in the plane $A=D_0$. Since $o$ also lies in this plane, so does $Y$, contradicting Lemma~\ref{quadraticdensity}.
\end{proof}

Work in the full system $H$ and allow a common affine change of variable at all sites. We claim that
\begin{equation}\label{limitpair}
 \big([(x-u y)(z-v y)],1,v\big)
\end{equation}
belongs to the closure of the transforms of the marked incidence
\[
 \mathcal B_V=\{([s],Y,Z)\in\PP(V)\times(\PP^1)^2:
                          s(\cdot,Y,Z)=0\}.
\]
Here and below all affine formulas are separately homogenized. The variables $Y,Z$ transform by the inverse coordinate change when the section is pulled back.

Indeed, take any $q\in J_p$ in \eqref{quadraticrule} with $A\ne0$, coming from $s\in V$. For $\epsilon\ne0$ pull back by $t\mapsto p+\epsilon t$ and multiply by $\epsilon^{-2}$, obtaining a family tending to $q$. The transformed systems also contain sections tending to $1$ and to $x$. Use sections with first jets $1,x$ in centered coordinates, dividing the second pullback by $\epsilon$. Such jets exist by the embedding condition. At $(Y,Z)=(1,-B/A)$ these last two sections restrict to a basis in the first variable near zero. In the basis $1,x$ their restriction matrix $B_\epsilon$ tends to the identity. If $c_\epsilon$ is the column of coefficients of the transformed $s$ on this line, then
\[
 -B_\epsilon^{-1}c_\epsilon\longrightarrow
 -\binom{D_0-BC/A}{A(-B/A)+B}=\binom{BC/A-D_0}{0}.
\]
Adding the two sections with these correcting coefficients gives the marked limit
\[
 \big([q+BC/A-D_0],1,-B/A\big),
\]
where the restriction is zero for every sufficiently small nonzero $\epsilon$. This formula is regular in the four coefficients for $A\ne0$, so the same inclusion in the closure holds for every such $q\in S$. Lemma~\ref{goodproduct} gives \eqref{limitpair}. This correction is needed because the limiting product has infinitely many exceptional pairs.

\begin{proof}[Proof of Theorem~\ref{quadratic}]
Fix $F$, put $\partial F=F\setminus I_F$ and write $\pi_s:Q_F(s)\to(\PP^1)^{\partial F}$ for the boundary projection.

At the product $s_0=(x-uy)(z-vy)$ in \eqref{limitpair}, choose a vanishing factor for each $i\in I_F$. This gives one of the two arrows
\[
 i\to ih,\quad x_{ih}=u x_i,\qquad\text{or}\qquad
 i\to ik,\quad x_{ik}=v x_i .
\]
The two maps are automorphisms of $\PP^1$. Each path stops in $\partial F$ or enters a cycle. In the latter case, if the two arrow counts are $n,m$, a point on the cycle satisfies
\[
 x_i=u^nv^m x_i,\qquad n+m>0 .
\]
Lemma~\ref{goodproduct} implies $x_i\in\{0,\infty\}$. For fixed boundary data $\xi$ and an arrow choice $\omega$ with $c(\omega)$ cycles, all remaining entries are determined by going backwards. Hence
\[
 |\pi_{s_0}^{-1}(\xi)|\le\sum_\omega 2^{c(\omega)}<\infty.
\]

In the complete system $H$ the universal projection
\[
 \{([s],x):x\in Q_F(s)\}\longrightarrow
 \PP(H)\times(\PP^1)^{\partial F},\qquad
 ([s],x)\longmapsto([s],x|_{\partial F})
\]
is projective. By \cite[Tag 0D4I]{Stacks} the locus of fibers of dimension at least one is closed. Its projection to $\PP(H)$ is closed and invariant under simultaneous coordinate changes. If it contained $\PP(V)$, it would contain $[s_0]$ by \eqref{limitpair}. Hence for general $[s]\in\PP(V)$ the map $\pi_s$ is proper and quasi-finite, thus finite \cite[Tag 02LS]{Stacks}.

The diagonal supplies a solution. For each irreducible component $C\subset Q_F(s)$ the $|I_F|$ equations and finiteness give
\[
 |F|-|I_F|\le\dc C=\dc\pi_s(C)\le|\partial F|=|F|-|I_F|.
\]
Since $\pi_s(C)$ is closed, it equals the irreducible target.

Suppose now that $\G$ is left-orderable. By reversing the order and interchanging the two linear sites if necessary, we may assume $h=\min D$. Make this choice before applying Lemmas~\ref{quadraticdensity} and~\ref{goodproduct}. We use induction on $|F|$, starting from $Q_\varnothing$ a point. Put $j=\min F$ and $F'=F\setminus\{j\}$. Left invariance gives
\[
 j\in iD\subset F\ \Longrightarrow\ j=\min(iD)=ih .
\]
If no test uses $j$, then $Q_F=Q_{F'}\times\PP^1$. Otherwise
\[
 i=jh^{-1},\qquad f=ik,\qquad I_{F'}=I_F\setminus\{i\},\quad
 i\in\partial F',\qquad m'=|\partial F'|=|\partial F|.
\]
For a marked pair $s(\cdot,Y,Z)=0$ consider in $Q_{F'}(s)$ the equations
\begin{equation}\label{terminalmark}
 x_i=Y,\qquad x_f=Z .
\end{equation}
We prove that their solution space has dimension at most $m'-2$ for every marked pair of a general $s$.

At the marked limit $(s_0,1,v)$, follow the arrows in $F'$ starting at $f$. After $n$ arrows of the first type and $m$ of the second, the value is
\[
 u^nv^{m+1}\in\C^*\setminus\{1\}
\]
by Lemma~\ref{goodproduct}. The path cannot enter a cycle, whose values are $0$ or $\infty$, or reach $i$, where the value is $1$. Thus it ends at some $j'\in\partial F'\setminus\{i\}$. For each diagram, $x_i$ and $x_{j'}$ are fixed. Finiteness over the remaining boundary coordinates gives dimension at most $m'-2$. If $m'=1$, there is no such diagram.

The locus where the dimension exceeds $m'-2$ is closed in the full marked incidence by properness and upper semicontinuity. It is invariant under the simultaneous changes in \eqref{limitpair}. Therefore its restriction to $\mathcal B_V$ is proper. Since restriction to a line has rank two,
\[
 \dc\mathcal B_V=2+(\dim V-3)=\dim\PP(V).
\]
This projective bundle is irreducible, so the closed failure locus has image of dimension less than $\dim\PP(V)$. This proves the uniform bound.

Since the middle degree is two, Lemma~\ref{critical} gives $2\cdot2=4$ marked pairs. Put
\[
 E_\nu=\{x\in Q_{F'}(s):(x_i,x_f)=(\beta_\nu,\gamma_\nu)\},
 \qquad E=\bigcup_{\nu=1}^4 E_\nu .
\]
Write $\rho:Q_F(s)\to Q_{F'}(s)$ for restriction. On each $E_\nu$ the equation in $x_j$ vanishes identically. By \eqref{terminalmark} and the bound just proved,
\[
 \rho^{-1}(E)=E\times\PP^1,\qquad
 \dc\rho^{-1}(E)\le(m'-2)+1=m'-1 .
\]
By induction $Q_{F'}(s)$ is irreducible and rational of dimension $m'$. On the dense open set $U=Q_{F'}(s)\setminus E$ the new equation has the unique solution
\[
 x_j=F_s(x_i,x_f).
\]
Thus $\rho^{-1}(U)\simeq U$. Every component of $Q_F(s)$ has dimension $m'$, so none lies over $E$. We obtain
\[
 Q_F(s)=\overline{\rho^{-1}(U)}\ \dashrightarrow\ Q_{F'}(s)
\]
birationally. This proves irreducibility and rationality. For an interval of length $l\ge b$ with offsets $0,a,b$, deleting successively from either end gives birational coordinates on the opposite block of length $b$. Lemma~\ref{extensions} gives extension in both directions.

For each fixed $F$ only finitely many open conditions were used. Intersect them over the finite subsets of the countable group. If $\G$ is infinite and amenable, then along a right F\o lner sequence,

\[
 0\le\frac{\dc Q_F}{|F|}=\frac{|\partial F|}{|F|}
 \le\frac{|Fh\setminus F|+|Fk\setminus F|}{|F|}\longrightarrow0 .
\]
Apply Theorem~\ref{blockformula}.
\end{proof}

\begin{corollary}\label{permanent}
For any prescribed boundary values in Theorem~\ref{quadratic}, the number of interior solutions counted with the local intersection multiplicities of the equations is
\[
 \operatorname{per}\big(2\mathbf 1_{j=i}+\mathbf 1_{j=ih}+\mathbf 1_{j=ik}\big)_{i,j\in I_F}
 \ \ge\ 2^{|I_F|}.
\]
If $\G$ is left-orderable, this is the number of distinct solutions for general boundary values.
\end{corollary}
\begin{proof}
Write $H_j$ for the point class of the $j$-th factor and put $H_j=0$ for $j\notin I_F$. By the projective bundle formula \cite[Theorem~3.3]{Fulton},
\[
 A^*((\PP^1)^{I_F})=\Z[H_j:j\in I_F]/(H_j^2:j\in I_F),\qquad
 \int_{(\PP^1)^{I_F}}\prod_{j\in I_F} H_j=1 .
\]
After fixing the boundary data $\xi$, the equation centered at $i$ has class $2H_i+H_{ih}+H_{ik}$. The intersection is finite and nonempty by Theorem~\ref{quadratic}. Hence its length, with the local intersection multiplicities, is
\[
 \int_{(\PP^1)^{I_F}}\prod_{i\in I_F}(2H_i+H_{ih}+H_{ik})
 =\sum_{\sigma\in\operatorname{Sym}(I_F)}
   \prod_{i\in I_F}\big(2\mathbf1_{\sigma(i)=i}
      +\mathbf1_{\sigma(i)=ih}+\mathbf1_{\sigma(i)=ik}\big)
\]
by proper intersection \cite[Section~43.16]{Stacks}. Indeed $H_j^2=0$ forces each $H_j$ to occur once. The identity permutation contributes $2^{|I_F|}$.

Suppose $\G$ is left-orderable. On the dense open graph from Theorem~\ref{quadratic}, order the eliminated coordinates $x_{j_1},\ldots,x_{j_m}$ by the order of deletion, where $m=|I_F|$. In local affine charts the corresponding equations have the form
\[
 f_\nu=A_\nu x_{j_\nu}+B_\nu=0,\qquad A_\nu\ne0 .
\]
The coefficients depend only on the remaining coordinates. Thus the Jacobian in the eliminated variables is triangular, with
\[
 \det\left(\frac{\partial f_\nu}{\partial x_{j_\mu}}\right)_{\nu,\mu=1}^m
 =\prod_{\nu=1}^m A_\nu\ne0 .
\]
The intersection scheme is smooth on this graph $U$. Put $B=(\PP^1)^{\partial F}$. Since $\pi_s$ is finite and $Q_F$ is irreducible,
\[
 \dc\pi_s(Q_F\setminus U)<\dc Q_F=\dc B .
\]
The finite extension $\C(B)\subset\C(Q_F)$ is separable in characteristic zero. Thus on a nonempty open set of $B\setminus\pi_s(Q_F\setminus U)$ the finite map is unramified. Every point in such a fiber has multiplicity one.
\end{proof}

For example, take $D=\{0,2,5\}$ and $F=\{0,\ldots,l-1\}$ with $l\ge5$. Centering the tests at the middle site gives
\[
 I_F=\{2,\ldots,l-4\},\qquad
 \partial F=\{0,1,l-3,l-2,l-1\}.
\]
For $l=10$ the only off-diagonal choices in the five rows form the cycle
\[
 2\longmapsto5\longmapsto3\longmapsto6\longmapsto4\longmapsto2 .
\]
Choosing one of these entries forces all five. Thus only the identity and this cycle contribute. For general boundary values $\xi$ the number of distinct completions is
\[
 \#\pi_s^{-1}(\xi)=2^5+1=33 .
\]

\subsection{Middle degree at least four}\label{sec:degrees}

\begin{theorem}\label{largek}
Let $D=\{h,e,h'\}$ with three distinct sites in a countable group, and suppose $\langle h,h'\rangle$ is infinite. For $X=\PP^1$ and every embedding system of multidegree $(1,k,1)$ with $k\ge4$, on one nonempty Zariski open set of hyperplanes the projection onto the boundary in Theorem~\ref{quadratic} is finite and maps every component onto the target for all finite $F$ simultaneously. In particular, the mean dimension is zero if the group is amenable.
\end{theorem}

The main observation is that on any curve of solutions where the middle variable has maximal degree, the other two variables must have the same degree. This forces a positive maximum to propagate outside any finite set.

Keep the notation of Lemma~\ref{critical} and take $k\ge3$. We use a single nonempty Zariski open set throughout this subsection.

\begin{lemma}\label{four}
For $k\ge3$ and a general $s$ the four entries of $M_s$ are linearly independent as binary forms of degree $k$.
\end{lemma}
\begin{proof}
Put $W=\operatorname{Mat}_{2\times2}(\C)$. For $[T]\in\PP(W^*)$ consider
\[
 A_T:V\to H^0(\PP^1,\cO(k)),\qquad s\longmapsto T(M_s).
\]
By the rank-four restriction in Lemma~\ref{critical}, $\rk A_T\ge1$. If $T(M)=x^{\mathsf T}Mz$ is decomposable, $A_T$ is restriction to $\{x\}\times\PP^1\times\{z\}$. Its image embeds a smooth rational curve of degree $k$. Such a curve is not a line. If it were planar, the genus formula \cite[Lemma~53.9.3]{Stacks} would give
\[
 0=g=\tfrac12(k-1)(k-2)>0.
\]
Thus $\rk A_T\ge4$ on the quadric of decomposable tensors. The closed locus $D=\{[T]:\rk A_T\le3\}$ misses this quadric in $\PP^3$, so $\dc D\le0$ by the projective dimension theorem.

For $\mathcal I=\{([T],s):A_Ts=0\}$ and $m=\dim V$,
\[
 \dc\mathcal I\le\max\{\dc D+m-1,\ 3+m-4\}\le m-1.
\]
The projection to $V$ is proper, so a general $s$ admits no nonzero linear relation among the entries.
\end{proof}

\begin{lemma}\label{nograph}
Under Lemmas~\ref{critical} and~\ref{four}, no rational map $h:\PP^1\to\PP^1$ of degree two satisfies $h(\gamma_i)=\beta_i$ for all $i$.
\end{lemma}
\begin{proof}
Suppose $h=[h_0:h_1]$ has degree two and $h(\gamma_i)=\beta_i$ for all $i$. Write
\[
 \binom{f_0(z)}{f_1(z)}=M_s(h_0(z),h_1(z))z,\qquad
 f_0,f_1\in H^0(\PP^1,\cO(2k+1)).
\]
By Lemma~\ref{critical} the base ideal at $(\beta_i,\gamma_i)$ is its maximal ideal. Pulling it back by $z\mapsto(h(z),z)$ gives the maximal ideal at $\gamma_i$, since the second projection is the identity. There are no other base points. Thus
\[
 \operatorname{div}\gcd(f_0,f_1)=\sum_{i=1}^{2k}[\gamma_i],\qquad
 \deg\gcd(f_0,f_1)=2k .
\]
After division the two entries are linear and have no common zero. Therefore for some $P\in\operatorname{GL}_2(\C)$,
\[
 [-f_1(z):f_0(z)]=[Pz]
\]
as rational maps. For general $y=[y_0:y_1]$ the quadratic $(Pz)^{\mathsf T}M_s(y)z$ vanishes at both distinct zeros of $y_1h_0-y_0h_1$. Hence
\[
 (Pz)^{\mathsf T}M_s(y)z\in\langle h_0,h_1\rangle .
\]
The map $\Psi:M\mapsto z^{\mathsf T}P^{\mathsf T}Mz$ is onto $H^0(\PP^1,\cO(2))$ because $P$ is invertible. Consequently
\[
 \dim\Psi^{-1}\langle h_0,h_1\rangle=4-3+2=3 .
\]
By closedness every $M_s(y)$ lies in this subspace. A nonzero linear form annihilating it contradicts Lemma~\ref{four}.
\end{proof}

For $k\ge4$ we sharpen the degree estimate by taking account of curves contained in an auxiliary divisor. Put $P_i=(\beta_i,\gamma_i)$ in the $(y,z)$-surface. Apply Lemma~\ref{critical} in both directions so that the $\alpha_i$ are also pairwise distinct.

\begin{lemma}\label{markedcurves}
On a nonempty Zariski open set, no integral curve of bidegree $(1,2)$ contains at least $2k-1$ of the $P_i$, and no integral curve of bidegree $(2,2)$ through all the $P_i$ is singular at one of them.
\end{lemma}
\begin{proof}
Let $K=\C(\PP(V))$ and set
\[
 \mathcal B=\{([s],y,z):s(\cdot,y,z)=0\}.
\]
Restriction to each first-coordinate line has rank two. Hence $\mathcal B$ is an irreducible projective bundle over $(\PP^1)^2$ of dimension $\dim\PP(V)$. By Lemma~\ref{critical}, its generic fiber is finite of degree $2k$. Since $\mathcal B$ is integral this fiber is $\operatorname{Spec}L$ for a field $L/K$. In characteristic zero $L/K$ is separable, so
\[
 \{P_1,\ldots,P_{2k}\}\simeq\operatorname{Hom}_K(L,\overline K)
\]
is a transitive $\operatorname{Gal}(\overline K/K)$-set.

On $\PP^1\times\PP^1$ the two ruling classes have square zero and product one. Thus
\[
 (a,b)\cdot(c,d)=ad+bc,\qquad p_a(a,b)=(a-1)(b-1)
\]
where the genus identity follows from $0\to\cO(-a,-b)\to\cO\to\cO_D\to0$ for $D$ of type $(a,b)$ and $\chi(\cO(i,j))=(i+1)(j+1)$.

We consider the two bidegrees separately.

(1) If two distinct integral curves of type $(1,2)$ each contain at least $2k-1$ marks, then
\[
 4=(1,2)^2\ge 2(2k-1)-2k=2k-2>4.
\]
Hence such a curve would be unique and fixed by the Galois group. The marks it contains form a nonempty invariant subset, so it contains all $2k$. Its projection to the $z$-line has degree one. It is therefore a graph $y=h(z)$ with $\deg h=2$, contrary to Lemma~\ref{nograph} over $\overline K$.

(2) Two distinct integral curves of type $(2,2)$ through all the marks, each singular at a mark, would satisfy
\[
 8=(2,2)^2\ge (2k-1)+2=2k+1>8 .
\]
Indeed the local intersection multiplicity is at least two at a singular mark. Uniqueness and transitivity would now force singularity at every mark. But for an integral curve $C$ of this type with normalization $\widetilde C$,
\[
 \sum_{p\in C}\delta_p=p_a(C)-g(\widetilde C)\le1 .
\]
Each singular point contributes at least one, a contradiction.

Let $\Omega\subset\PP(V)$ be the open set where the preceding conditions hold. Denote by $\widetilde\Omega$ the space of ordered lists of the $2k$ distinct marks over $\Omega$. For a bidegree $(a,b)$ write $\mathcal H_{a,b}=\PP H^0(\cO(a,b))$. The set of integral divisors is the open set
\[
 \mathcal H_{a,b}^{\rm int}=\mathcal H_{a,b}\setminus
 \bigcup_{(i,j)}\operatorname{im}
 \big(\mathcal H_{i,j}\times\mathcal H_{a-i,b-j}
       \xrightarrow{\ \mathrm{mult}\ }\mathcal H_{a,b}\big),
\]
where both summands in the decomposition of $(a,b)$ are nonzero and effective. Each multiplication map is projective.

Over $\widetilde\Omega$ write $\mathbf P=(P_1,\ldots,P_{2k})$. In the product with $\mathcal H_{1,2}^{\rm int}$ the first failure locus is
\[
 E_{1,2}=\bigcup_{\nu=1}^{2k}
  \{(\mathbf P,[G]):G(P_i)=0\ (i\ne\nu)\}.
\]
In the product with $\mathcal H_{2,2}^{\rm int}$ the second is
\[
 E_{2,2}=\bigcup_{\nu=1}^{2k}
 \{(\mathbf P,[G]):G(P_i)=0\ (1\le i\le2k),\ dG(P_\nu)=0\}.
\]
Both are relatively closed. Under projection to $\Omega$ their images $B_{1,2},B_{2,2}$ are constructible by Chevalley's theorem \cite[Tag 054K]{Stacks}. By (1) and (2) neither contains the geometric generic point. A dense constructible set contains a nonempty open set, so
\[
 \Omega\setminus\big(\overline{B_{1,2}}\cup\overline{B_{2,2}}\big)\ne\varnothing .
\]
This is the required open set.
\end{proof}

\begin{lemma}\label{degineq}
For $k\ge4$ and a general $s$, let $x,y,z$ be morphisms from a smooth projective irreducible curve to $\PP^1$, of degrees $d_x,d_y,d_z$, respectively. If $s(x,y,z)=0$ and $d_y\ge d_z$, then
\begin{equation}\label{curveineq}
 2d_y\le d_x+d_z .
\end{equation}
\end{lemma}
\begin{proof}
Let $C$ be the source curve. If $d_y=0$, the assertion is immediate. Otherwise $y$ is surjective, so $M_s(y)z=(f_0,f_1)^{\mathsf T}$ is nonzero at the generic point of $C$. Both entries are sections of
$\mathcal L=y^*\cO(k)\otimes z^*\cO(1)$. Put
\[
 E=\sum_{p\in C}\min\{\operatorname{ord}_p f_0,\operatorname{ord}_p f_1\}\,[p].
\]
After removing $E$, the pair $(-f_1,f_0)$ gives the map $x$. Thus
\[
 x^*\cO(1)\simeq\mathcal L(-E),\qquad
 d_x=kd_y+d_z-\deg E .
\]
It suffices to prove
\[
 \deg E\le(k-2)d_y+2d_z.
\]
By Lemma~\ref{critical}, at $P_i=(\beta_i,\gamma_i)$ the two entries generate the maximal ideal. For $(y(p),z(p))=P_i$, in local parameters $\xi_i,\eta_i$ at $\beta_i,\gamma_i$ we have
\[
 \operatorname{ord}_p E
 =\min\{\operatorname{ord}_p(\xi_i\circ y),\operatorname{ord}_p(\eta_i\circ z)\}.
\]
If $z$ is constant, at most one $\gamma_i$ occurs and $\deg E\le d_y$. Assume $d_z>0$.

Since $h^0(\cO(k-2,2))=3(k-1)>2k$, choose a nonzero form $G$ of that bidegree through every $P_i$. If $G(y,z)\not\equiv0$, the local formula gives
$E\le\operatorname{div}(G(y,z))$, proving the bound.
Otherwise write $D=(y,z)(C)$ and factor the map through the normalization $\nu:\widetilde D\to D$. If $\rho:C\to\widetilde D$ has degree $m$ and $D$ has bidegree $(r,t)$, then
\[
 d_y=mt,\qquad d_z=mr,\qquad 1\le r\le t\le2 .
\]
For $w\in\nu^{-1}(P_i)$ let $\mu_w$ be the smaller order of the two pulled-back parameters. A general linear combination of them has order $\mu_w$ on every branch. Its local intersection number gives
$\sum_{w\mapsto P_i}\mu_w=\operatorname{mult}_{P_i}D$.
Using $\sum_{\rho(p)=w}e_p(\rho)=m$ yields
\[
 \deg E=\sum_i\sum_{\nu(w)=P_i}\sum_{\rho(p)=w}e_p(\rho)\mu_w
       =m\sum_i\operatorname{mult}_{P_i}D .
\]
We must bound the last sum of multiplicities by $(k-2)t+2r$. The inequalities $1\le r\le t\le2$ leave three cases.
\begin{enumerate}
\item Suppose $(r,t)=(1,1)$. Then $D$ is the graph $z=g(y)$ of an automorphism. If $D$ contains at least $k+1$ marks, the two entries of $M_s(y)g(y)$ have degree $k+1$ and a common factor of degree at least $k+1$. They are not both identically zero, so the kernel in $x$ is constant, say $x_0$. Write
\[
 x_0^{\mathsf T}M_s(y)=H(y)(a(y),b(y)),\qquad \gcd(a,b)=1.
\]
The kernel of the row is $g(y)=[-b(y):a(y)]$, so $k-\deg H=1$. On the other hand, a root $\beta_i$ of $H$ requires $x_0=\alpha_i$. By Lemma~\ref{critical} the $\alpha_i$ are distinct, and the reversed base ideal is reduced. On $x=x_0$ its restriction at such a root is generated by a local parameter of $y$. Thus $\deg H\le1$, contradicting $\deg H=k-1$. The sum is at most $k=(k-2)t+2r$.

\item Suppose $(r,t)=(1,2)$. The projection to the $z$-line has degree one, so $D$ is smooth. By Lemma~\ref{markedcurves},
\[
 \sum_i\operatorname{mult}_{P_i}D\le2k-2=2(k-2)+2 .
\]

\item Suppose $(r,t)=(2,2)$. Then $p_a(D)=1$. Blowing up a point of multiplicity $e$ lowers the arithmetic genus by $e(e-1)/2$ \cite[Chapter~V, Corollary~3.7]{Hart}. Thus there is at most one singular point, of multiplicity two. If a mark is missed the sum is at most $(2k-1)+1=2k$. If none is missed, Lemma~\ref{markedcurves} excludes singularities at the marks. Again the sum is at most $2k=2(k-2)+4$.
\end{enumerate}
In all three cases $\deg E\le m((k-2)t+2r)=(k-2)d_y+2d_z$. Substitution gives $d_x+d_z\ge2d_y$.
\end{proof}

\begin{proof}[Proof of Theorem~\ref{largek}]
Choose $[s]$ in the common open set of Lemmas~\ref{critical}, \ref{four} and~\ref{markedcurves}. For a finite $F\subset\G$ put
\[
 I_F=\{i\in F:ih,ih'\in F\},\qquad \partial F=F\setminus I_F .
\]
If a fiber of $\pi_s:Q_F(s)\to(\PP^1)^{\partial F}$ has positive dimension, it contains an integral projective curve. On its normalization $C$ write $x_i:C\to\PP^1$ for the coordinate maps and put
\[
 d_i=\deg x_i^*\cO(1),\qquad M=\max_{i\in F}d_i,\qquad
 A=\{i\in F:d_i=M\}.
\]
Some coordinate varies, whereas the boundary coordinates are fixed. Thus $M>0$ and $\varnothing\ne A\subset I_F$. For every $i\in A$ we have $s(x_{ih},x_i,x_{ih'})=0$ and $d_i\ge d_{ih'}$. Lemma~\ref{degineq} gives
\[
 2M=2d_i\le d_{ih}+d_{ih'}\le 2M .
\]
Both neighbors belong to $A$. Since $A$ is finite and right multiplication is injective,
\[
 Ah=Ah'=A\quad\Longrightarrow\quad
 i\langle h,h'\rangle\subset A\quad(i\in A).
\]
This contradicts $|\langle h,h'\rangle|=\infty$. Hence $\pi_s$ is proper and quasi-finite, thus finite \cite[Tag 02LS]{Stacks}.

For every component $Z$ of $Q_F(s)$ the height bound and finiteness give
\[
 |\partial F|=|F|-|I_F|\le\dc Z=\dc\pi_s(Z)\le|\partial F| .
\]
The image is closed and has full dimension, so $\pi_s(Z)=(\PP^1)^{\partial F}$. The choice of $[s]$ was independent of $F$. If $\G$ is amenable, then along a right F\o lner sequence,
\[
 0\le\frac{\dc Q_F}{|F|}
 =\frac{|\partial F|}{|F|}
 \le\frac{|Fh\setminus F|+|Fh'\setminus F|}{|F|}
 \longrightarrow0 .
\]
Theorem~\ref{blockformula} gives $\md(Y(L),\G)=0$.
\end{proof}

\subsection{Middle degree three}\label{sec:cubic}
In this subsection $V$ embeds $(\PP^1)^3$ with multidegree $(1,3,1)$. We first handle the spacings not covered by Section~\ref{sec:sparse}. Write the three sites relative to the center as $-a,0,d$, where
\begin{equation}\label{reducedgaps}
 2\le a<d,\qquad \gcd(a,d)=1.
\end{equation}
For each finite $F\subset\Z$ put $I_F=\{i\in F:i-a,i+d\in F\}$. We prove that for a general section in $V$,
\begin{equation}\label{exactcubic}
 \dc Q_F=|F|-|I_F| .
\end{equation}
The open set here may depend on $F$. The lower bound always follows from the constant solution and the number of equations. For the upper bound we may replace $V$ by a general eight-dimensional subspace. Indeed the two opposite affine tangent spaces in the complete embedding span eight dimensions, and a general projection to $\PP^7$ embeds by the secant argument of Lemma~\ref{special}. A single section realizing the bound in the smaller system suffices by upper semicontinuity. Henceforth $\dim V=8$.

For $p\in\PP^1$ put $p^\Delta=(p,p,p)$. In centered coordinates $x,y,z$ write
\[
 E_j(p)=\{s\in V:\operatorname{ord}_{p^\Delta}s\ge j\},\qquad
 J_j(p)=\{s^{(j)}:s\in E_j(p)\},
\]
where $s^{(j)}$ is the homogeneous term of degree $j$ at $p^\Delta$. Put $q_j=\dim J_j(p)$ for general $p$. For $j=2,3,4$ the terms have the form
\[
 y^{j-2}Q,\qquad Q=A xz+Bxy+Cyz+D_0y^2,
\]
where $D_0=0$ for $j=4$. In degree five the only monomial is $xy^3z$. In what follows the coefficient spaces are taken for general $p$, so ranks are constant on a common open set.

\begin{lemma}\label{cubicjets}
The only possible common linear relation on $J_2(p)$, up to scalar, is
\begin{equation}\label{jetplane}
 3A-B-C+D_0=0.
\end{equation}
Moreover $q_2\ge2$. If $q_2=2$, then either $q_3=2$, or $q_3=q_4=1$. In the latter case put $L$ equal to the degree of the map $p\mapsto J_2(p)$ in Pl\"ucker coordinates, and $e$ equal to the degree of $p\mapsto J_4(p)$ in projective coordinates. Degrees refer to pullbacks of $\cO(1)$ on the parameter line, with the rational maps extended across missing points. Then
\begin{equation}\label{jetbudget}
 L+2e\le12 .
\end{equation}
\end{lemma}
\begin{proof}
We first find all common relations, then bound the ranks and degrees of the spaces $J_j(p)$.

(1) For a section $s$ let
$L_p(s)=\alpha A+\beta B+\gamma C+\delta D_0$ be the indicated combination of its quadratic Taylor coefficients at $(p,p,p)$. If $L_p$ vanishes on $E_2(p)$ for general $p$, surjectivity of the first jet gives a unique expression
\[
 L_p(s)=f_0(p)s+f_x(p)s_x+f_y(p)s_y+f_z(p)s_z
\]
with all values on the right taken on the diagonal. Near any finite $p$, solve using a nonzero four-row minor of the first-jet matrix. Uniqueness on overlaps and density extend the identity across the affine line. Thus $f_0,f_x,f_y,f_z\in\C[p]$.

Use $\widetilde s(x,y,z)=xy^3z\,s(1/x,1/y,1/z)$ in the other chart. Write $\mathbf d=(1,3,1)$. At the inverted diagonal point,
\[
 \widetilde s=p^{-5}s,\qquad
 \widetilde s_i=d_i p^{-4}s-p^{-3}s_i\quad(i=x,y,z).
\]
Put $\mathbf q=(A,B,C,D_0)^{\mathsf T}$ and define $\widetilde{\mathbf q}$ in the same way. In each quadratic term the two linear changes of variable contribute $(-p^2)^2$. The product rule gives
\[
 p^5\widetilde{\mathbf q}=p^4\mathbf q
 -p^3\begin{pmatrix}
 1&0&1\\3&1&0\\0&1&3\\0&2&0
 \end{pmatrix}\begin{pmatrix}s_x\\s_y\\s_z\end{pmatrix}
 +p^2s\begin{pmatrix}1\\3\\3\\3\end{pmatrix}.
\]
For zero first jet the factor is $p^{-1}$ in all four rows. Thus the same relation holds in this chart. Comparing coefficients of the first derivatives gives
\[
 \begin{pmatrix}\widetilde f_x(1/p)\\ \widetilde f_y(1/p)\\ \widetilde f_z(1/p)\end{pmatrix}
 =-p^2\begin{pmatrix} f_x(p)\\f_y(p)\\f_z(p)\end{pmatrix}
 +p\begin{pmatrix}\alpha+3\beta\\ \beta+\gamma+2\delta\\ \alpha+3\gamma\end{pmatrix}.
\]
The left side is regular at $p=\infty$. The right side is polynomial in $p$ with zero constant term. Its coefficients of $p$ vanish, so
\[
 \alpha+3\beta=\beta+\gamma+2\delta=\alpha+3\gamma=0,
 \qquad(\alpha,\beta,\gamma,\delta)\in\C(3,-1,-1,1).
\]

(2) We have $q_0=1$, $q_1=3$ and $\sum_{j=2}^5q_j=8-4=4$. On the open set of constant ranks, extend a given element of $J_j(p)$ to the leading term $Q_p$ of a local family $s_p\in E_j(p)$. Differentiating at fixed $x,y,z$ gives
\[
 \frac{d}{dp}s_p(x,y,z)
 \equiv-(\partial Q_p)(x-p,y-p,z-p)\pmod{\mathfrak m_{(p,p,p)}^j},
 \qquad \partial=\partial_x+\partial_y+\partial_z .
\]
The derivative belongs to $V$, hence $\partial J_j(p)\subset J_{j-1}(p)$. For $j\ge3$ each term $Q$ is divisible by $y$. Therefore
\[
 \partial Q=0\ \Longrightarrow\ Q(x,y,z)=Q(x-y,0,z-y)=0 .
\]
Thus $q_2\ge q_3\ge q_4\ge q_5$. If $q_2=1$, all four ranks are one and
$J_2(p)=\langle\partial^3(xy^3z)\rangle$ is fixed. This gives three independent common relations, contrary to (1). If $q_2=2$, the nonincreasing triples of sum two are $(2,0,0)$ and $(1,1,0)$.

(3) Assume $(q_2,q_3,q_4,q_5)=(2,1,1,0)$. Let $E_j$ be the kernel sheaf of evaluation through order $j-1$ along the diagonal. Put $F_j=E_j/E_{j+1}$. Then
\[
 E_0=V\otimes\cO_{\PP^1}\supset E_1\supset\cdots\supset E_6=0,
 \qquad \rk F_j=q_j .
\]
For sections with all lower terms zero, the change of chart in degree $j$ multiplies the coefficients by $p^{-5}(-p^2)^j$. Hence, with $N_j$ the number of allowed monomials,
\[
 F_j\hookrightarrow\cO(5-2j)^{\oplus N_j}.
\]
In particular $F_j$ is torsion free and locally free on the smooth curve. Let $I_j$ be the image after twisting by $\cO(2j-5)$. Its saturation $\overline I_j$ in the trivial bundle is the pullback of the tautological bundle under the extended Grassmannian map $p\mapsto J_j(p)$. Both are saturated with the same generic fiber. If $e_j$ is its Pl\"ucker degree, $\deg\det\overline I_j=-e_j$. Thus
\[
 \begin{aligned}
 \deg F_j&=q_j(5-2j)+\deg I_j\\
 &=q_j(5-2j)-e_j-\operatorname{length}(\overline I_j/I_j)
 \le q_j(5-2j)-e_j .
 \end{aligned}
\]
This uses additivity of degree on a curve \cite[Section~33.44]{Stacks} and allows rank to drop at special points. The first two images are constant, so $e_0=e_1=0$. Also $e_2=L$, and the fixed injective map $\partial$ sends $J_4$ onto $J_3$, so $e_3=e_4=e$. Summing over the nonzero quotients gives
\[
 0=\deg E_0=\sum_{j=0}^4\deg F_j
 \le5+9+(2-L)+(-1-e)+(-3-e)=12-L-2e .\qedhere
\]
\end{proof}

We now prove \eqref{exactcubic} by contradiction. Fix $F$ and put
\[
 b_F=|F|-|I_F|,\qquad H=H^0((\PP^1)^3,\cO(1,3,1)).
\]
In the full system consider the locus
\[
 \mathcal B_F=\{[s]\in\PP(H):\dc Q_F(s)\ge b_F+1\}.
\]
It is closed by upper semicontinuity \cite[Tag 0D4I]{Stacks}. A common change of variable $g\in\operatorname{PGL}_2$ on the three factors identifies $Q_F(g^*s)$ with $Q_F(s)$. Thus $g^*\mathcal B_F=\mathcal B_F$. We assume $\PP(V)\subset\mathcal B_F$. All affine forms below are homogenized separately to multidegree $(1,3,1)$.

Put $S=\overline{\bigcup_p\PP(J_2(p))}\subset\PP^3$, where $p$ ranges over the open set of constant ranks. The set $S$ is the closure of the image of a projective bundle and hence is irreducible. For every $[Q]\in S$ and every affine linear form $\ell$ we claim
\begin{equation}\label{allaffine}
 [Q+\ell]\in\mathcal B_F .
\end{equation}
Take $s\in E_2(p)$ with $s^{(2)}=Q\ne0$. For $g_\epsilon(t)=p+\epsilon t$ we have
\[
 \epsilon^{-2}g_\epsilon^*s\longrightarrow Q .
\]
By first-jet surjectivity choose sections $s_0,s_x,s_y,s_z\in V$ with first jets $1,x,y,z$ in centered coordinates. If $\ell=c_0+c_xx+c_yy+c_zz$, then
\[
 \epsilon^{-2}g_\epsilon^*s+c_0g_\epsilon^*s_0+
 \epsilon^{-1}\sum_{i=x,y,z}c_i g_\epsilon^*s_i
 \longrightarrow Q+\ell .
\]
Closedness gives \eqref{allaffine} first for actual quadratic terms and then on $S$ by choosing local representatives in projective charts. For $s\in E_3(p)$ with $s^{(3)}\ne0$, the limit of $\epsilon^{-3}g_\epsilon^*s$ likewise gives $[s^{(3)}]\in\mathcal B_F$.

We next exhibit forms outside $\mathcal B_F$. Choose $u,v\in\C^*$ such that $u^dv^a$ is not a root of unity, for instance $u=v=2$. Put $Q=(x-uy)(z-vy)$. In the coordinates $y=Y_1/Y_0$, the extra factor in the homogenization of $Q$ is $Y_0$. Thus each $i\in I_F$ gives one of the three conditions
\[
 x_{i-a}=u x_i,\qquad x_{i+d}=v x_i,\qquad x_i=\infty .
\]
For $yQ$ the extra factor is $Y_1$, so the last choice becomes $x_i=0$.
In a cycle with $n$ steps of size $-a$ and $m$ of size $d$,
\[
 an=dm,\qquad \gcd(a,d)=1
 \quad\Longrightarrow\quad (n,m)=j(d,a),\quad j\ge1 .
\]
Its return map is multiplication by $(u^dv^a)^j\ne1$, so only $0$ and $\infty$ are fixed. Every other path stops at a prescribed value or a boundary site, or enters such a cycle. As in Theorem~\ref{quadratic}, each fixed boundary has only finitely many completions. Therefore
\[
 \max\{\dc Q_F(Q),\dc Q_F(yQ)\}\le b_F .
\]
In particular $\mathcal B_F\cap\PP^3$ is a proper closed subset of the space of homogeneous quadratic terms.

Substituting the coordinate $t^j v_j$ at site $j$ gives a common coefficient change for the homogeneous equations, after removing $t^{2i}$ at test $i$. Thus $\mathcal B_F\cap\PP^3$ is invariant under
\begin{equation}\label{torusaction}
 (A,B,C,D_0)\longmapsto(t^{d-a} A,t^{-a}B,t^d C,D_0),\qquad t\in\C^*.
\end{equation}
If $\dim S\le1$, then $q_2\ge2$ forces $S$ to be a fixed projective line. This gives two independent common relations, contrary to Lemma~\ref{cubicjets}. Hence
\[
 2\le\dim S\le\dim(\mathcal B_F\cap\PP^3)\le2 .
\]
The closure of the union of the translates of $S$ under \eqref{torusaction} is irreducible, contains $S$ and lies in $\mathcal B_F\cap\PP^3$. It must equal $S$. If $S$ were a plane, its equation would be \eqref{jetplane}, which is not invariant under \eqref{torusaction}. Thus $S$ is not a plane. Since $\PP(J_2(p))\subset S$, we obtain $q_2=2$.

\begin{lemma}\label{noquad}
Every point of $S$ with $AD_0=BC$ has $A=0$.
\end{lemma}
\begin{proof}
Suppose $A\ne0$ and normalize $A=1$. Then
\[
 AD_0=BC\ \Longleftrightarrow\
 Q=(x-uy)(z-vy),\qquad u=-C,\quad v=-B .
\]
After the action in \eqref{torusaction}, divide by $t^{d-a}$. This replaces $(u,v)$ by $(ut^a,vt^{-d})$ for every $t\in\C^*$.

(1) Suppose $uv\ne0$. By \eqref{allaffine}, for every $t\in\C^*$ the following form represents a point of $\mathcal B_F$.
\[
 (x-ut^a y-1)(z-vt^{-d}y-1).
\]
After homogenization each test at $i$ either fixes $x_i=\infty$ or gives one of the arrows
\[
 i\to i-a:\ x_{i-a}=ut^a x_i+1,\qquad
 i\to i+d:\ x_{i+d}=vt^{-d}x_i+1 .
\]
Both maps are automorphisms of $\PP^1$. For a simple cycle $i_0,\dots,i_m=i_0$, write the map of the $j$-th edge as
$L_j(w)=c_jt^{i_{j-1}-i_j}w+1$, $c_j\in\{u,v\}$. Direct composition gives
\[
 (L_m\circ\cdots\circ L_1)(w)=
 \left(\prod_{j=1}^m c_j\right)w+
 \sum_{j=1}^m\left(\prod_{\nu=j+1}^m c_\nu\right)t^{i_j-i_m}.
\]
The exponents in the sum are distinct since $i_1,\ldots,i_m$ are distinct. All coefficients are nonzero. Avoid the finite set of roots in $\C^*$ for all simple cycles of the finite graph. Each return map then differs from the identity and has at most two fixed points. Every path reaches a boundary site, a prescribed value, or a cycle. As in Theorem~\ref{quadratic}, the boundary fibers are finite, so $\dc Q_F\le|F|-|I_F|$, a contradiction.

(2) Suppose exactly one multiplier vanishes, say $v=0$. Choose $t$ so that $\lambda=ut^a$ is not a root of unity. By \eqref{allaffine} we may use $(x-\lambda y)(z-1)$. For $y=Y_1/Y_0$ the extra factor in degree three is $Y_0^2$. Thus each test chooses one of
\[
 x_{i-a}=\lambda x_i,\qquad x_{i+d}=1,\qquad x_i=\infty .
\]
The first choices form disjoint chains, including isolated vertices. With $l$ edges there are $|F|-l$ chains, each with one free parameter. Two prescriptions of $1$ on the same chain would occur at distinct sites and give $\lambda^j=1$ for some $j>0$. A prescription of $\infty$ can occur only at the terminal vertex, and excludes the value $1$ anywhere on that chain. Hence every nonempty piece has dimension
\[
 (|F|-l)-(|I_F|-l)=|F|-|I_F| .
\]
For $u=0$ the chains run from $i$ to $i+d$ and the prescriptions of $1$ occur at $i-a$. The same count applies.

(3) Suppose $u=v=0$. By (1) the surface $S$ is distinct from the rank-one quadric. Each component of their intersection has dimension one by \cite[Chapter~I, Theorem~7.2]{Hart}. A component through $[1:0:0:0]$ would meet $A\ne0$ in a nonempty open curve. Parts (1) and (2) leave only one point in this chart. This contradiction completes the proof.
\end{proof}

We use Lemma~\ref{noquad} to determine the lines $\PP(J_2(p))$ on $S$. On the chart $A=1$ write $B,C,D_0$ as affine linear functions of a parameter $\lambda$ on a general line. Then
\[
 D_0(\lambda)-B(\lambda)C(\lambda)\ne0\qquad(\lambda\in\C).
\]
This polynomial is constant. Its quadratic coefficient is $-B'C'$, so $B'=0$ or $C'=0$. By irreducibility the same choice holds for general $p$. Write $R$ for the constant coordinate and $P$ for the other one. The line has equations

\begin{equation}\label{ruling}
 R=m A,\qquad D_0=m P+n A .
\end{equation}
Here $m,n$ are rational functions of $p$, with $m$ nonconstant since $S$ is not a plane, and $n\ne0$ generically. Indeed the nonconstant coordinate on the affine line must be $P$, since $D_0-BC$ is constant.

On the chart $A=1$ the image of $S$ under $(R,D_0-BC)$ has closure the irreducible curve parametrized by $(m,n)$. By \eqref{torusaction} it is invariant under
\[
 (m,n)\longmapsto(t^w m,t^{a-d}n),\qquad
 w=\begin{cases}a&\text{if }R=C,\\-d&\text{if }R=B.\end{cases}
\]
An orbit with both entries nonzero is dense in this curve. Since $\gcd(w,a-d)=1$, B\'ezout's identity gives a rational inverse to its parametrization on the torus. Thus for nonzero constants $m_0,n_0$ and a nonconstant rational function $T=T(p)$,
\begin{equation}\label{parametrization}
 m=m_0T^w,\qquad n=n_0T^{a-d}.
\end{equation}

Suppose $q_3=2$. The map $\partial:J_3(p)\to J_2(p)$ is then an isomorphism. In the order $(A,P,R,D_0)$ it takes the coefficients of $yQ$ to
\[
 (A,A+2P,A+2R,P+R+3D_0).
\]
Consequently $J_3(p)$ contains $yQ$ with
\[
 A=1,\qquad R=(m-1)/2,\qquad
 P=-1-\frac{2n}{m+1},\qquad D_0=PR.
\]
Indeed $1+2R=m$, and the remaining equation reduces to
\[
 P+R+3PR-m(1+2P)-n=-\tfrac12(m+1)(P+1)-n=0.
\] Along \eqref{parametrization}, as $m$ tends to infinity, $n/m$ tends to zero in both cases. Hence $P$ tends to $-1$ and $R$ has a pole. The two multipliers $u=-C,v=-B$ of $Q$ are generically nonzero and $u^dv^a$ is nonconstant. Choose $p$ in the general rank locus for which this product is not a root of unity. The arrow argument for $yQ$ gives $[yQ]\notin\mathcal B_F$, a contradiction.

It remains that $q_3=q_4=1$. The line of fourth terms maps by $\partial^2$ to the intersection of the moving line \eqref{ruling} with the plane \eqref{jetplane}. Indeed in the order $(A,P,R,D_0)$ the coefficients of $\partial^2(y^2Q)/2$ with $D_0=0$ are
\[
 (A,2A+3P,2A+3R,A+3P+3R).
\]
This is a fixed linear isomorphism onto that plane at the vector space level. A general moving line is not contained in the plane. We compute the degrees of the line and its intersection point first on the $T$-line of \eqref{parametrization}. Up to order and signs the Pl\"ucker coordinates in \eqref{ruling} are
\[
 1,\quad 0,\quad m,\quad m,\quad n,\quad m^2 .
\]
On $\C^*$ these coordinates have no common zero because one is $1$. Dividing by the smallest Laurent power and homogenizing gives their degree $l_0$ on the $T$-line. It equals the largest exponent minus the smallest. Hence
\[
 l_0=\max\{0,w,a-d,2w\}-\min\{0,w,a-d,2w\}
 =\begin{cases}
  2a-(a-d)=a+d & (w=a),\\
  0-(-2d)=2d & (w=-d).
 \end{cases}
\]
In particular $l_0\ge5$ by \eqref{reducedgaps}.

Let $\varphi(A,P,R,D_0)=3A-P-R+D_0$. In the order $(A,P,R,D_0)$ a basis of the line in \eqref{ruling} is
\[
 v_1=(1,0,m,n),\qquad v_2=(0,1,0,m).
\]
The contraction giving its intersection with $\ker\varphi$ is
\[
 \iota_\varphi(v_1\wedge v_2)
 =(3-m+n)v_2-(m-1)v_1 .
\]
For $T\in\C^*$ the first two coordinates of $v_1,v_2$ form the identity matrix. Hence
\[
 \iota_\varphi(v_1\wedge v_2)=0
 \ \Longleftrightarrow\ 3-m+n=m-1=0
 \ \Longleftrightarrow\ (m,n)=(1,-2).
\]
If $T_1,T_2$ are two such parameters, then
\[
 (T_1/T_2)^w=(T_1/T_2)^{a-d}=1 .
\]
By $\gcd(w,a-d)=1$ we have $T_1=T_2$. At this point $dm/dT=wm/T\ne0$, so the coefficient $m-1$ has a simple zero.

At $T=0,\infty$ only the extremal Laurent powers survive after normalization. The exponents of the nonzero Pl\"ucker coordinates are $0,w,w,a-d,2w$. For $w=a$ the two extremes are $a-d,2a$, and for $w=-d$ they are $-2d,0$. Each occurs once. Both limit lines are therefore coordinate lines. Since all four coefficients of $\varphi$ are nonzero, neither line lies in $\ker\varphi$.

Write $c$ for the degree of the common factor removed by contraction. We have $0\le c\le1$. The line map on the $T$-line has degree $l_0$, and the intersection point map has degree $l_0-c$. The map $\partial^2/2$ is a fixed linear isomorphism onto $\ker\varphi$. Pulling back by $p\mapsto T(p)$ therefore gives
\[
 L=l_0\deg T,\qquad e=(l_0-c)\deg T .
\]
Since $l_0\ge5$ and $\deg T\ge1$,
\[
 L+2e=(3l_0-2c)\deg T\ge(3l_0-2)\deg T\ge13 .
\]
This contradicts \eqref{jetbudget} and proves \eqref{exactcubic}.

\begin{example}
For the offsets $0,2,5$ the two gaps are $a=2$ and $d=3$. In the final alternative above the possible weights are $2,-3$. The corresponding exponent spreads are $5,6$, respectively, forcing $L+2e\ge13$ or $L+2e\ge16$ against the common upper bound $12$. Thus in multidegree $(1,3,1)$ a very general section gives dimension exactly five on every interval of length at least five, for every embedding system.
\end{example}

We return to $D=\{0,a,b\}$ with $0<a<b$. If $5a\le b$, a degree estimate gives one open set for all interval lengths without a coprimality assumption.

\begin{lemma}\label{cubic_old}
Fix $k=3$ and $s$ as in Lemmas~\ref{critical} and~\ref{four}. Let $x,y,z$ be morphisms from a smooth projective irreducible curve $C$ to $\PP^1$ with $s(x,y,z)=0$. Denote their degrees by $d_x,d_y,d_z$, taking the degree of a constant map to be zero. Then
\begin{equation}\label{curve_old}
 (k-1)d_y\le d_x+(2k-4)d_z .
\end{equation}
\end{lemma}
\begin{proof}
If $d_y\le d_z$ we have $2d_y\le 2d_z\le d_x+2d_z$. Suppose $d_y>d_z$. In particular $y$ varies. The entries of $M_s(y)z$ on $C$ are sections of the same line bundle of degree $k d_y+d_z$ and are not both identically zero. Let $E$ be their common zero divisor, using the minimum of the two orders at each point. Removing $E$ gives the map to the unique kernel in the first coordinate, up to a fixed projective change of coordinates. Thus
\begin{equation}\label{fixedpart}
 d_x=k d_y+d_z-\deg E .
\end{equation}
By Lemma~\ref{critical} the base ideal is the reduced ideal of the $2k$ pairs $(\beta_i,\gamma_i)$. At a point over one such pair the multiplicity in $E$ is the minimum of the orders of the two local coordinates centered at that pair. This follows because the two ideals are equal in the local ring before pullback.

If $z$ is constant, at most one pair is encountered, so $\deg E\le d_y$. If $z$ varies, using its coordinate at each of the $2k$ pairs yields $\deg E\le 2k d_z$. This gives the bound $\deg E\le d_y+(2k-3)d_z$ whenever $d_y\ge3d_z$.

Suppose finally that $d_z<d_y<3d_z$. Choose a nonzero form of bidegree $(1,2k-3)$ on the $(y,z)$-surface through the $2k$ pairs. There are $2(2k-2)>2k$ coefficients. If it does not vanish identically on the image of $C$, its pullback has divisor of degree $d_y+(2k-3)d_z$ containing $E$, by the reduced ideal description.

Otherwise the irreducible image dominates the $z$-line and is a component of degree one in $y$. Its normalization maps with degree one to the $z$-line. Hence $y=h(z)$ and $d_y/d_z$ is an integer, necessarily two. By Lemma~\ref{nograph} at most $2k-1$ of the marked pairs lie on this graph. Thus $\deg E\le(2k-1)d_z=d_y+(2k-3)d_z$. Substitution into \eqref{fixedpart} proves \eqref{curve_old} in all cases.
\end{proof}

\begin{corollary}\label{separated}
For $(1,3,1)$ and $D=\{0,a,b\}$ with $0<a\le b/5$, one nonempty Zariski open set suffices for zero mean dimension.
\end{corollary}
\begin{proof}
Set $k=3$ and take $0<t<1$ with $t^a=3/5$. Then $(k-1)t^a\ge1+(2k-4)t^b$.
Consider a legal interval of length $l>2b$ in reverse order. Fix its first and last $b$ coordinates. If some fiber has positive dimension, its projectivity gives an irreducible curve in that fiber. Normalize the curve and denote the degrees of the coordinate maps by $d_0,\ldots,d_{l-1}$. At least one is positive. Extend the sequence by zero outside the interval. For every integer $j$ we have
\begin{equation}\label{recdeg}
 d_j+(2k-4)d_{j-b}\ge(k-1)d_{j-a}.
\end{equation}
Indeed, whenever the right side is positive the middle coordinate belongs to the interior left after removing the two fixed boundary blocks. Both other sites lie in the interval, so Lemma~\ref{cubic_old} applies. At the least index of positive degree the inequality is strict.

Multiply by $t^j$ and sum over $\Z$. The sum is finite and gives
\[
 \big(1+(2k-4)t^b-(k-1)t^a\big)\sum_j d_j t^j>0,
\]
a contradiction. All fibers of boundary projection are thus zero-dimensional or empty. The dimension bound follows from the dimension of the target and is immediate for $l\le2b$. Theorem~\ref{blockformula} proves the assertion about mean dimension.
\end{proof}

\subsection{Arbitrary embeddings and spacings}\label{sec:spacings}
\begin{proof}[Proof of Theorem~\ref{three}]
Translate the three sites on $\Z$ to $0,a,b$ with $0<a<b$. For $F=[0,l-1]$ and $l\ge b$, Lemma~\ref{extensions} gives $P_F=Q_F$. There are $l-b$ tests. Since a constant solution exists, the height theorem gives, for every irreducible component $C\subset Q_F$,
\[
 \dc C\ge nl-(l-b)=(n-1)l+b .
\]

For $n\ge2$, use the increments in \eqref{ordered} with $p=n-1$. By Section~\ref{sec:three}, each positive interior increment $e_h$ is paired with a distinct earlier increment at most $-1$. There are $b$ boundary sites, each with $e_h\le1$. Thus
\[
 \dc C=(n-1)l+\sum_{h\in F}e_h\le(n-1)l+b .
\]
For a curve with an end degree at least two, order that end last. Then the $l-b$ interior increments $b_h$ vanish by Section~\ref{sec:three}, so $\dc C\le b$.

It remains to consider $X=\PP^1$ with multidegree $(1,k,1)$. For $k=1$ the system is complete and Lemma~\ref{product} gives $\dc Q_F=b$. For $k=2$ and $k\ge4$, Theorems~\ref{quadratic} and~\ref{largek}, respectively, give a finite surjective projection onto the $b$ boundary coordinates. Hence $\dc Q_F=b$ in both cases.

For $k=3$, reverse the order if necessary so that $a\le b-a$. Put
\[
 g=\gcd(a,b-a),\qquad a'=a/g,\qquad d'=(b-a)/g,\qquad b'=b/g .
\]
Each test lies in a single residue class modulo $g$. For $0\le i<g$ write $l_i=|F\cap(i+g\Z)|$. Then
\[
 l_i\ge\lfloor l/g\rfloor\ge b',\qquad
 Q_F\simeq\prod_{i=0}^{g-1}Q^{\rm red}_{[0,l_i-1]},
\]
where the reduced rule uses $0,a',b'$. If $a'=1$, apply Section~\ref{sec:sparse}. If $a'\ge2$, then $2\le a'<d'$ and $\gcd(a',d')=1$, so \eqref{exactcubic} applies. In either case
\[
 \dc Q_F=\sum_{i=0}^{g-1}\dc Q^{\rm red}_{[0,l_i-1]}
 =\sum_{i=0}^{g-1}b'=b .
\]

The lower bound on each component now gives purity and \eqref{intervaldim}. For each $l\ge b$, upper semicontinuity \cite[Tag 0D4I]{Stacks} gives a nonempty open set on which this equality holds. Intersect these sets over $l$. For $X\not\simeq\PP^1$ the bounds in Section~\ref{sec:three} already hold on a single open set, independently of $l$. When $a=1$ and the end degrees are one, Section~\ref{sec:sparse} also proves irreducibility and rationality.

Finally write a collinear triple in $\Z^d$, up to translation, as $\{0,av,bv\}$. Partition a finite $F\subset\Z^d$ into maximal runs $J$ of step $v$. Their initial sites form $F\setminus(F+v)$. Each run satisfies $\dc Q_J\le(n-1)|J|+b$, also when $|J|<b$. Dropping tests between different runs gives
\[
 \dc Q_F\le\sum_J\dc Q_J
 \le(n-1)|F|+b|F\setminus(F+v)|.
\]
Since $|F\setminus(F+v)|/|F|\to0$ along a F\o lner sequence, Theorem~\ref{blockformula} yields
\[
 2(n-1)\le\md(Y(L),\Z^d)
 =2\lim_F\frac{\dc Q_F}{|F|}\le2(n-1).
\]
Section~\ref{sec:three} treats the noncollinear case.
\end{proof}

\section*{Acknowledgements}
The first author was supported by the National Natural Science
Foundation of China (No. 12471184). The second author was supported by Ningbo Natural Science Foundation (No. 2022J145).
The third author was supported by the National Natural Science
Foundation of China (No. 12671008).
The fourth author was supported by the Qinglan Project
of Jiangsu Province of China.

\section*{AI Declaration}

We used OpenAI's ChatGPT (GPT-6) through Codex during the research
and the preparation of this manuscript.   It proposed the periodic configurations and linear projections used in the counterexamples on the integers
(Theorem~\ref{integers}). It helped develop the arguments for
three-site windows (Theorem~\ref{three}), including the estimates
for exceptional fibers and the analysis of Taylor coefficients.
It also  extend the finite-block formula to families of local rules
(Theorem~\ref{blockformula}).

We also used it to check proofs, write and run Python and SymPy
code to test finite examples and coefficient identities, search
for and check references, and draft and revise the manuscript.
The proofs do not rely on these computational checks.
We take full responsibility for the content and correctness
of this work.

\begingroup
\small

\par\bigskip
\noindent\begin{minipage}{\textwidth}
\noindent\textit{Author addresses}\par\smallskip \textsuperscript{1}\,School of Mathematical Sciences and Institute of Mathematics, Key Laboratory of NSLSCS, Ministry of Education,
Nanjing Normal University, Nanjing 210023, Jiangsu, P.R. China\\
\textsuperscript{2}\,Department of Mathematics, School of Sciences,
Great Bay University, Dongguan, Guangdong 523000, P.R. China\\
\textsuperscript{3}\,School of Statistics and Data Science,
Ningbo University of Technology, Ningbo 315211, Zhejiang, P.R. China\par
\smallskip
\noindent\textit{E-mail addresses}\par
\noindent\href{mailto:ecchen@njnu.edu.cn}{\texttt{ecchen@njnu.edu.cn}}\par
\noindent\href{mailto:yunpingwangj@126.com}{\texttt{yunpingwangj@126.com}}\par
\noindent\href{mailto:zxiaoyu202405@163.com}{\texttt{zxiaoyu202405@163.com}}\par
\noindent\href{mailto:zhouxiaoyaodeyouxian@126.com}{\texttt{zhouxiaoyaodeyouxian@126.com}}\par
\end{minipage}\par
\endgroup

\begin{thebibliography}{99}
\setlength{\itemsep}{2pt plus 1pt minus .5pt}
\bibitem{BG}
T. Banakh and V. Gavrylkiv, Difference bases in cyclic groups, J. Algebra Appl. \textbf{18} (2019), 1950081, 18 pp.

\bibitem{BCR}
J. Bochnak, M. Coste and M.-F. Roy, Real Algebraic Geometry, Ergeb. Math. Grenzgeb. (3) \textbf{36}, Springer, Berlin, 1998.

\bibitem{CCP}
T. Ceccherini-Silberstein, M. Coornaert and X. K. Phung, On the Garden of Eden theorem for endomorphisms of symbolic algebraic varieties, Pacific J. Math. \textbf{306} (2020), 31--66.

\bibitem{CCP2}
T. Ceccherini-Silberstein, M. Coornaert and X. K. Phung, Invariant sets and nilpotency of endomorphisms of algebraic sofic shifts, Ergodic Theory Dynam. Systems \textbf{44} (2024), 2859--2900.

\bibitem{CK}
M. Coornaert and F. Krieger, Mean topological dimension for actions of discrete amenable groups, Discrete Contin. Dyn. Syst. \textbf{13} (2005), 779--793.

\bibitem{DFR}
T. Downarowicz, B. Frej and P.-P. Romagnoli, Shearer's inequality and infimum rule for Shannon entropy and topological entropy, Contemp. Math. \textbf{669} (2016), 63--75.

\bibitem{Eis}
D. Eisenbud, Commutative Algebra with a View Toward Algebraic Geometry, Grad. Texts in Math. \textbf{150}, Springer, New York, 1995.

\bibitem{Fulton}
W. Fulton, Intersection Theory, second edition, Ergeb. Math. Grenzgeb. (3) \textbf{2}, Springer, Berlin, 1998.

\bibitem{G}
M. Gromov, Topological invariants of dynamical systems and spaces of holomorphic maps. I, Math. Phys. Anal. Geom. \textbf{2} (1999), 323--415.

\bibitem{Hall}
M. Hall, Jr., Solution of the Burnside problem for exponent six, Illinois J. Math. \textbf{2} (1958), 764--786.

\bibitem{Hart}
R. Hartshorne, Algebraic Geometry, Grad. Texts in Math. \textbf{52}, Springer, New York, 1977.

\bibitem{Hir}
H. Hironaka, Resolution of singularities of an algebraic variety over a field of characteristic zero. I, II, Ann. of Math. (2) \textbf{79} (1964), 109--203, 205--326.

\bibitem{KL}
G. Kozma and A. Lev, Bases and decomposition numbers of finite groups, Arch. Math. (Basel) \textbf{58} (1992), 417--424.

\bibitem{Lee}
J. M. Lee, Introduction to Smooth Manifolds, second edition, Grad. Texts in Math. \textbf{218}, Springer, New York, 2013.

\bibitem{LL}
H. Li and B. Liang, Mean dimension, mean rank, and von Neumann--L\"uck rank, J. Reine Angew. Math. \textbf{739} (2018), 207--240.

\bibitem{Lin}
E. Lindenstrauss, Mean dimension, small entropy factors and an embedding theorem, Publ. Math. Inst. Hautes \'Etudes Sci. \textbf{89} (1999), 227--262.

\bibitem{LT18}
E. Lindenstrauss and M. Tsukamoto, From rate distortion theory to metric mean dimension: variational principle, IEEE Trans. Inform. Theory \textbf{64} (2018), 3590--3609.

\bibitem{LT19}
E. Lindenstrauss and M. Tsukamoto, Double variational principle for mean dimension, Geom. Funct. Anal. \textbf{29} (2019), 1048--1109.

\bibitem{LW}
E. Lindenstrauss and B. Weiss, Mean topological dimension, Israel J. Math. \textbf{115} (2000), 1--24.

\bibitem{MT}
S. Matsuo and M. Tsukamoto, Brody curves and mean dimension, J. Amer. Math. Soc. \textbf{28} (2015), 159--182.

\bibitem{Serre}
J.-P. Serre, Linear Representations of Finite Groups, Grad. Texts in Math. \textbf{42}, Springer, New York, 1977.

\bibitem{Spanier}
E. H. Spanier, Algebraic Topology, McGraw-Hill, New York, 1966.

\bibitem{Stacks}
The Stacks Project Authors, The Stacks Project, \url{https://stacks.math.columbia.edu/}.

\bibitem{T08}
M. Tsukamoto, Moduli space of Brody curves, energy and mean dimension, Nagoya Math. J. \textbf{192} (2008), 27--58.

\bibitem{T18}
M. Tsukamoto, Mean dimension of the dynamical system of Brody curves, Invent. Math. \textbf{211} (2018), 935--968.

\bibitem{T19}
M. Tsukamoto, Mean dimension of full shifts, Israel J. Math. \textbf{230} (2019), 183--193.

\end{thebibliography}
\end{document}